\documentclass{article}
\usepackage[a4paper, total={6.5in, 10in}]{geometry}
\usepackage[utf8]{inputenc}
\usepackage[dvipsnames]{xcolor}
\usepackage{amsfonts}
\usepackage{amsthm}
\usepackage{amsmath}
\usepackage{parskip}
\usepackage{mathrsfs}
\usepackage{amssymb}
\usepackage{xtab}
\usepackage{setspace}
\usepackage{datetime}
\usepackage{svg}
\usepackage{csquotes}
\usepackage{fancyhdr}
\usepackage{float}
\usepackage{comment}
\usepackage{enumitem}
\usepackage{mathalfa}
\usepackage{array}
\usepackage{titlesec}
\usepackage{mdframed}
\usepackage{listings}
\usepackage{booktabs}
\usepackage{dsfont}
\usepackage{textcomp}
\usepackage{graphicx}
\usepackage{wrapfig}
\usepackage{cases}

\usepackage[font=small,labelfont=bf]{caption}

\usepackage[utf8]{inputenc}
\usepackage[english]{babel}

\usepackage{subcaption}
\usepackage{hyperref}
\usepackage{cleveref}

\usepackage{cite}

\usepackage{multirow}

\graphicspath{{Figures/}}

\allowdisplaybreaks

\usepackage{thmtools}
\usepackage{thm-restate}
\declaretheorem[name=Proposition,numberwithin=section]{proposition}
\declaretheorem[name=Lemma,numberwithin=section]{lemma}
\declaretheorem[name=Theorem,numberwithin=section]{theorem}
\declaretheorem[name=Definition,numberwithin=section]{definition}
\declaretheorem[name=Remark,numberwithin=section]{remark}
\declaretheorem[name=Corollary,numberwithin=section]{corollary}
\declaretheorem[name=Assumption]{assumption}

\newcounter{subassumption}

\usepackage{circuitikz}
\usetikzlibrary{decorations.pathreplacing,calligraphy}

\usepackage{lscape}
\usepackage{authblk}
\usepackage{tabularray}
\usepackage{mathtools}

\usepackage[section]{placeins}

\usepackage{hyperref}

\usepackage{circuitikz}
\usetikzlibrary{decorations.pathreplacing,calligraphy}

\title{A stochastic tree model of neuronal dendrite development incorporating growth, branching and retraction.}
\author[1,2]{Andrew Nugent}
\author[1,3]{Karen M. Page}
\author[2]{Laura C. Andreae}
\affil[1]{Department of Mathematics, University College London}
\affil[2]{Centre for Developmental Neurobiology, King’s College London}
\affil[3]{Institute for the Physics of Living Systems (IPLS), University College London}

\begin{document}

\maketitle

\begin{abstract}
    In this paper we study a stochastic process on the space of binary rooted trees with three updates: growth, in which leaf nodes produce a child node; branching, in which nodes with exactly one child node produce a second; and retraction, in which leaf nodes are removed. This mirrors the three key processes in the development of neuronal dendrites, as well as other instances of branching morphogenesis. 
    The process is analysed through coupling arguments, the identification of a critical retraction rate separating stationary and transient long-term behaviour, and an extension in which the model parameters vary by tree depth. When a stationary distribution exists it can be identified with the distribution of a corresponding Galton-Watson process, which can be used to fit to neuron imaging data. This accurately captures features of basal dendrites but suggests that apical dendrites lie outside the stationary regime. We conclude with a discussion of the applicability of this process to modelling dendrites as well as presenting several open problems. 
\end{abstract}

\section{Introduction} \label{Section: Introduction}

Branching morphogenesis appears across biology in the growth of tree roots, animal lungs, angiogenesis and neuronal development, see for example \cite{harrison2010shaping,hannezo2018statistical,iber2013control,fleury2013branching}. Of particular interest is the growth of neurons as their individual structure impacts network structure and function \cite{makarov2023dendrites}. There have been many mathematical models proposed to describe neurites (axons and dendrites) on different scales; an overview can be found in reviews \cite{oliveri2022mathematical,kiddie2005biologically}. We focus specifically on the dynamics of dendrites, which receive and integrate signals from the axons of other neurons through synaptic connections \cite{spruston2008pyramidal}, and have the form of a tree network with the cell centre as its root. 

The key features of dendrite dynamics are growth and branching, with many models also including retraction \cite{nugent2026construction,shree2022dynamic,palavalli2021deterministic} and/or contact-termination \cite{shree2022dynamic,cuntz2012scaling,luczak2006spatial,palavalli2021deterministic}. The latter is inspired by evidence of self-avoidance of dendrites in certain types of neurons, such as Drosophila (fruit fly) sensory neurons and Purkinje cells. These neurons grow effectively in 2D leading to a `space-filling' behaviour \cite{matthews2007dendrite,soba2007drosophila,emoto2004control}. We focus instead on mammalian cortical neurons that grow in 3D and for which there is not clear evidence of self-avoidance. 

While many models track only the dendrite tips \cite{shree2022dynamic,hannezo2017unifying,ferreira2020achieving,ouyang2025neurons,hely2001computational}, our recent study \cite{nugent2026construction} includes the rigorous construction of a model that tracks the full path of each dendrite in space. Moreover each path is given an `activity' that determines whether its endpoint is free to grow/retract; this is used to prevent the neuron becoming disconnected due to retraction. Our previous work also introduced the segment discretisation which models the dendritic arbour as a stochastic tree in which short `segments' of dendrite are added or removed. In this paper we study the resulting stochastic process on the space of binary rooted trees, focusing on features of the tree topology rather than the spatial embedding. Through this we can study interesting features such as the size of the tree, the distribution of branch lengths and the tree depth. 

The process evolves through three events:
\begin{itemize}
    \item \textbf{Growth}: a leaf node produces a child node. This occurs at rate $g$ per leaf node. 
    \item \textbf{Branching}: a parent node with exactly one child produces a second child. This occurs at rate $b$ per parent node with one child. 
    \item \textbf{Retraction}: a leaf node is removed. This occurs at rate $r$ per leaf node. 
\end{itemize}
These are the same updates as in \cite{nugent2026construction} but with the generalisation that the growth rate $g$ and retraction rate $r$ may be different. Note that branching occurs throughout the network rather than at dendrite tips and all leaf nodes are dynamic. 

There is already a rich literature modelling neurons/dendrites as stochastic trees: early works by Van Pelt et al. study binary trees applied to dendrite growth \cite{van1986topological,van1983exact,van1997natural,van1992tree}, this was generalised into the BES model describing the evolution of the number of terminal segments and the competition between them \cite{van1997natural,van2001need,van2011stochastic}. There are also more general models of growing networks such as \cite{bansaye2026growing} and recent work \cite{lucas2026minimal} which includes features such as growth, branching and contact-termination but not retraction. Other works focus instead on sampling the structure of a mature neuron rather than studying its dynamics such as \cite{cuntz2010one,cuntz2012scaling,kirchner2025dendritic,lin2018modelling} and the TREES Toolbox \cite{cuntz2011trees}. To the best of the authors' knowledge, the segment discretisation described in \cite{nugent2026construction} is the first to incorporate retraction into these stochastic tree models. In particular, retraction can only occur for leaf nodes, creating dependence between a parent node and its children that is essential to prevent the dendritic arbour becoming disconnected. Retraction creates the possibility for interesting new behaviours, such as a critical transition between transience and the existence of a stationary distribution. 

This key feature means that the model also differs from other branching processes such as Markovian trees \cite{bean2008markovian}, multi-type branching processes \cite{athreya2012branching,mode1971multitype}, pruned Galton-Watson (GW) processes \cite{aldous1998tree}, phylogenetic/evolutionary processes \cite{lambert2013birth,nee1994reconstructed,lohr2020aldous,evans2006subtree} and branching-coalescing particle systems\cite{arthreya2005branching,sturm2015particle}. For example, in a corresponding genealogy this restriction would mean that an individual with offspring cannot die unless its entire lineage dies first, after which point it would again be able to produce more offspring. One could also consider a contact process \cite{liggett1985interacting} on the complete binary tree, started with an initial infection at the root node and tracking the spread of infected individuals. This would yield a similar model but only with the bizarre restriction that individuals cannot recover until all those they have infected have already recovered. Moreover, it is not sufficient to track the overall number of nodes with $0,1,2$ child nodes as the precise tree structure is needed. The dynamics also occur throughout the whole tree, not only at leaf nodes or those nodes at the maximum depth. 

Galton-Watson (GW) trees and Cayley trees have also been used to describe the topology of neurons, see for example \cite{vormberg2017universal,lin2018modelling,liao2023topology}. However these works assume that branches either bifurcate or terminate, combining a chain of unitary nodes into a single edge. This is faithful to the branching topology of the neurons but loses information about the length of such paths that is preserved in the segment discretisation of \cite{nugent2026construction}. 

This particular combination of features presents some interesting mathematical challenges and modelling opportunities that we explore in this paper. The following Section \ref{Section: Model construction} gives a more detailed mathematical description of the model and shows it cannot be reduced to a simpler node-counting process. Section \ref{Section: Coupling} then uses coupling arguments to study the process in extreme parameter regimes, as well as discussing the possibility of extinction. While these parameter regimes are less biologically realistic they give some intuition about the model's behaviour and the coupling arguments themselves provide a useful tool in later parts of the paper. We then focus on the stationary distribution of the process: in Section \ref{Section: Critical retraction rate} we give a heuristic argument that provides a candidate critical retraction rate $r^*=g+\sqrt{2bg}$, suggesting that a stationary distribution will exist if $r\geq r^*$. This is then confirmed in Section \ref{Section: Stationary distribution} which also studies properties of the stationary distribution by matching the distribution to that of a subcritical Galton Watson process. This analysis suggests that the stationary distribution is unlikely to capture the distribution of real neuron morphologies. Section \ref{Section: Depth-varying parameters} extends the model and stationary analysis to the case where parameters $g,b,r$ vary with tree-depth. Using this depth-varying version we fit the rate parameters to various datasets from NeuroMorpho.org in Section \ref{Section: parameter fitting}. The fitting is successful for certain dendrite types, such as the basal dendrites of pyramidal neurons, but unsuccessful for others, such as the corresponding apical dendrites. This indicates that the $r\geq r^*$ parameter regime and stationary distribution accurately capture certain types of dendrites but other may lie in the $r< r^*$ parameter regime. In Section \ref{Section: supercritical} we give several results on the transience of the process in this parameter regime, showing that the model therefore predicts unbounded growth. As dendrites do not continue to grow indefinitely we explore in Section \ref{Section: slow down} a `slowdown' in which event rates are slowed to zero, fixing the neuron. We conclude with a discussion in Section \ref{section: discussion}. Some parts of proofs and alternative approaches or examples have been moved to the appendices for readability. 

Readers interested primarily in biological applications may wish to follow the model definition up to Section 2.1, then proceed to the analysis of the stationary distribution in Sections 5-7, then to the slowdown in Section 9 and discussion. 

\section{Model definition} \label{Section: Model construction}

As discussed above, the model we consider is an adaptation of the segment discretisation described in \cite[Section 4.2]{nugent2026construction}, which produces a binary rooted tree. There are many possible characterisations of tree networks, we use the following definition. 

\begin{definition}
    A directed graph $T=(V,E)$ is a binary rooted tree if 
    \begin{enumerate}[label=\alph*)]
        \item It has exactly one node, referred to as the root node, with in-degree zero. 
        \item There exists a unique directed path from the root node to every other node. 
        \item Every node has an out-degree of $0,1$ or $2$. 
    \end{enumerate}
    For a node $v\in V$ in the tree we refer to the number of edges in the path from the root node to $v$ as the depth of $v$. 
\end{definition}

A node is called a \textit{leaf node} if it has out-degree zero. A node with out-degree 1 or 2 is called a \textit{parent node} and the nodes connected to it are called its \textit{child nodes}. If a parent node has two child nodes we refer to them as \textit{sibling nodes}. In addition, we consider the tree to be binary so that each node has two possible child nodes, called the left and right child respectively. For a node $v$ denote by $v_p$ its parent node, $v_s$ its sibling node and by $v_l,v_r$ its left and right child nodes respectively. 

The root node is denoted by $\circ$. For all other nodes $v\in V$ there is a unique path from $\circ$ to $v$. Each step in this path increases the depth by 1, meaning we travel from a parent node to either its left or right child nodes. The path may therefore be specified by this sequence of left or right choices, giving a binary representation of each node. Due to the known structure of the tree it is not necessary to specify its edge set explicitly, we may define a tree by specifying only which nodes are present. In addition, when specifying the dynamics on the tree we do so in terms of added or removed nodes and assume that the edge set of the tree is updated appropriately. 
Denote this space of left/right labelled trees by $\mathcal{T}$. The dynamics described above form a jump process on the space $\mathcal{T}$. A summary of notations can be found in Appendix \ref{Section: Summary of notation}. 

\begin{remark}
    We refer to the depth $d\geq0$ rather than the generation number, as in a GW process or similar, as the tree does not evolve generation-by-generation. Instead nodes at all tree depths are active throughout. 
\end{remark}

Note that growth events occur at a rate $g$ per leaf node. Each child (left or right) is produced with probability $1/2$, so there is no bias towards left- or right-sided growth, meaning that each child node is produced at a rate $g/2$.  

We have so far not mentioned the dynamics at the root node. One option is to treat the root node in the same manner as another: if it is active it may retract. This creates the possibility of all nodes retracting and the process becoming extinct. Alternatively we may remove the possibility of the root node retracting and thus remove the possibility of the process becoming extinct. We focus mainly on the version without extinction, but there is some discussion of the extinction case in Section \ref{Section: Coupling} and Section \ref{Section: Extinction}. As the processes only differ at a single node many results hold in both cases. However, the possibility of extinction creates significant differences in the long-term behaviour. 

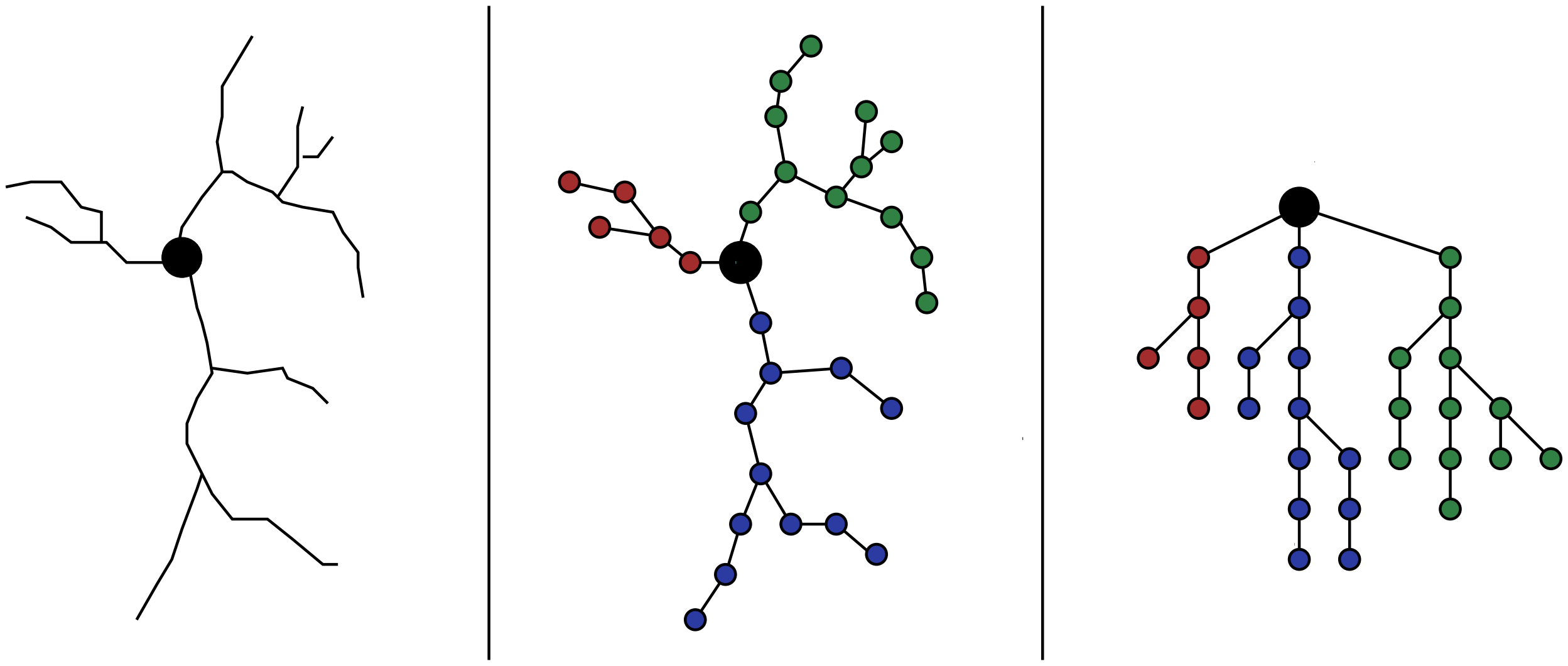
\begin{figure}[!ht]
\centering
\resizebox{\textwidth}{!}{
\begin{circuitikz}
\tikzstyle{every node}=[font=\fontsize{18.2pt}{23.7pt}\selectfont]
\draw [ fill={rgb,255:red,0; green,0; blue,0}, fill opacity=1] (6.125,6.875) circle (0.5cm);
\draw [short] (34.25,9.25) -- (34.25,9.25);
\draw [ line width=2pt ] (6.25,6.875) -- (6.5,5.625) -- (6.625,5.25) -- (6.75,4.75) -- (6.875,4) -- (6.5,3.375) -- (6.25,2.75) -- (6.25,2.25) -- (6.625,1.5) -- (6.5,1.125) -- (6.125,0.125) -- (5.875,-0.625) -- (5.5,-1.25) -- (5,-2.125);
\draw [ line width=2pt ] (6.625,1.5) -- (6.875,1) -- (7.375,0.375) -- (7.875,0.375) -- (8.25,0.375) -- (8.875,-0.125) -- (9.625,-0.75) -- (10,-0.75);
\draw [ line width=2pt ] (6.875,4.125) -- (7.75,4) -- (8.625,4.125) -- (8.75,3.875) -- (9.375,3.625) -- (9.75,3.25);
\draw [ line width=2pt ] (6,6.75) -- (4.75,6.75) -- (4.25,7.25) -- (3.375,7.25) -- (2.875,7.625) -- (2.25,7.875);
\draw [ line width=2pt ] (1.75,8.625) -- (2.375,8.75) -- (3.125,8.75) -- (3.625,8.125) -- (4.125,8) -- (4.125,7.25);
\draw [ line width=2pt ] (6,7) -- (6.125,7.625) -- (6.625,8.375) -- (7.125,9) -- (7,9.75) -- (7.125,10.375) -- (7.125,11.125) -- (7.5,11.75) -- (7.875,12.375);
\draw [ line width=2pt ] (7.125,9) -- (7.375,9) -- (7.75,8.75) -- (8.375,8.5) -- (8.625,8.25) -- (9.125,8.125) -- (9.875,8) -- (10.125,7.5) -- (10.5,7) -- (10.5,6.625) -- (10.625,5.875);
\draw [ line width=2pt ] (8.5,8.375) -- (9,9.125) -- (9,9.625) -- (9,10.125) -- (9.125,10.625);
\draw [ line width=2pt ] (9.125,9.375) -- (9.5,9.375) -- (9.875,9.875);
\draw [ fill={rgb,255:red,0; green,0; blue,0}, fill opacity=1, line width=2pt ] (20,6.75) circle (0.5cm);
\draw [ color={rgb,255:red,73; green,178; blue,180}, draw opacity=1, line width=2pt, short] (19.875,6.75) -- (19.875,6.75);
\draw [line width=2pt, short] (27,2.375) -- (27,2.375);
\draw [line width=2pt, short] (20,6.75) -- (20.5,5.25);
\draw [line width=2pt, short] (20.5,5.25) -- (20.75,4);
\draw [line width=2pt, short] (20.75,4) -- (22.5,4.125);
\draw [line width=2pt, short] (22.5,4.125) -- (23.75,3.125);
\draw [line width=2pt, short] (20.75,4) -- (20.125,3);
\draw [line width=2pt, short] (20.125,3) -- (20.5,1.5);
\draw [line width=2pt, short] (20.5,1.5) -- (20,0.25);
\draw [line width=2pt, short] (20,0.25) -- (19.625,-1);
\draw [line width=2pt, short] (19.625,-1) -- (18.875,-2.125);
\draw [line width=2pt, short] (20.5,1.5) -- (21.25,0.25);
\draw [line width=2pt, short] (21.25,0.25) -- (22.375,0.25);
\draw [line width=2pt, short] (22.375,0.25) -- (23.25,-0.5);
\draw [line width=2pt, short] (19.875,6.875) -- (20.25,8);
\draw [line width=2pt, short] (20.25,8) -- (21.125,9);
\draw [line width=2pt, short] (21.125,9) -- (20.875,10.375);
\draw [line width=2pt, short] (20.875,10.375) -- (21,11.25);
\draw [line width=2pt, short] (21,11.25) -- (21.75,12.125);
\draw [line width=2pt, short] (21.125,9) -- (22.375,8.375);
\draw [line width=2pt, short] (22.375,8.375) -- (23,9.125);
\draw [line width=2pt, short] (23,9.125) -- (23.75,9.75);
\draw [line width=2pt, short] (23,9.125) -- (23.125,10.5);
\draw [line width=2pt, short] (22.5,8.375) -- (23.875,7.875);
\draw [line width=2pt, short] (23.875,7.875) -- (24.5,6.875);
\draw [line width=2pt, short] (24.5,6.875) -- (24.625,5.75);
\draw [line width=2pt, short] (19.75,6.75) -- (18.75,6.75);
\draw [line width=2pt, short] (18.75,6.75) -- (18,7.375);
\draw [line width=2pt, short] (18,7.375) -- (17.125,8.5);
\draw [line width=2pt, short] (18.125,7.375) -- (16.5,7.625);
\draw [line width=2pt, short] (16.875,8.5) -- (15.75,8.75);
\draw [ fill={rgb,255:red,44; green,59; blue,162}, fill opacity=1, line width=2pt ] (20.5,5.25) circle (0.25cm);
\draw [ fill={rgb,255:red,44; green,59; blue,162}, fill opacity=1, line width=2pt ] (20.75,4) circle (0.25cm);
\draw [ fill={rgb,255:red,44; green,59; blue,162}, fill opacity=1, line width=2pt ] (22.5,4.125) circle (0.25cm);
\draw [ fill={rgb,255:red,44; green,59; blue,162}, fill opacity=1, line width=2pt ] (23.75,3.125) circle (0.25cm);
\draw [ fill={rgb,255:red,44; green,59; blue,162}, fill opacity=1, line width=2pt ] (20.125,3) circle (0.25cm);
\draw [ fill={rgb,255:red,44; green,59; blue,162}, fill opacity=1, line width=2pt ] (20.5,1.5) circle (0.25cm);
\draw [ fill={rgb,255:red,44; green,59; blue,162}, fill opacity=1, line width=2pt ] (21.25,0.25) circle (0.25cm);
\draw [ fill={rgb,255:red,44; green,59; blue,162}, fill opacity=1, line width=2pt ] (22.375,0.25) circle (0.25cm);
\draw [ fill={rgb,255:red,44; green,59; blue,162}, fill opacity=1, line width=2pt ] (23.375,-0.5) circle (0.25cm);
\draw [ fill={rgb,255:red,44; green,59; blue,162}, fill opacity=1, line width=2pt ] (20,0.25) circle (0.25cm);
\draw [ fill={rgb,255:red,44; green,59; blue,162}, fill opacity=1, line width=2pt ] (19.625,-1) circle (0.25cm);
\draw [ fill={rgb,255:red,44; green,59; blue,162}, fill opacity=1, line width=2pt ] (18.875,-2.125) circle (0.25cm);
\draw [ fill={rgb,255:red,49; green,129; blue,69}, fill opacity=1, line width=2pt ] (20.25,8) circle (0.25cm);
\draw [ fill={rgb,255:red,49; green,129; blue,69}, fill opacity=1, line width=2pt ] (21.125,9) circle (0.25cm);
\draw [ fill={rgb,255:red,49; green,129; blue,69}, fill opacity=1, line width=2pt ] (22.375,8.375) circle (0.25cm);
\draw [ fill={rgb,255:red,49; green,129; blue,69}, fill opacity=1, line width=2pt ] (23,9.125) circle (0.25cm);
\draw [ fill={rgb,255:red,49; green,129; blue,69}, fill opacity=1, line width=2pt ] (23.75,9.75) circle (0.25cm);
\draw [ fill={rgb,255:red,49; green,129; blue,69}, fill opacity=1, line width=2pt ] (23.125,10.5) circle (0.25cm);
\draw [ fill={rgb,255:red,49; green,129; blue,69}, fill opacity=1, line width=2pt ] (23.75,7.875) circle (0.25cm);
\draw [ fill={rgb,255:red,49; green,129; blue,69}, fill opacity=1, line width=2pt ] (24.5,6.875) circle (0.25cm);
\draw [ fill={rgb,255:red,49; green,129; blue,69}, fill opacity=1, line width=2pt ] (24.625,5.75) circle (0.25cm);
\draw [ fill={rgb,255:red,49; green,129; blue,69}, fill opacity=1, line width=2pt ] (20.875,10.375) circle (0.25cm);
\draw [ fill={rgb,255:red,49; green,129; blue,69}, fill opacity=1, line width=2pt ] (21,11.25) circle (0.25cm);
\draw [ fill={rgb,255:red,49; green,129; blue,69}, fill opacity=1, line width=2pt ] (21.75,12.125) circle (0.25cm);
\draw [ fill={rgb,255:red,163; green,44; blue,44}, fill opacity=1, line width=2pt ] (18.75,6.75) circle (0.25cm);
\draw [ fill={rgb,255:red,163; green,44; blue,44}, fill opacity=1, line width=2pt ] (18,7.375) circle (0.25cm);
\draw [ fill={rgb,255:red,163; green,44; blue,44}, fill opacity=1, line width=2pt ] (17.125,8.5) circle (0.25cm);
\draw [ fill={rgb,255:red,163; green,44; blue,44}, fill opacity=1, line width=2pt ] (16.5,7.625) circle (0.25cm);
\draw [ fill={rgb,255:red,163; green,44; blue,44}, fill opacity=1, line width=2pt ] (15.75,8.75) circle (0.25cm);
\draw [ fill={rgb,255:red,0; green,0; blue,0}, fill opacity=1] (33.875,8.125) circle (0.5cm);
\draw [line width=2pt, short] (33.875,8) -- (33.875,6.875);
\draw [line width=2pt, short] (33.875,6.875) -- (33.875,5.625);
\draw [line width=2pt, short] (33.875,5.625) -- (32.625,4.375);
\draw [line width=2pt, short] (32.625,4.375) -- (32.625,3.125);
\draw [line width=2pt, short] (33.875,5.625) -- (33.875,4.375);
\draw [line width=2pt, short] (33.875,4.375) -- (33.875,3.125);
\draw [line width=2pt, short] (33.875,3.125) -- (33.875,1.875);
\draw [line width=2pt, short] (33.875,1.875) -- (33.875,0.625);
\draw [line width=2pt, short] (33.875,0.625) -- (33.875,-0.625);
\draw [line width=2pt, short] (33.875,3.125) -- (35.125,1.875);
\draw [line width=2pt, short] (35.125,1.875) -- (35.125,0.625);
\draw [line width=2pt, short] (35.125,0.625) -- (35.125,-0.625);
\draw [ fill={rgb,255:red,44; green,59; blue,162}, fill opacity=1, line width=2pt ] (33.875,6.875) circle (0.25cm);
\draw [ fill={rgb,255:red,44; green,59; blue,162}, fill opacity=1, line width=2pt ] (33.875,5.625) circle (0.25cm);
\draw [ fill={rgb,255:red,44; green,59; blue,162}, fill opacity=1, line width=2pt ] (32.625,4.375) circle (0.25cm);
\draw [ fill={rgb,255:red,44; green,59; blue,162}, fill opacity=1, line width=2pt ] (32.625,3.125) circle (0.25cm);
\draw [ fill={rgb,255:red,44; green,59; blue,162}, fill opacity=1, line width=2pt ] (33.875,4.375) circle (0.25cm);
\draw [ fill={rgb,255:red,44; green,59; blue,162}, fill opacity=1, line width=2pt ] (33.875,3.125) circle (0.25cm);
\draw [ fill={rgb,255:red,44; green,59; blue,162}, fill opacity=1, line width=2pt ] (35.125,1.875) circle (0.25cm);
\draw [ fill={rgb,255:red,44; green,59; blue,162}, fill opacity=1, line width=2pt ] (35.125,0.625) circle (0.25cm);
\draw [ fill={rgb,255:red,44; green,59; blue,162}, fill opacity=1, line width=2pt ] (35.125,-0.625) circle (0.25cm);
\draw [ fill={rgb,255:red,44; green,59; blue,162}, fill opacity=1, line width=2pt ] (33.875,1.875) circle (0.25cm);
\draw [ fill={rgb,255:red,44; green,59; blue,162}, fill opacity=1, line width=2pt ] (33.875,0.625) circle (0.25cm);
\draw [ fill={rgb,255:red,44; green,59; blue,162}, fill opacity=1, line width=2pt ] (33.875,-0.625) circle (0.25cm);
\draw [ color={rgb,255:red,73; green,178; blue,180}, draw opacity=1, line width=2pt, short] (33.75,-0.25) -- (33.75,-0.25);
\draw [line width=2pt, short] (37.625,4.375) -- (38.875,3.125);
\draw [line width=2pt, short] (37.625,1.875) -- (37.625,0.625);
\draw [line width=2pt, short] (37.625,3.125) -- (37.625,1.875);
\draw [line width=2pt, short] (37.625,4.375) -- (37.625,3.125);
\draw [line width=2pt, short] (33.875,8.125) -- (37.625,6.875);
\draw [ fill={rgb,255:red,49; green,129; blue,69}, fill opacity=1, line width=2pt ] (37.625,3.125) circle (0.25cm);
\draw [ fill={rgb,255:red,49; green,129; blue,69}, fill opacity=1, line width=2pt ] (37.625,1.875) circle (0.25cm);
\draw [ fill={rgb,255:red,49; green,129; blue,69}, fill opacity=1, line width=2pt ] (37.625,0.625) circle (0.25cm);
\draw [line width=2pt, short] (37.625,6.875) -- (37.625,5.625);
\draw [line width=2pt, short] (37.625,5.625) -- (37.625,4.375);
\draw [line width=2pt, short] (37.625,5.625) -- (36.375,4.375);
\draw [ fill={rgb,255:red,49; green,129; blue,69}, fill opacity=1, line width=2pt ] (37.625,4.375) circle (0.25cm);
\draw [line width=2pt, short] (36.375,4.375) -- (36.375,3.125);
\draw [line width=2pt, short] (36.375,3.125) -- (36.375,1.875);
\draw [ fill={rgb,255:red,49; green,129; blue,69}, fill opacity=1, line width=2pt ] (36.375,3.125) circle (0.25cm);
\draw [ fill={rgb,255:red,49; green,129; blue,69}, fill opacity=1, line width=2pt ] (36.375,1.875) circle (0.25cm);
\draw [ fill={rgb,255:red,49; green,129; blue,69}, fill opacity=1, line width=2pt ] (36.375,4.375) circle (0.25cm);
\draw [ fill={rgb,255:red,49; green,129; blue,69}, fill opacity=1, line width=2pt ] (37.625,5.625) circle (0.25cm);
\draw [ fill={rgb,255:red,49; green,129; blue,69}, fill opacity=1, line width=2pt ] (37.625,6.875) circle (0.25cm);
\draw [line width=2pt, short] (38.875,3.125) -- (40.125,1.875);
\draw [line width=2pt, short] (38.875,3.125) -- (38.875,1.875);
\draw [ fill={rgb,255:red,49; green,129; blue,69}, fill opacity=1, line width=2pt ] (40.125,1.875) circle (0.25cm);
\draw [ fill={rgb,255:red,49; green,129; blue,69}, fill opacity=1, line width=2pt ] (38.875,1.875) circle (0.25cm);
\draw [ fill={rgb,255:red,49; green,129; blue,69}, fill opacity=1, line width=2pt ] (38.875,3.125) circle (0.25cm);
\draw [line width=2pt, short] (33.875,8.125) -- (31.375,6.875);
\draw [line width=2pt, short] (31.375,6.875) -- (31.375,5.625);
\draw [line width=2pt, short] (31.375,5.625) -- (31.375,4.375);
\draw [line width=2pt, short] (31.375,5.625) -- (30.125,4.375);
\draw [line width=2pt, short] (31.375,4.375) -- (31.375,3.125);
\draw [ fill={rgb,255:red,163; green,44; blue,44}, fill opacity=1, line width=2pt ] (31.375,6.875) circle (0.25cm);
\draw [ fill={rgb,255:red,163; green,44; blue,44}, fill opacity=1, line width=2pt ] (31.375,5.625) circle (0.25cm);
\draw [ fill={rgb,255:red,163; green,44; blue,44}, fill opacity=1, line width=2pt ] (31.375,4.375) circle (0.25cm);
\draw [ fill={rgb,255:red,163; green,44; blue,44}, fill opacity=1, line width=2pt ] (30.125,4.375) circle (0.25cm);
\draw [ fill={rgb,255:red,163; green,44; blue,44}, fill opacity=1, line width=2pt ] (31.375,3.125) circle (0.25cm);
\draw [line width=2pt, short] (13.75,13.125) -- (13.75,-3.125);
\draw [line width=2pt, short] (27.5,13.125) -- (27.5,-3.125);
\end{circuitikz}
}
\caption{Example of a whole neuron modelled as a cell centre connected to three copies of the process, shown in red, blue and green.}
\label{fig:cell centre and copies}
\end{figure}

While it may be biologically unrealistic to consider the neuron as a whole dying out, this becomes more realistic when we interpret the process slightly differently. Rather than taking the root node to be the cell body itself we could consider the root node as the first node of a primary dendritic branch, which connects to the cell body. Neurons typically form with a small number of initial dendrites, which would be represented by a cell body connected to several independent copies of the process. This is visualised in Figure \ref{fig:cell centre and copies}, which shows the cell centre in black and three copies of the process in red, blue and green. In this view it is more natural that a process may become extinct, as this no longer corresponds to the death of the cell but the retraction of a primary dendrite. It also raises the possibility of the cell body having multiple primary dendrites without having to alter the restriction of two children per node, as these multiple primary dendrites would be multiple copies of the process. All statistics of the process would simply be multiplied by this number of primary dendrites, which is three for the example shown in Figure \ref{fig:cell centre and copies}. 

\begin{remark}
    A key concern in \cite{nugent2026construction} is that the neuron should not become disconnected due to retraction. As the model in that case uses continuous paths, there is the possibility that when a parent branch retracts it will cause its child branch to become disconnected. This problem is solved by splitting paths when a branching event occurs into `active' paths above the branching point and an `inactive' path below the branching point. If both child paths retract the inactive path is reactivated. This detail is not required here. Instead the connectivity problem is solved by the essential restriction that only leaf nodes may retract. 
\end{remark}

In the remainder of this section we consider several alternative representations of the process.

\subsection{Graphical construction} \label{Section: graphical construction}

The process is described above through its possible jumps but we may also use a graphical construction, following the approach in \cite[Chapter 1]{liggett1985interacting}. Broadly speaking the idea is to define the process as a thinning of Poisson clocks on the nodes. Before describing this construction we make the following assumption, which holds throughout the remainder of the paper. 

\begin{assumption} \label{Assumption: finite initial condition}
    The initial tree $T_0$ is finite. 
\end{assumption}

At depth $d\geq0$ there are $2^d$ possible nodes. On each possible node place three Poisson processes: one with rate $g/2$, one with rate $b$ and one with rate $r$. Denote by $V_T$ the node set of the tree $T\in\mathcal{T}$. The possible updates correspond to events in each Poisson process. As there are countably many Poisson processes the probability of two events occurring simultaneously is zero.

\begin{itemize}
    \item \textbf{Growth:} When there is an event in the Poisson process with rate $g/2$ at node $v$, add $v$ to $V_T$ iff $v_p\in V_T$ and $v, v_s \notin V_T$. 
    \item \textbf{Branching:} When there is an event in the Poisson process with rate $b$ at node $v$, add $v$ to $V_T$ iff $v_p, v_s \in V_T$ and $v \notin V_T$. 
    \item \textbf{Retraction:} When there is an event in the Poisson process with rate $r$ at node $v$, remove $v$ from $V_T$ iff $v\in V_T$ and $v_l,v_r\notin V_T$. 
\end{itemize}
These conditions correspond to a thinning of the Poisson processes that produces the same outcome as the original process. Under Assumption \ref{Assumption: finite initial condition} the total rate of all events is limited by $(g+b+r) N_t$, where $N_t$ is the total number of nodes at time $t$. The total rate of all events that can increase $N_t$ is also limited by $(b+g)N_t$, so $N_t$ is stochastically dominated by a pure birth process and so $N_t < \infty$ almost surely. For any time interval $[0,t]$ the total event rate is bounded above by $(b+g+r) (\sup_{s<t} N_s) < \infty$. Hence almost surely only finitely many events can occur in $[0,t]$, and so events are well-ordered. 

\subsection{Plane trees and Unlabelled trees}

A plane tree tracks the number of children from each node, here either $0,1$ or $2$ and are typically used for processes such as GW processes \cite{athreya2012branching}. If there are $0$ or $1$ child nodes these are unordered but if there are $2$ child nodes then these are ordered as the first and second child nodes. For any node we can follow its lineage from the root node, tracking at each generation whether we follow child $1$ or $2$, leading to a unique labelling of each node. For a tree $T$ with left/right labelled child nodes let $T_p$ denote the corresponding plane tree. For a given $T_p$ we can recover a possible $T$ by labelling child nodes with no siblings as either right or left (in the case that both children are present they are already labelled with the left node as the first node). This gives $2^{N^{(1)}}$ possible trees $T$ for each $T_p$. Hence if we have a probability distribution $\mu$ over $\mathcal{T}$ such that $\mu(T)=\mu(T')$ whenever $T_p=T_p'$ then we can collect together terms to give a distribution $\bar{\mu}$ over plane trees by
\begin{align*}
    \bar{\mu}(T_p) = 2^{N^{(1)}} \mu(T) \,,
\end{align*}
where $T$ is any tree whose corresponding plane tree is $T_p$. However, the dynamics do not preserve this exchangeability, with a counterexample given in Appendix \ref{Appendix: non-exchangeability}. 

We can also consider a fully unlabelled tree. For a tree $T$ let $T_u$ denote the corresponding fully unlabelled tree. In this case there are many more possible trees $T$ for each $T_u$. Assigning each left/right child node gives $2^{N^{(1)} + N^{(2)}}$ options but in some cases this does not produce a unique tree. Pick a node with two child nodes and swap the labels of these two nodes only. If the subtrees from these nodes are identical then we have not produced a new labelling. An automorphism on $T$ rearranges its vertices without changing the network structure \cite{godsil2001algebraic}, corresponding exactly to a swapping of labels for sibling child nodes. Hence there are $2^{N^{(1)} + N^{(2)}/|\text{Aut}|}$ possible trees $T$ for each $T_u$, where $|\text{Aut}|$ is size of the automorphism group of $T$. The dynamics for unlabelled trees remains the same, growth and retraction at each leaf nodes are rates $g$ and $r$ respectively, and branching at each node with exactly one child node at rate $b$. As there is now no distinction between child nodes, problems of the type presented in Appendix \ref{Appendix: non-exchangeability} are resolved. 

In general we will work with the left/right labelled process, using the notation $T_p$ to refer to plane trees and $T_u$ to unlabelled trees where needed. 

\subsection{Node counting representation} \label{Section: node counts}

At various points it will be convenient to represent the process by counting certain types of nodes in the tree rather than tracking the full process. 

At each depth record the number of nodes with $0,1$ or $2$ child nodes, denoted by $n_d^{(0)},n_d^{(1)},n_d^{(2)}$ respectively. From a tree $T$ this gives a mapping from $T\mapsto \mathcal{N}(T) \in \{\mathbb{N},\mathbb{N},\mathbb{N}\}^{\mathbb{N}}$. For simplicity denote $n_d = n_d^{(0)}+n_d^{(1)}+n_d^{(2)}$ the total number of nodes at depth $d$. 

\begin{definition}
    A sequence $\big(n_d^{(0)},n_d^{(1)},n_d^{(2)}\big)_{d\geq0}$ is called \textit{consistent} if it satisfies
    \begin{align*}
        n_d = n_{d-1}^{(1)} + 2n_{d-1}^{(2)}
    \end{align*}
    for all $d\geq1$. This ensures that the total out-degree of depth $d-1$ matches the total in-degree of depth $d$. 
\end{definition}

\begin{proposition}
    The dynamics preserve consistency. 
\end{proposition}
\begin{proof}
    Consistency arises through a matching of in-degrees and out-degrees. Growth at depth $d-1$ increases both $n_d$ and $n_{d-1}^{(1)}$ by $1$. Branching at depth $d-1$ increases both $n_d$ and $n_{d-1}^{(2)}$ by $1$. Retraction at depth $d$ reduces $n_d$ by $1$ and increases either $n_{d-1}^{(0)}$ or $n_{d-1}^{(1)}$ (but not both) by $1$. Therefore consistency is preserved. 
\end{proof}

We can therefore reduce the state space to the set of consistent sequences. Consistency also allows us to track only two variables per node. Denote $a_d = n_d^{(0)}$ the number of leaf nodes, also called active nodes in the terminology of \cite{nugent2026construction}.

\begin{proposition}
    There is a bijection between sequences of the form $(n_d,a_d)_{d\geq0}$ and consistent sequences of the form $\big(n_d^{(0)},n_d^{(1)},n_d^{(2)}\big)_{d\geq0}$. 
\end{proposition}
\begin{proof}
    By definition we immediately have a mapping from $n_d^{(0)},n_d^{(1)},n_d^{(2)}$ to $a_d, n_d$. For the reverse we have 
    \begin{align*}
        n_d^{(1)} = 2(n_d - a_d) - n_{d+1} ,\quad
        n_d^{(2)} = n_{d+1} - (n_d - a_d) \,.
    \end{align*}
    Hence this mapping is invertible and thus a bijection. 
\end{proof}

\begin{remark}
    The node counting representation does not allow the tree network to become disconnected since we do not explicitly track connections so can always choose an assignment of child nodes to parents nodes due to consistency. This provides one solution to the `branching-retraction' problem discussed in \cite{nugent2026construction}. 
\end{remark}

As with plane trees the dynamics do not reduce onto node counts; this is again discussed in Appendix \ref{Appendix: non-exchangeability}. The key issue is that when a node retracts at depth $d$ the node counts do not tell us if that node has a sibling, meaning we don't know how to update the counts at depth $d-1$. However a convenient heuristic, used in Section \ref{Section: Critical retraction rate}, is to take a random choice of outcomes with
\begin{align*}
    p_d = \frac{2n_{d-1}^{(2)}}{n_{d-1}^{(1)} + 2n_{d-1}^{(2)}} = \frac{2n_{d-1}^{(2)}}{n_d} = \frac{2( n_d - n_{d-1} + a_{d-1} )}{n_d} = 2\bigg(1 - \frac{n_{d-1}-a_{d-1}}{n_d}\bigg) \,,
\end{align*} 
denoting the probability of a retraction at depth $d$ leading to a decrease in $n_{d-1}^{(2)}$.

On the simplest level we count only the total number of nodes and leaf nodes, given by 
\begin{align*}
    N = \sum_{d\geq0} n_d \,, \quad A = \sum_{d\geq0} a_d \,.
\end{align*}
In Table \ref{tab:Jump process for $(A,N)$.} we provide the event rates for jumps in $(A,N)$ under the assumption of exchangeability. 
\begin{table}[H]
    \centering
    \begin{tabular}{|l|p{3cm}|l|}
        \hline
        Event & Effect & Rate \\\hline
        Growth at depths $d\geq0$ & $N\rightarrow N+1$ & $gA$ \\\hline
        Branching at depths $d\geq0$ & $A\rightarrow A+1$ \newline $N\rightarrow N+1$ & $b \big(N+1-2A\big)$ \\\hline
        Retraction ($2\rightarrow1$) at depths $d\geq 1$ & $A\rightarrow A-1$ \newline $N\rightarrow N-1$ & $r K $ \\\hline
        Retraction ($1\rightarrow0$) at depths $d\geq 1$ & $N\rightarrow N-1$ & $rA - r K$ \\\hline
    \end{tabular}
    \caption{Approximation of event rates in terms of $(A,N)$ using the random selection of outcomes after retraction.}
    \label{tab:Jump process for $(A,N)$.}
\end{table}
In Table \ref{tab:Jump process for $(A,N)$.}, $K = \sum_{d\geq1} a_d p_d$. This representation is also used in Section \ref{Section: Critical retraction rate} to estimate the overall growth or decay of the tree, but again does not itself form a Markov process.

For convenience we also define, for $i=0,1,2$, 
\begin{align*}
    N^{(i)} &= \sum_{d\geq0} n_d^{(i)} \,,
\end{align*}
noting that $N^{(0)}=A$. Due to consistency we have the relationships 
\begin{align*}
    N^{(1)} = N+1-2A \,,\quad N^{(2)} = A-1\,,
\end{align*}
hence the triple $(N^{(0)}, N^{(1)}, N^{(2)})$ is equivalent to $(A,N)$ and is also not itself a Markov process. 

\section{Coupling} \label{Section: Coupling}

We begin our analysis of the model with several coupling arguments to demonstrate monotonicity of the process and the effect of changing parameters $b,g,r$. These will be useful later in studying the process with extinction and examining critical parameter values.  To do so we first introduce the idea of a valid subtree and a comparison between trees. 

\begin{definition} \label{Eqn: preceq def}
    Let $T'$ be a binary rooted tree and let $T$ be a subtree of $T'$. We call $T$ a valid subtree if it contains the root node of $T'$ and is connected. In addition, $T \preceq T'$ if there is a mapping $\varphi:V_T \to V_{T'}$ with $\varphi(\circ)=\circ$ and $\varphi(v_p)=\varphi(v)_p$ (meaning $\varphi$ preserves the tree structure) that is injective. For labelled trees this means there is a relabelling of left/right child nodes of $T$ such that the relabelled $T$ is a valid subtree of $T'$. 
\end{definition}

The following coupling arguments are proven for unlabelled trees to avoid the following difficulty: consider $T$ a subtree of $T'$ in which a node $v_p$ has the child node $v_l$ in $T'$ and no child nodes in $T$. If we used the graphical construction to couple these processes then a growth event in $T$ could add the node $v_r$, breaking the subtree inclusion. To avoid this we consider the unlabelled trees in which there is no left/right distinction and a growth event in $T$ would leave both $T$ and $T'$ with one unlabelled child node. 

\begin{lemma} \label{Lemma: Subtree coupling}
    Let $T_u$ and $T_u'$ be two copies of the process on unlabelled trees with $(T_u)_0 \preceq (T_u')_0$. Then there exists a coupling such that $(T_u)_t \preceq (T_u')_t$ for all $t\geq0$. 
\end{lemma}
\begin{proof}
    Assume at time $t$ that $(T_u)_t \preceq (T_u')_t$, hence there exists a mapping $\varphi: V_T \to V_{T'}$ as described in Definition \ref{Eqn: preceq def}. We couple the processes by assigning exponential clocks to nodes in both trees which are replaced after an event. For a node $v \in T$ let $k_v$ denote its number of child nodes and let $k_{\varphi(v)}$ denote the number of child nodes of $\varphi(v)$. Since $\varphi$ is injective $k_v\leq k_{\varphi(v)}$. 

    Firstly, note that retraction clocks are never placed on the root node in either process. Secondly, events outside the range $\varphi(V_T) = \{\varphi(v): v \in V_T\}$, occurring at their usual rates, affect only $T'$ and therefore cannot break the inclusion. As discussed in Section \ref{Section: graphical construction} there are an almost surely finite number of events in any finite time window, therefore it is sufficient to consider the first clock to ring (out of all clocks) that affects $V_T$ or $\varphi(V_T)$. Clocks are assigned to these nodes in the following ways: 
    \begin{itemize}
        \item Case 1: shared clocks. Where nodes $k_v = k_{\varphi(v)}$ assign shared clocks. If $k_v=0$ assign a clock with rate $g$ and a clock with rate $r$. If $k_v=1$ assign a clock with rate $b$. If $k_v=2$ assign no clocks. If any shared clock is the first to ring then make the same update to both trees, preserving the inclusion. 
        \item Case 2: $k_v=0, k_{\varphi(v)} = 1$. Assign a clock with rate $g$ and a clock with rate $r$ to $v$, and a clock with rate $b$ to $\varphi(v)$. If one of the clocks on $v$ is the first to ring then either it will be removed or $k_v$ will increase to 1. In the latter case, map the new child node to the existing child of $\varphi(v)$. If the clock on $\varphi(v)$ is the first to ring then $k_{\varphi(v)}$ will increase to 2, also preserving the inclusion. 
        \item Case 3: $k_v=0, k_{\varphi(v)} = 2$. Assign a clock with rate $g$ and a clock with rate $r$ to $v$. As above if one of the clocks on $v$ is the first to ring then either it will be removed or $k_v$ will increase to 1, in the latter case map the new child node to either of the existing children of $\varphi(v)$. 
        \item Case 4: $k_v=1, k_{\varphi(v)} = 2$. Assign a clock with rate $b$ to $v$. If this clock is the first to ring $k_v$ will increase to 2. Map the new child node to the child node of $\varphi(v)$ not in $\varphi(V_T)$, again preserving the inclusion.
    \end{itemize}
    This exactly reproduces the required dynamics for each process, giving a coupling of the two processes that preserves the inclusion.  
\end{proof}
\begin{remark}
    In \cite{liggett1985interacting} a common coupling, used to show similar results to Lemma \ref{Lemma: Subtree coupling}, is to allow the two processes to evolve independently until they first meet in the same state, then stay together. Such a coupling would not work in this case as the trees would not necessarily need to overlap before the inclusion is broken. However, the coupling above does ensure that if the processes overlap they would remain together as all clocks would be shared.
\end{remark}

We next consider monotonicity in each of the model parameters. 

\begin{proposition} \label{Prop: b coupling}
    Let $T_u,T_u'$ be two versions of the unlabelled tree process with branching rates $b,b'$ respectively, where $b'>b$. Assume that $(T_u)_0 \preceq (T_u')_0$. Then there exists a coupling of $T_u$ and $T_u'$ such that $(T_u)_t \preceq (T_u')_t$ for all $t\geq0$. 
\end{proposition}
\begin{proof}
    The proof follows a very similar form to that of Lemma \ref{Lemma: Subtree coupling} so we proceed immediately to the four cases considered. 
    \begin{itemize}
        \item Case 1: shared clocks. Where nodes $k_v = k_{\varphi(v)}$ assign some shared and some non-shared clocks. If $k_v=0$ assign a shared clock with rate $g$ and a shared clock with rate $r$. If $k_v=1$ assign a shared clock with rate $b$ and a non-shared clock to $\varphi(v)$ with rate $b'-b$. If $k_v=2$ assign no clocks. If any shared clock is the first to ring then make the same update to both trees, preserving the inclusion. If the non-shared clock on $\varphi(v)$ is the first to ring then add a second child node to $\varphi(v)$ and leave $T$ unchanged. 
        \item Case 2: $k_v=0, k_{\varphi(v)} = 1$. Assign a clock with rate $g$ and a clock with rate $r$ to $v$, and a clock with rate $b'$ to $\varphi(v)$. If one of the clocks on $v$ is the first to ring then either it will be removed or $k_v$ will increase to 1, in the latter case map the new child node to the existing child of $\varphi(v)$. If the clock on $\varphi(v)$ is the first to ring then $k_{\varphi(v)}$ will increase to 2, also preserving the inclusion. 
        \item Case 3: $k_v=0, k_{\varphi(v)} = 2$. As in Lemma \ref{Lemma: Subtree coupling}.
        \item Case 4: $k_v=1, k_{\varphi(v)} = 2$. As in Lemma \ref{Lemma: Subtree coupling}.
    \end{itemize}
    Again this reproduces the required dynamics for each process, giving a coupling of the two processes that preserves the inclusion.  
\end{proof}

Similar constructions can be used to show the following.

\begin{proposition} \label{Prop: g coupling}
    Let $T_u,T_u'$ be two versions of the unlabelled tree process with growth rates $g,g'$ respectively, where $g'>g$. Assume that $(T_u)_0 \preceq (T_u')_0$. Then there exists a coupling of $T_u$ and $T'_u$ such that $(T_u)_t \preceq (T_u')_t$ for all $t\geq0$. 
\end{proposition}

\begin{proposition} \label{Prop: r coupling}
    Let $T_u,T_u'$ be two versions of the unlabelled tree process with retraction rates $r,r'$ respectively, where $r'<r$. Assume that $(T_u)_0 \preceq (T_u')_0$. Then there exists a coupling of $T_u$ and $T_u'$ such that $(T_u)_t \preceq (T_u')_t$ for all $t\geq0$. 
\end{proposition}

Since Definition \ref{Eqn: preceq def} applies to both left/right labelled and unlabelled trees, and event rates are identical between left and right child nodes, the coupling lemmas above also hold for our standard left/right labelled trees. From a coupled unlabelled processes, assign each child node created by a growth event the left/right label independently, uniformly at random and assign a child node created by a branching event the other label. 

In the case that extinction is permitted all proofs are essentially the same and we have the following corollary. 

\begin{corollary} \label{Cor: monotonicity in parameters}
    For a given $T_0$, the probability of extinction starting from $T_0$ is monotonically decreasing in $b$ and $g$ and monotonically increasing in $r$. 
\end{corollary}

\subsection{Limiting processes} \label{Section: limiting processes}

Following the monotonicity in parameters observed through the coupling arguments above we study the limiting processes as each parameter is set to $0$ or diverges to $+\infty$.

\subsubsection{Branching rate} \label{Section: branching rate limits}

Perhaps the most interesting parameter in this case is the branching rate $b$ as the potential for branching is always limited by the restriction that nodes may not have more than two child nodes. 

When $b=0$ no new branches can be created but each branch can still grow and retract. Before proceeding we clarify what is meant by a `branch' of a tree $T$ this context. 

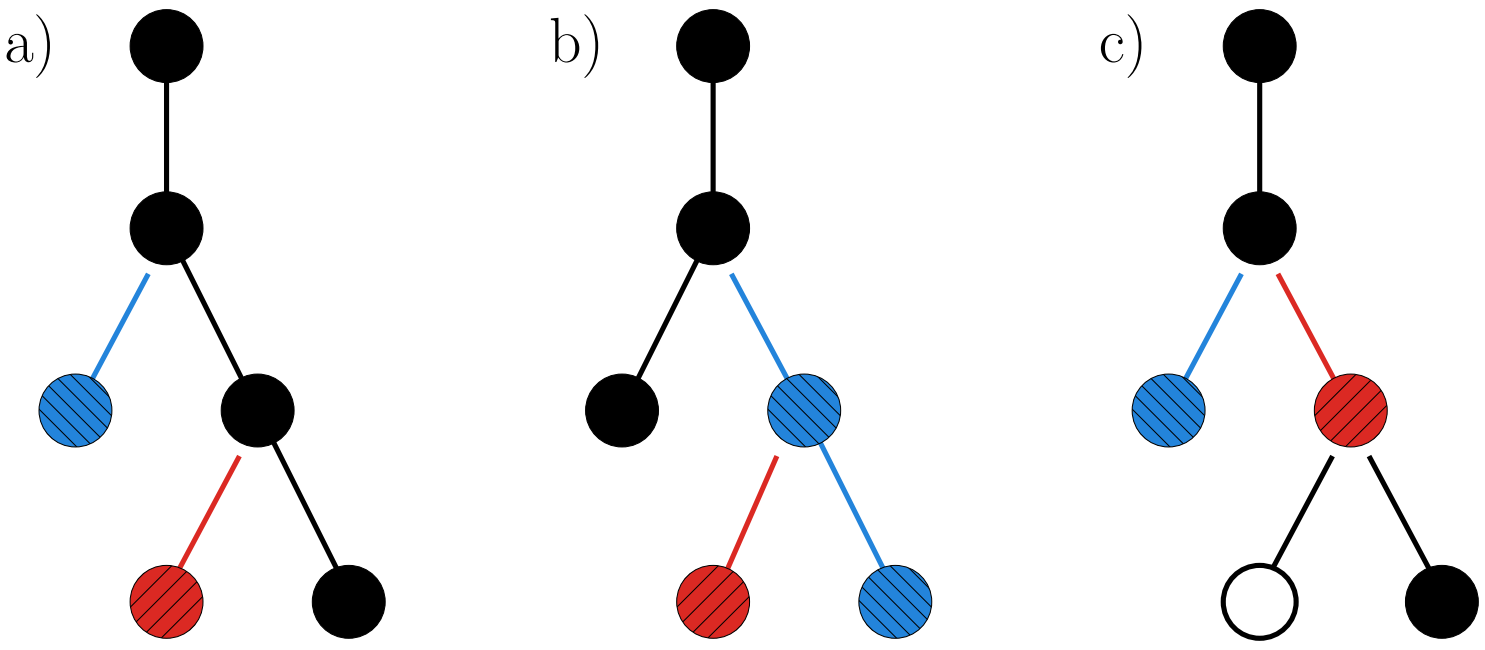
\begin{figure}[!ht]
\centering
\resizebox{0.6\textwidth}{!}{
\begin{circuitikz}
    \tikzstyle{every node}=[font=\fontsize{27.9pt}{36.2pt}\selectfont]
    \draw [ color={rgb,255:red,219; green,41; blue,35}, draw opacity=1, line width=2pt, short] (15.875,3.125) -- (15,1.125);
    \draw [ color={rgb,255:red,35; green,132; blue,219}, draw opacity=1, line width=2pt, short] (16.25,3.75) -- (17.5,1.25);
    \draw [ color={rgb,255:red,35; green,132; blue,219}, draw opacity=1, line width=2pt, short] (15.25,5.625) -- (16.25,3.75);
    \draw [ color={rgb,255:red,219; green,41; blue,35}, draw opacity=1, line width=2pt, short] (8.5,3.125) -- (7.5,1.25);
    \draw [ color={rgb,255:red,35; green,132; blue,219}, draw opacity=1, line width=2pt, short] (7.25,5.625) -- (6.25,3.75);
    \draw [ fill={rgb,255:red,35; green,132; blue,219}, fill opacity=1] (6.25,3.75) circle (0.5cm);
    \begin{scope}
    \clip (6.25,3.75) circle (0.5cm);
    \foreach \x in {-0.50,-0.34,...,0.50} {
      \draw[rotate around={45:(6.25,3.75)}] ([xshift=\x cm]6.25,3.25) -- ([xshift=\x cm]6.25,4.25);
    }
    \end{scope}
    \draw [ fill={rgb,255:red,219; green,41; blue,35}, fill opacity=1] (7.5,1.125) circle (0.5cm);
    \begin{scope}
    \clip (7.5,1.125) circle (0.5cm);
    \foreach \x in {-0.50,-0.30,...,0.50} {
      \draw[rotate around={-45:(7.5,1.125)}] ([xshift=\x cm]7.5,0.625) -- ([xshift=\x cm]7.5,1.625);
    }
    \end{scope}
    \draw [line width=2pt, short] (7.5,8.625) -- (7.5,6.25);
    \draw [line width=2pt, short] (7.5,6.25) -- (8.75,3.75);
    \draw [line width=2pt, short] (8.75,3.75) -- (10,1.25);
    \draw [ fill={rgb,255:red,0; green,0; blue,0}, fill opacity=1] (15,8.75) circle (0.5cm);
    \draw [ fill={rgb,255:red,0; green,0; blue,0}, fill opacity=1] (15,6.25) circle (0.5cm);
    \draw [ fill={rgb,255:red,35; green,132; blue,219}, fill opacity=1] (16.25,3.75) circle (0.5cm);
    \begin{scope}
    \clip (16.25,3.75) circle (0.5cm);
    \foreach \x in {-0.50,-0.34,...,0.50} {
      \draw[rotate around={45:(16.25,3.75)}] ([xshift=\x cm]16.25,3.25) -- ([xshift=\x cm]16.25,4.25);
    }
    \end{scope}
    \draw [ fill={rgb,255:red,0; green,0; blue,0}, fill opacity=1] (13.75,3.75) circle (0.5cm);
    \draw [ fill={rgb,255:red,35; green,132; blue,219}, fill opacity=1] (17.5,1.125) circle (0.5cm);
    \begin{scope}
    \clip (17.5,1.125) circle (0.5cm);
    \foreach \x in {-0.50,-0.34,...,0.50} {
      \draw[rotate around={45:(17.5,1.125)}] ([xshift=\x cm]17.5,0.625) -- ([xshift=\x cm]17.5,1.625);
    }
    \end{scope}
    \draw [ fill={rgb,255:red,219; green,41; blue,35}, fill opacity=1] (15,1.125) circle (0.5cm);
    \begin{scope}
    \clip (15,1.125) circle (0.5cm);
    \foreach \x in {-0.50,-0.30,...,0.50} {
      \draw[rotate around={-45:(15,1.125)}] ([xshift=\x cm]15,0.625) -- ([xshift=\x cm]15,1.625);
    }
    \end{scope}
    \draw [line width=2pt, short] (15,8.625) -- (15,6.25);
    \draw [line width=2pt, short] (15,6.25) -- (13.75,3.75);
    \draw [ fill={rgb,255:red,0; green,0; blue,0}, fill opacity=1] (7.5,8.75) circle (0.5cm);
    \draw [ fill={rgb,255:red,0; green,0; blue,0}, fill opacity=1] (7.5,6.25) circle (0.5cm);
    \draw [ fill={rgb,255:red,0; green,0; blue,0}, fill opacity=1] (8.75,3.75) circle (0.5cm);
    \draw [ fill={rgb,255:red,0; green,0; blue,0}, fill opacity=1] (10,1.125) circle (0.5cm);
    \draw [line width=2pt, short] (23.5,3.125) -- (22.5,1.25);
    \draw [ color={rgb,255:red,35; green,132; blue,219}, draw opacity=1, line width=2pt, short] (22.25,5.625) -- (21.25,3.75);
    \draw [ fill={rgb,255:red,35; green,132; blue,219}, fill opacity=1] (21.25,3.75) circle (0.5cm);
    \begin{scope}
    \clip (21.25,3.75) circle (0.5cm);
    \foreach \x in {-0.50,-0.34,...,0.50} {
      \draw[rotate around={45:(21.25,3.75)}] ([xshift=\x cm]21.25,3.25) -- ([xshift=\x cm]21.25,4.25);
    }
    \end{scope}
    \draw [ fill={rgb,255:red,255; green,255; blue,255}, fill opacity=1, line width=2pt ] (22.5,1.125) circle (0.5cm);
    \draw [line width=2pt, short] (22.5,8.625) -- (22.5,6.25);
    \draw [ color={rgb,255:red,219; green,41; blue,35}, draw opacity=1, line width=2pt, short] (22.75,5.625) -- (23.75,3.75);
    \draw [line width=2pt, short] (24,3.125) -- (25,1.25);
    \draw [ fill={rgb,255:red,0; green,0; blue,0}, fill opacity=1] (22.5,8.75) circle (0.5cm);
    \draw [ fill={rgb,255:red,0; green,0; blue,0}, fill opacity=1] (22.5,6.25) circle (0.5cm);
    \draw [ fill={rgb,255:red,219; green,41; blue,35}, fill opacity=1] (23.75,3.75) circle (0.5cm);
    \begin{scope}
    \clip (23.75,3.75) circle (0.5cm);
    \foreach \x in {-0.50,-0.30,...,0.50} {
      \draw[rotate around={-45:(23.75,3.75)}] ([xshift=\x cm]23.75,3.25) -- ([xshift=\x cm]23.75,4.25);
    }
    \end{scope}
    \draw [ fill={rgb,255:red,0; green,0; blue,0}, fill opacity=1] (25,1.125) circle (0.5cm);
    \node [font=\fontsize{27.9pt}{36.2pt}\selectfont, inner xsep=0.080cm, inner ysep=0.085cm, rounded corners=0.020cm] at (20.625,8.75) {c)};
    \node [font=\fontsize{27.9pt}{36.2pt}\selectfont, inner xsep=0.080cm, inner ysep=0.085cm, rounded corners=0.020cm] at (5.625,8.75) {a)};
    \node [font=\fontsize{27.9pt}{36.2pt}\selectfont, inner xsep=0.080cm, inner ysep=0.085cm, rounded corners=0.020cm] at (13.125,8.75) {b)};
\end{circuitikz}
}
\caption{Demonstration of three different separations of a tree into possible branches.}
\label{fig:alernative branches}
\end{figure}

Beginning at a leaf node and working backwards it is clear that, where no sibling nodes are present, the parent and child nodes should be in the same branch. However, when we reach a parent with two child nodes it is unclear how to proceed. Several options are shown in Figure \ref{fig:alernative branches}. Panels a) and b) show examples in which parent nodes join one of their child nodes' branches. However, there is no clear means to choose between these options as without knowing the history of the process we cannot determine which branch is the `primary' branch. Even in a single image of a neuron it may not be possible to identify primary and secondary dendrites from topological information alone.

Following the setup in \cite{nugent2026construction} we would instead create a new branch each time there is a parent with two child nodes, leading to the separation shown in panel c) of Figure \ref{fig:alernative branches}. In this case there is a unique separation into branches. Denote these branch lengths (given by the number of edges in each branch) by $\{\ell_1,\dots,\ell_k\}$. Note that if the root node has two child nodes then the branch consisting of the root node only will have length 0. This branch is not considered in the list of branch lengths. 

When $b=0$ branches that end in leaf nodes (called `active' branches in the terminology of \cite{nugent2026construction}) will increase and decrease via growth and retraction respectively. From the set of branch lengths $\{\ell_1,\dots,\ell_k\}$ let $\mathcal{I} \subseteq \{1,\dots,k\}$ be the indices of those branches ending in leaf nodes. With probability 
\begin{align*}
    \max\left(1-\prod_{i \in \mathcal{I}} \left(\frac{r}{g}\right)^{\ell_i} \,, 0\right)
\end{align*}
at least one of these initially active branches does not hit length 0 and the process becomes infinitely large. Otherwise each of these active branches will eventually hit length 0, that is they will be fully retracted. Other branches that previously ended in branch points may now end in leaf nodes and become active. For the process to hit the state $\circ$ all branches must retract, 
and from this point onwards the process is a single random walk on the length of this last remaining path. If extinction is possible it will therefore occur with probability
\begin{align*}
    \mathbb{P}(\text{extinction}\,|\,T_0 = T) = \min\left(\left(\frac{r}{g}\right)\prod_{i=1}^k \left(\frac{r}{g}\right)^{\ell_i} \,, 1\right) = \min\left(\left(\frac{r}{g}\right)^N \,, 1\right) \,,
\end{align*}
when $b=0$. 

To examine the limit $b\to\infty$ consider the generator of the process, which can be separated into two parts,
\begin{align*}
    \mathcal{L} = \mathcal{L}_{r,g} + b \mathcal{L}_{b} \,,
\end{align*}
where $\mathcal{L}_{r,g}$ contains all growth and retraction events and $\mathcal{L}_b$ contains all branching events. Since $r$ and $g$ are not varied $\mathcal{L}_{r,g}$ remains constant. As we aim to send $b\rightarrow\infty$ this timescale separation is a singular perturbation of the form considered in \cite{yin2012continuous,yin2004two}. In such cases the `slow' process (growth and retraction) evolves as if the `fast' process (branching) were in its stationary distribution. Here the stationary distribution places all mass on the state in which branching has occurred, hence the process evolves as if all possible branching events occur immediately. 

This has several consequences. Firstly, any nodes with exactly one child immediately acquire a second through a branching event. Secondly, growth events are immediately followed by branching events and so have the form below. Recall that $n_d^{(i)}$ counts the number of nodes at depth $d$ with $i$ child nodes. Below we include only the rows $d$ and $d+1$ as all others are unaffected.
\begin{align} \label{Eqn: double growth events}
    \begin{pmatrix}
        n_d^{(0)} & 0 & n_d^{(2)} \\ n_{d+1}^{(0)} & 0 & n_{d+1}^{(2)}
    \end{pmatrix}
    \rightarrow 
    \begin{pmatrix}
        n_d^{(0)}-1 & 0 & n_d^{(2)}+1 \\ n_{d+1}^{(0)}+2 & 0 & n_{d+1}^{(2)} 
    \end{pmatrix} \,.
\end{align}
This means that the number of nodes with exactly one child is always zero. Thirdly, if a retraction event creates the possibility of branching then this event occurs immediately and the retraction is undone. However, as there are no nodes with exactly one child, retraction always creates the possibility of branching and therefore retraction is always undone. 

The only exception to this is the possible retraction of the root node if extinction is permitted, although this can only occur if $T_0=\circ$. Therefore if extinction is possible it occurs with probability 
\begin{align*}
    \mathbb{P}(\text{extinction}\,|\,T_0)\xrightarrow[b\rightarrow\infty]{} 
    \begin{cases}
        r/(r+g) & \text{if } T_0=\circ \,, \\
        0 & \text{if otherwise.} 
    \end{cases}
\end{align*}

If extinction is not permitted, the only events in the limiting process are growth events of the form \eqref{Eqn: double growth events}. The limiting process therefore grows without bound. 

This implies that as $b\rightarrow\infty$, the probability of extinction converges to either $r/(r+g)$ (for $T_0=\circ$) or zero (for $T_0\neq \circ$), both of which are strictly less than $1$. Hence eventually the extinction probability must itself become, and remain, strictly less than $1$. 

Combining both extremes we have 
\begin{align*}
    \frac{r}{r+g} \leq \mathbb{P}(\textup{extinction} \,|\,T_0=\circ) \leq \min\Big(1, \frac{r}{g}\Big) \,.
\end{align*}

\subsubsection{Growth rate}

For the case $g=0$ we consider the maximum depth $D_t$ of the tree $T_t$. As $g=0$, $D_t$ is decreasing. Moreover, there is some strictly positive probability that all existing leaf nodes at the maximum depth retract before any are replaced by branching. Hence the maximum depth will eventually decrease to $0$ and the process will hit the state $\circ$. If the process can become extinct then it will do so with probability $1$, otherwise it will remain at $\circ$ which is now an absorbing state. 

As $g\to\infty$ all branches grow very rapidly. In Section \ref{Section: branching rate limits} it was possible to separate the generator into a growth/retraction part and a branching part. As the branching rate increased the process arrived `immediately' in its stationary distribution in which all possible branching events had occurred. When considering $g\to\infty$ it is not possible to take a similar approach as there is no corresponding stationary distribution, since there is no limit on the number of growth events that could occur. It would therefore be necessary to perform a rescaling to obtain a limiting process, which is beyond the scope of this paper. 

Using Corollary \ref{Cor: monotonicity in parameters} we can say that, in the case that extinction is permitted, 
\begin{align*}
    \mathbb{P}(\text{extinction}\,|\,T_0) \leq \mathbb{P}(\text{extinction}\,|\,T_0, b=0)=\left(\frac{r}{g}\right)\prod\limits_{i=1}^k \left( \frac{r}{g}\right)^{\ell_i} \xrightarrow[g\rightarrow\infty]{}  0 \,.
\end{align*}

\subsubsection{Retraction rate}

When $r=0$ we obtain a model that only increases in size, removing much of the original complexity. Tracking $(N^{(0)}, N^{(1)})$ we see that growth events increase $N^{(1)}$ by $1$ (at rate $gN^{(0)}$) and branching events increase $N^{(0)}$ by $1$ but decrease $N^{(1)}$ by $1$ (at rate $bN^{(1)}$). Hence we can view growth as creating nodes of type $N^{(1)}$ and branching as transforming them into nodes of type $N^{(0)}$. As the event rates are determined by $(N^{(0)}, N^{(1)})$ only, this is a Markov process. In particular this is a two-type branching process, a classical process studied for example in \cite{athreya2012branching,mode1971multitype}. 

For $r\to\infty$ we may again consider a separation of the generator as there are finitely many possible retraction events. In this case the process will simply collapse immediately to $\circ$ or to extinction if permitted. 

\subsection{Extinction} \label{Section: Extinction}

Applying the same rules to all nodes means that it is possible for the root node to retract, leading the process to extinction. In this case we have a unique absorbing state at extinction, denoted $\emptyset$. All other states lie in the same communicating class and so we have a unique stationary distribution that places all mass at $\emptyset$. 

From the coupling Lemma \ref{Lemma: Subtree coupling} we have the following corollary. 
\begin{corollary}
    If $T\preceq T'$ then $\mathbb{P}(\text{extinction}|T_0 = T) \geq \mathbb{P}(\text{extinction}|T_0 = T')$. 
\end{corollary}

\begin{table}[ht!]
    \centering
    \begin{tabular}{|c|c|c|}
        \hline
        Parameter ($\rho$) & $\rho=0$ & $\rho\rightarrow\infty$ \\\hline\hline
        $b$ & $\begin{cases}
            1 & \text{if } r \geq g \,,\\
            \left(\frac{r}{g}\right)\prod\limits_{i=1}^k \left( \frac{r}{g}\right)^{\ell_i} & \text{if } r < g \,.
        \end{cases}$ & $\begin{cases}
            r/(r+g) & \text{if } T_0=\circ \,, \\
            0 & \text{if otherwise.} 
        \end{cases}$\\\hline
        $g$ & 1 & 0 \\\hline
        $r$ & 0 & 1 \\
        \hline
    \end{tabular}
    \caption{Summary of results for $\mathbb{P}(\text{extinction}\,|\,T_0)$ for $T_0\neq\emptyset$ under various extreme parameters.}
    \label{tab:summary of extinction limits}
\end{table}

The results for extreme parameters discussed in Section \ref{Section: limiting processes} are summarised for $T_0\neq\emptyset$ in Table \ref{tab:summary of extinction limits}. For general parameters the problem of finding the extinction probability remains open. 

Consider the probability of extinction starting from $T_0 = \circ$. From $\circ$ we may reach extinction immediately if the next event is a retraction, otherwise the next event is growth and one child is produced. Using the independence of subtrees, this child can be considered as a new copy of the process and therefore eventually goes extinct with the same probability. However, this does not necessarily return us to the state $\circ$ as a branching event may have occurred in the meantime and a sibling node may be present. Indeed multiple branching events may have occurred and multiple sibling nodes appeared and subsequently become extinct. This makes it very challenging to determine the fraction of time for which the sibling node is present as one would need to know both the probability of extinction and distribution of times at which extinction takes place. Proposition \ref{Prop: Extinction calculation} captures this difficulty by relating the return times in the process with and without extinction to the probability of extinction. We first define the following hitting times. 

\begin{definition}
    Let $T^{\text{no-ex}}$ be a copy of the process without extinction and $T^{\text{ex}}$ a copy of the process with extinction, both sharing the same parameters and initial condition $T\neq\circ$. Define
    \begin{align*}
        \tau_T^{\text{no-ex}} &= \inf_{t \geq 0}\{ T_t^{\text{no-ex}} = \circ \,|\, T_0^{\text{no-ex}} = T\} \,,\quad
        \tau_T^\text{ex} = \inf_{t \geq 0}\{ T_t^\text{ex} = \circ \,|\, T_0^\text{ex} = T \} \,.
    \end{align*}
    Note that as the processes with/without extinction are identical away from $\circ$ these hitting times are the same. For $T\neq\circ$ denote 
    \begin{align*}
        P_T = \mathbb{P}[\tau_T^{\text{no-ex}} < \infty] = \mathbb{P}[\tau_T^\text{ex} < \infty] \,,
    \end{align*}
    and let $P_\circ=1$.
\end{definition}

\begin{proposition} \label{Prop: Extinction calculation}
    Let $\circ+$ denote the state with the root node plus one child (either the left or right child). Then in the model with extinction, 
    \begin{align} \label{eqn: prob extinction calculation}
        \mathbb{P}[\text{extinction} \, | \, T_0 = T] 
        &= \frac{P_T \, r}{r + g(1 - P_{\{\circ+\}})} \,.
    \end{align}
\end{proposition}
\begin{proof}
    First we consider the case $T_0=\circ$. Split the probability of extinction by the number of times the process returns to state $\circ$, denoted by $K\in\mathbb{N}$. As the process begins in $\circ$ we may only have $K=0$ if extinction occurs at the first transition, hence
    \begin{align*}
        \mathbb{P}[\{\text{extinction}\} \cap \{K=0\}] &= \left(\frac{r}{r+g}\right)  \,.
    \end{align*}
    To have $K=k>0$ we require the following sequence of events: firstly the process leaves $\circ$ (probability $g/(r+g)$); the process then returns to $\circ$ (probability $P_{\{\circ+\}}$) and leaves again without going extinct (probability $g/(r+g)$) $k-1$ times; the process then returns to $\circ$ again (probability $P_{\{\circ+\}}$) and finally goes extinct (probability $r/(r+g)$). Therefore
    \begin{align*}
        \mathbb{P}[\{\text{extinction}\} \cap \{K=k\}] &= \left(\frac{g}{r+g}\right) \times \left(\frac{g P_{\{\circ+\}}}{r+g}\right)^{k-1} \times \left(\frac{rP_{\{\circ+\}}}{r+g}\right) = \left(\frac{r}{r+g}\right) \left(\frac{gP_{\{\circ+\}}}{r+g}\right)^k \,.
    \end{align*}
    This expression also holds at $k=0$, so summing over $k\geq0$ gives the result for $T_0=\circ$. For $T_0\neq\circ$ the process must first hit $\circ$ then go extinct. As the process is Markov the starting position is irrelevant after $\circ$ has been hit, hence
    \begin{align*}
        \mathbb{P}[\text{extinction} \, | \, T_0 = T] 
        &= P_T \, \mathbb{P}[\text{extinction} \, | \, T_0 = \circ] = P_T \, \sum_{k=0}^\infty \left(\frac{r}{r+g}\right)\left(\frac{g P_{\{\circ+\}}}{r+g}\right)^k \,,
    \end{align*}
    which simplifies to \eqref{eqn: prob extinction calculation}.
\end{proof}

Note that the process is irreducible so $P_T = 1 \iff P_{\{\circ+\}} =1$, this occurs when the process without extinction is positive recurrent and gives immediately that the probability of extinction is $1$. 

Having gained some intuition about the process in these extreme parameter regimes we next address its long-term behaviour. 

\section{Heuristic critical retraction rate} \label{Section: Critical retraction rate}

For the remainder of the paper we focus on the process without extinction. The only change is that retraction is not possible from $\circ$, meaning the process cannot become extinct. All other transition rates remain the same. 

\begin{remark}
    This is not the same as conditioning the previous process on non-extinction. Assuming the probability of extinction is non-zero, such a conditioning would be a $h$-transform by 
    \begin{align*}
        h(T) = 1 - \mathbb{P}[\text{extinction} | T_0 = T] \,.
    \end{align*}
    See for example \cite{chung2005markov,doob1984classical} for details. This new process would have transition rates $\hat{q}$ given by 
    \begin{align*}
        \hat{q}(T,T') = \frac{h(T')}{h(T)} q(T,T') \,,
    \end{align*}
    where $q$ are the rates of the original process. As $h(T)$ is not constant for all $T$ this does not return the process without extinction. 
\end{remark}

A crucial question is whether the process reaches some stationary distribution or grows in an unbounded way. To answer this we first examine some features of a `large' tree, in particular the fraction of nodes that are active and whether the tree is on average shrinking or growing further. This allows us to heuristically identify a critical retraction rate that is confirmed in Section \ref{Section: Stationary distribution} as the threshold for the existence of a stationary distribution. The goal of this section is to provide a more intuitive understanding behind the emergence of this critical parameter. 

In Section \ref{Section: node counts}, Table \ref{tab:Jump process for $(A,N)$.} described the transition rates for the total node counts $(A,N)$. However the event rates depend on $A$, which is in principle independent of $N$ (outside the bounds $1\leq A \leq \lfloor (N+1)/2 \rfloor$). Below we approximate the evolution of the fraction $A/N$. If this converges to some predictable fraction then we may use this to give an approximate process for $N$ only. 

Using Dynkin's formula we have the evolution 
\begin{align*}
    \frac{d}{dt} \mathbb{E}\left[\frac{A}{N}\right] 
    &= \mathbb{E}\Bigg[ \left( \frac{A}{N+1} -\frac{A}{N}\right) gA 
    + \left( \frac{A+1}{N+1}-\frac{A}{N} \right) b(N+1-2A) \\
    &+ \left( \frac{A-1}{N-1}-\frac{A}{N} \right) rK 
    + \left( \frac{A}{N-1}-\frac{A}{N} \right) (rA-rK) \Bigg]\\
    &= \mathbb{E}\Bigg[ -\frac{gA^2}{N(N+1)}
    - \frac{b(N+1-2A)(A - N)}{N(N+1)} -  r\frac{(N-A)K}{N(N-1)} 
    + r\frac{A(A-K)}{N(N-1)} \Bigg] \,.
\end{align*}
Let $c=A/N$ then
\begin{align*}
    \frac{d}{dt} \mathbb{E}[c] 
    &= \mathbb{E}\Bigg[ -gc\frac{A}{N+1}
    - b(c-1)\,\frac{N+1-2A}{N+1} -  r(1-c)\frac{K}{N-1} 
    + rc\,\frac{A-K}{N-1} \Bigg] \,.
\end{align*}
Using $p\approx 2c$ and so $K\approx 2Ac$ gives
\begin{align*}
    \frac{d}{dt} \mathbb{E}[c] 
    &= \mathbb{E}\Bigg[ -gc\frac{c}{1+1/N}
    - b(c-1)\,\frac{1+1/N-2c}{1+1/N} -  rc \frac{c}{1-1/N} \Bigg]\\
    &\approx -g\mathbb{E}[c]^2 - b(\mathbb{E}[c]-1)(1-2\mathbb{E}[c]) -  r\mathbb{E}[c]^2 \\
    &= -(g+r-2b)\mathbb{E}[c]^2 - 3b \, \mathbb{E}[c] + b  \,,
\end{align*}
where we have also used the mean-field scaling $\mathbb{E}[c^2]\approx \mathbb{E}[c]^2$. 

Consider the roots of $h(c) = (g+r-2b)c^2 + 3b \, c - b$. 
If $g+r-2b> 0$ then $h(c)$ has a single positive root. Since $h(1/2)=(g+r)/4\geq 0$ this root occurs for some $c\in [0,1/2]$ so is a valid solution for $A/N$. If $g+r-2b= 0$ we have a single root at $c=1/3$. If $g+r-2b < 0$ we will have two positive roots. It remains true that $h(1/2)\geq 0$ so there must be one root in $c\in [0,1/2]$. Also, $h(1)=g+r\geq 0$ so the second root must be greater than or equal to $1$. In all cases there is a unique root for $c\in [0,1/2]$ given by
\begin{align} \label{Eqn: c ratio}
    c^* &= \frac{-3b + \sqrt{b^2 + 4b g + 4b r}}{2(g-2b + r)} \,. 
\end{align}

The event rates in Table \ref{tab:Jump process for $(A,N)$.} can then be rewritten for $A\approx c^*N$. Using this approximation, $N$ now follows a simple birth death process with
\begin{align*}
    \frac{d}{dt} \mathbb{E}[N] = (gc + b(1-2c) - rc)\mathbb{E}[N] + b \,,
\end{align*}
and so its behaviour depends on the sign of $(g-r)c + b(1-2c)$. 

We interpret this in the following way: if the tree is already `large' then we may make the approximation that $A\approx c^*N$ and so expect the tree to continue growing further if $(g-r)c + b(1-2c)>0$ and to shrink back down if $(g-r)c + b(1-2c)<0$. In the first case growth is unbounded and a larger tree only leads to faster growth. In the second case large trees will tend to shrink, indicating a bounded long-term size.

To simplify the following calculations we first rescale time (and the parameters $b$ and $r$ accordingly) such that $g=1$. This simplifies \eqref{Eqn: c ratio} to
\begin{align*}
    c^*(b,r) &= \frac{-3b + \sqrt{b^2 + 4b + 4b r}}{2-4b + 2r} \,.
\end{align*}
To identify the critical retraction rate we need to solve
\begin{align*}
    (1-r)c^*(b,r) + b(1 - 2c^*(b,r)) =0 \,. 
\end{align*}
This algebraic manipulation is rather long but uninformative and can be found in Appendix \ref{Appendix: messy equations}. We obtain the critical threshold $r = 1 + \sqrt{2b}$. Or more generally, 
\begin{align*}
    r^* := g + \sqrt{2bg} \,.
\end{align*}
Therefore to create the necessary balance in $N$ we require that $r$ is at least $g$, plus some non-linear contribution from branching. If $r<r^*$ then on average $N$ will continually increase as the overall growth outpaces retraction. 

In the case that $r>r^*$ and $(gc^* + b(1-2c^*) - rc^*)<0$ we have the initial estimate
\begin{align} \label{Eqn: initial estimate for EN}
    \mathbb{E}[N] \rightarrow -\frac{b}{(gc^* + b(1-2c^*) - rc^*)} \,.
\end{align}
This estimate is compared against the true stationary distribution in Figure \ref{fig:expected values N and A}. 

\section{Stationary distribution} \label{Section: Stationary distribution}

The results of Section \ref{Section: Critical retraction rate} indicate the existence of a critical retraction rate $r^*=g+\sqrt{2bg}$, with the process growing indefinitely when $r<r^*$ and converging to some stationary distribution when $r\geq r^*$. In this section we first show the existence of a reversible measure. This reversible measure can be normalised to give a stationary distribution exactly when $r\geq r^*$. Here the critical value $r^*$ emerges from a combinatorial argument when summing over trees to determine if the normalisation is finite. We then examine various properties of this stationary distribution to determine if it could potentially capture long-term neuron behaviour. 

\begin{proposition} \label{Prop: reversible}
    Assume $r>0$, then the process is reversible with respect to the measure 
    \begin{align} \label{Eqn: reversible}
        \pi(T) = \bigg(\frac{g}{2r}\bigg)^{N^{(1)}+N^{(2)}} \bigg(\frac{b}{r}\bigg)^{N^{(2)}} \,,
    \end{align}
    where $N^{(1)}$ and $N^{(2)}$ are the total number of nodes with one and two child nodes respectively in $T$.
\end{proposition}
\begin{proof}
    See Appendix \ref{Appendix: reversibility proof}. The condition for reversibility is verified directly. 
\end{proof}

For readability we introduce variables 
\begin{align} \label{Eqn: x and y}
    x = \bigg(\frac{g}{2r}\bigg) , \quad y = \bigg(\frac{g}{2r}\bigg) \bigg(\frac{b}{r}\bigg) \,,
\end{align}
so that $\pi(T) = x^{N^{(1)}} y^{N^{(2)}}$. 

\begin{theorem} \label{Thm: Stationary dist}
    For $b>0$ there exists a unique stationary distribution if and only if $r\geq g+\sqrt{2bg}$. For $b=0$ we require the strict inequality $r>g$. 
\end{theorem}
\begin{proof}
    See Appendix \ref{Appendix: stationary dist} for the full proof. A stationary distribution exists if $\pi$ \eqref{Eqn: reversible} can be normalised. We can sum over all trees by summing over values of $N^{(1)},N^{(2)}$ (multiplied by the number of trees with these counts) to determine when the reversible measure $\pi$ can be normalised. This gives precisely the conditions stated and the normalisation is equal to 
    \begin{align*}
        S 
        &= \frac{(1-2x) - \sqrt{(1-2x)^2 - 4y}}{2y} = \frac{2r}{(r-g) + \sqrt{(r-g)^2 - 2gb}} \,,
    \end{align*}
    which satisfies 
    \begin{align} \label{Eqn: S quadratic}
        S = 1 + 2xS + yS^2 \,.
    \end{align}
\end{proof}

\begin{corollary} \label{Cor: extinction from stationary dist}
    If the conditions of Theorem \ref{Thm: Stationary dist} are met then the process with extinction goes extinct almost surely. 
\end{corollary}

\begin{remark}
    The original parameter values in \cite{nugent2026construction} used $g=r$ which is always in the $r<r^*$ regime and so this version can never have a stationary distribution. 
\end{remark}

This distribution, which mirrors that arising from the study of branched polymers in statistical mechanics \cite{bialas1996phase,ambjorn1997quantum}, has the form of a simply generated tree \cite{meir1978altitude,janson2012simply,seelbach2022distinct}) or the distribution of a GW process \cite{harris1963theory,athreya2012branching}, which is explored further in Theorem \ref{Thm: GW process} below. Firstly we introduce two related distributions. 

From the stationary distribution for left/right labelled trees we may collect states to map to a corresponding distributions, denoted $\bar{\pi}$, over plane trees and node counts. For node counts this is given by 
\begin{align*}
    \bar{\pi}((a_d,n_d)_{d\geq0}) = \frac{|[T]_c|}{S} \bigg(\frac{g}{2r}\bigg)^{\left(\sum\limits_{d\geq0} n_d-a_d\right)} \bigg(\frac{b}{r}\bigg)^{\left(\sum\limits_{d\geq0} a_d\right) - 1} \,,
\end{align*}
where the equivalence class sizes are given by \eqref{Eqn: Size of equivalence classes}. For plane trees this is simply 
\begin{align}
    \bar{\pi}(T_p) &= 2^{N^{(1)}} \pi(T) 
    = \frac{1}{S} (2x)^{N^{(1)}} y^{N^{(2)}} \,. \label{Eqn: stationary dist plane}
\end{align}
Using this distribution on plane trees we make the comparison with a GW process exact.  

\begin{theorem} \label{Thm: GW process}
    Under the conditions of Theorem \ref{Thm: Stationary dist}, the resulting stationary distribution over plane trees matches that of a GW process with offspring distribution
    \begin{align} \label{Eqn: GW weights}
        p_0 = \frac{1}{S} ,\, p_1 = 2x = \left(\frac{g}{r}\right) ,\, p_2 = Sy = S\left(\frac{gb}{2r^2}\right) ,\, p_k=0 \,\forall\, k\geq 3 \,.
    \end{align}
\end{theorem}
\begin{proof}
    We first show that the proposed offspring distribution is valid. All terms are non-negative and sum to
    \begin{align*}
        \frac{1}{S} + 2x + Sy = \frac{1}{S} ( 1 + 2xS + yS^2) = 1 \,,
    \end{align*}
    with the last equality holding by \eqref{Eqn: S quadratic}. The distribution of the GW process is given by 
    \begin{align*}
        \mathbb{P}_{GW}(T) = \prod_{k\geq0} p_k^{N^{(k)}} \,.
    \end{align*}
    Since $N^{(0)}=N^{(2)}+1$,
    \begin{align*}
        \bar{\pi}(T_p) = \frac{1}{S} (2x)^{N^{(1)}} y^{N^{(2)}} = \left(\frac{1}{S}\right)^{N^{(2)}+1} (2x)^{N^{(1)}} (Sy)^{N^{(2)}} = \left(\frac{1}{S}\right)^{N^{(0)}} (2x)^{N^{(1)}} (Sy)^{N^{(2)}} \,,
    \end{align*}
    and so has precisely the required form. 
\end{proof}

The mean number of offspring in this process is 
\begin{align*}
    m &= 2(x + Sy) \\
    &= \frac{1}{r} \left(g + \frac{2gb}{(r-g) + \sqrt{(r-g)^2 - 2gb}}\right) \\[0.5em]
    &= 1 - \frac{\sqrt{(r-g)^2 - 2gb}}{r} \,.
\end{align*}
This process is critical if the mean number of offspring is equal to $1$, which occurs exactly when $(r-g)^2 - 2bg=0$. For $r>r^*$ we have a stationary distribution $\bar{\pi}$ mirroring a subcritical GW process. We therefore refer to the setting $r>r^*$ as subcritical and $r<r^*$ as supercritical. 

Despite the fact that the full dynamic tree process includes much more complexity than the GW process, with growth and branching occurring throughout the tree and specific retraction rules, its stationary distribution recovers exactly that of GW trees, with parameters derived from the original model parameters. On the one hand we simply have two ways at arriving at the same probability distribution over the space of trees: either as the stationary distribution of our dynamic tree or as the distribution of a GW process. On the other hand there is a natural connection, as in the stationary distribution the precise dynamic mechanisms of growth, retraction and branching are not seen, and the GW process arises from similar branching rules. This also provides a justification for using the GW process as a model for mature neurons, for example in \cite{vormberg2017universal,lin2018modelling,liao2023topology}, as effectively capturing growth, branching and retraction in the subcritical regime. 

\subsection{Properties}

In this section we examine the features of this stationary distribution, beginning with a simple proposition. 

\begin{proposition}
    Under the stationary distribution the modal tree is $\circ$. 
\end{proposition}
\begin{proof}
    For any tree $T$
    \begin{align*}
        \pi(T) = \frac{1}{S} \bigg(\frac{g}{2r}\bigg)^{N^{(1)}+N^{(2)}} \bigg(\frac{b}{r}\bigg)^{N^{(2)}} = \frac{1}{S} \bigg(\frac{g}{2r}\bigg)^{N^{(1)}} \bigg[ \bigg(\frac{g}{2r}\bigg) \bigg(\frac{b}{r}\bigg)\bigg]^{N^{(2)}} \,.
    \end{align*}
    From the condition $r\geq g+\sqrt{2bg}$ we see immediately that $g/2r<1$. The condition $r\geq r^*$ can also be rearranged to give 
    \begin{align*}
        b \leq \frac{(r-g)^2}{2g} \Rightarrow \bigg(\frac{g}{2r}\bigg) \bigg(\frac{b}{r}\bigg) \leq \frac{(r-g)^2}{4r^2} \leq \frac{1}{4} \,.
    \end{align*}
    Hence increasing either $N^{(1)}$ or $N^{(2)}$ decreases the probability of $T$. Thus the modal value is at $N^{(1)}=N^{(2)}=0$, which is the state $\circ$. 
\end{proof}

Following from Theorem \ref{Thm: GW process} we can establish several facts about tree sizes in the stationary distribution from standard results for GW processes. For example from \cite{athreya2012branching} we have that
\begin{align*}
    \mathbb{E}[n_d] = m^d ,\quad \mathbb{E}[n_d^{(i)}] = m^d p_i \,,
\end{align*}
since the distribution of nodes with $i$ offspring follows $p_i$ at every depth. Although $m$ may vary with the precise parameters this exponential profile is common to all possible stationary distributions. 

Summing over all depths we obtain 
\begin{align}
    \mathbb{E}[N] = \frac{1}{1-m} = \frac{r}{\sqrt{(r-g)^2 - 2bg}} ,\quad \mathbb{E}[N^{(i)}] = \frac{p_i}{1-m} \,.
\end{align}
In addition from \cite{otter1949multiplicative,dwass1969total} we have the Otter-Dwass formula that 
\begin{align*}
    \mathbb{P}_{\bar{\pi}}(N=M) = \frac{1}{M} \mathbb{P}(S_M = M-1) \,,
\end{align*}
where $S_M$ is a sum of $M$ i.i.d. copies of the offspring distribution. From \cite{janson2012simply} we have the scaling 
\begin{align*}
    \mathbb{P}_{\bar{\pi}}(N=M) \approx C M^{-3/2} \rho^M \,,
\end{align*}
for some constants $C,\rho$ and large $M$. Finally from \cite{heathcote1967refinement} we have that the probability of having maximum depth at least $D$ scales like $m^D$.  

From the definition of branch lengths introduced in Section \ref{Section: branching rate limits} we see that a branch continues only if each node in the branch has exactly one child node. Using Theorem \ref{Thm: GW process} this occurs with probability $p_1=g/r$. Branches must have length at least $1$ to exists. Each generation (meaning each step along the branch) is independent hence $\ell \sim 1 + \text{Geom}(1 -g/r)$.
\begin{align*}
    \mathbb{P}_{\bar{\pi}}(\ell = k) = \left(\frac{g}{r}\right)^{k-1} \left(1 - \frac{g}{r}\right) \,,
\end{align*}
with mean and variance 
\begin{align*}
    \mathbb{E}[\ell] = \frac{2r-g}{r-g} \,,\quad \text{Var}[\ell]= \frac{rg}{\left(r - g\right)^2} \,.
\end{align*}
Note that this branch length distribution does not depend on $b$. An exponential scaling of lengths is a common feature in neurons, see for example \cite{ouyang2025neurons,ganguly2016morphology,vormberg2017universal}.

For a particular node $v$ we can examine the fraction of time $\tau_v$ for which we expect it to be present in the tree. As the process is ergodic this is equal to 
\begin{align*}
    \tau_v = \sum_{\{T \,:\, v \in V(T)\}} \pi(T)  = \mathbb{P}_\pi[v \in V(T)]\,.
\end{align*}
Firstly note that $\tau_\circ=1$ and that, due to symmetry, $\tau_v$ depends only on the tree depth of $v$. Hence we may rewrite $\tau_v = \tau(d_v)$ for a function $\tau$ of the tree depth $d\geq0$ with $\tau(0)=1$. Since earlier depths must be present to support the tree below, $\tau(d)$ is non-increasing in $d$. More specifically we have the following Proposition \ref{Prop: tau^d}. 

\begin{proposition} \label{Prop: tau^d}
    For $d\geq0$, 
    \begin{align} \label{Eqn: tau analytical}
        \tau(d) = \left( \frac{g}{2r} + S \frac{gb}{2r^2} \right)^d \,.
    \end{align}
\end{proposition}
\begin{proof}
    Let $v$ be any node at depth $d$. Then
    \begin{align*}
        \tau(d)=\tau_v
        = \mathbb{P}_{\pi}(v \in V(T) \,|\, v_p \in V(T)) \, \tau(d-1) \,,
    \end{align*}
    as it is not possible to have $v\in V(T)$ if $v_p \notin V(T)$. Due to the independence of subtrees, 
    \begin{align*}
        \mathbb{P}_{\pi}(v \in V(T) \,|\, v_p \in V(T)) = \tau(1) \,,
    \end{align*}
    and so induction gives that $\tau(d)=\tau(1)^d$. Using Theorem \ref{Thm: GW process} we can reinterpret $\tau(1)$ as the probability that a chosen node at depth $d=1$ is present in the GW tree. This occurs if there is one offspring and it is $v$, or if there are two offspring, hence
    \begin{align*}
        \tau(1) = \frac{1}{2} p_1 + p_2 = \frac{g}{2r} + S \frac{gb}{2r^2} \,.
    \end{align*}
    Combining these gives the result. 
\end{proof}

\begin{figure}[ht!]
    \centering
    \includegraphics[width=0.8\linewidth]{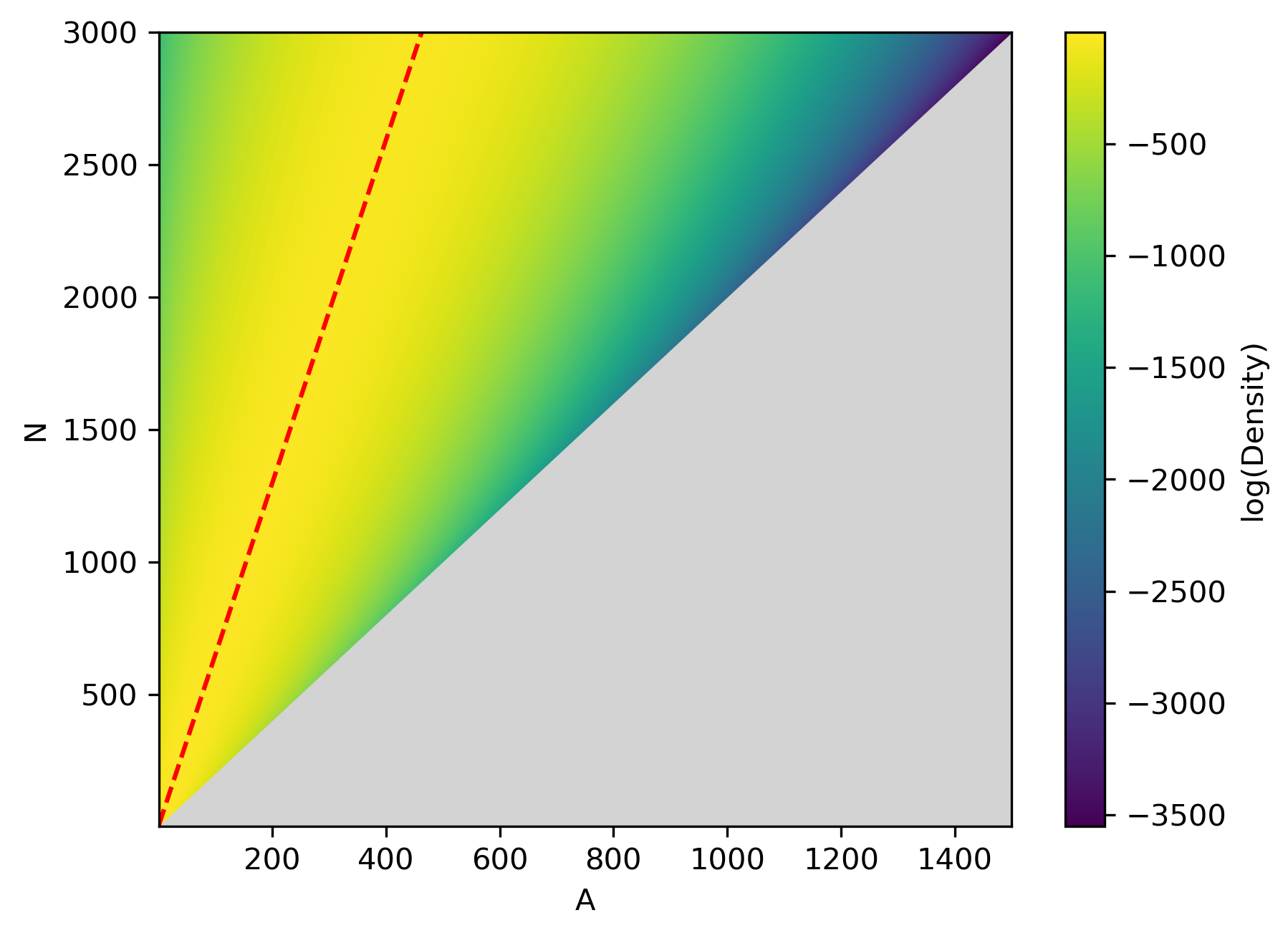}
    \caption{Showing $\log \mathbb{P}(A,N)$ for parameter values $g=1,b=0.1,r=1.457$ (so that $r=r^*+0.01$). Infeasible points are shown in grey. A red dashed line shows $A=cN$ where $c$ is given by \eqref{Eqn: c ratio}. This range of $N$ and $A$ values capture effectively the entire distribution (the remaining mass not captured by these values is of the order $ 10^{-13}$).}
    \label{fig: log probs}
\end{figure}

To look in more detail at the tree size we calculate explicitly the joint probability of observing a tree with $N$ nodes and $A$ leaf nodes by summing over possible trees. 
\begin{align*}
    \mathbb{P}(A,N) 
    &= \frac{1}{S} \, 2^{N+1-2A} \, C_{A-1} \begin{pmatrix}
        N-1 \\ N+1-2A
    \end{pmatrix} \, \bigg(\frac{g}{2r}\bigg)^{N-A} \bigg(\frac{b}{r}\bigg)^{A-1}\,,
\end{align*}
where $C_n$ are the Catalan numbers. The log of this distribution is shown in Figure \ref{fig: log probs} for parameter values $g=1,b=0.1,r=1.457$. Only values with $N\geq 2A-1$ are feasible with points below this diagonal shown in grey. The distribution is concentrated on small $N$ values, in which the number of feasible $A$ values is also limited. As $N$ increases the distribution becomes more spread across the possible values of $A$, with its peak along the line $A=c^*N$ (shown in the dashed red line) where $c^*$ is given by \eqref{Eqn: c ratio}. 

Note that the critical case $r=g+\sqrt{2bg}$ gives a finite value for $S$ of  
\begin{align*}
    S = \frac{1-2x}{2y} 
    = 2 + g \sqrt{\frac{2}{bg}}
\end{align*}
and therefore a valid stationary distribution. However as $r\rightarrow g+\sqrt{2bg}$, $m\rightarrow 1$ and so both $\mathbb{E}[N]$ and $\mathbb{E}[A]$ diverge, matching the behaviour of a critical GW process.

\begin{figure}[ht!]
    \centering
    \includegraphics[width=0.7\linewidth]{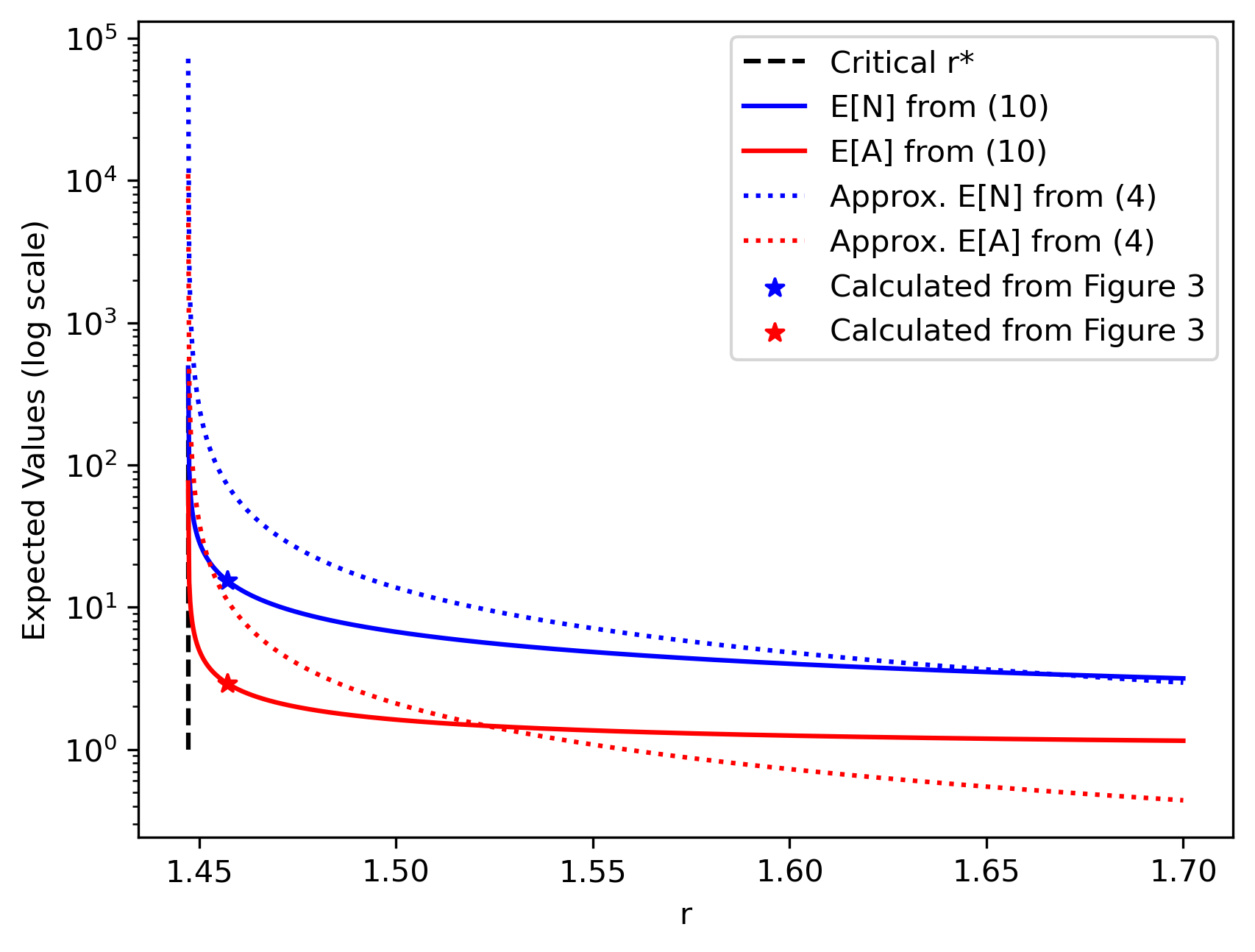}
    \caption{The expected values of $N$ (blue) and $A$ (red) for $g=1,b=0.1$ and varying values of $r$. The critical value $r=r^*$ is shown by the dashed black line. Expectations calculated using the distribution in Figure \ref{fig: log probs} are shown as starred values and match correctly. Estimates using \eqref{Eqn: initial estimate for EN} are shown in dotted lines and do not match well, despite predicting the correct threshold $r^*$.}
    \label{fig:expected values N and A}
\end{figure}

Examples of the expectations $\mathbb{E}[N]$ and $\mathbb{E}[A]$ are shown in Figure \ref{fig:expected values N and A} for $g=1,b=0.1$ and varying $r$. As $r$ is increased away from its critical value there is a steep decline in the expected size of the network. In particular the number of active nodes drops rapidly to only a handful of nodes. Using the distribution shown in Figure \ref{fig: log probs} we may also numerically calculate the expected values of $N$ and $A$. These are shown as starred points in Figure \ref{fig:expected values N and A} and sit exactly on the theoretical curves. In addition the initial estimate of $\mathbb{E}[N]$ \eqref{Eqn: initial estimate for EN} and $\mathbb{E}[A]=c^* \mathbb{E}[N]$ from Section \ref{Section: Critical retraction rate} are shown in dotted lines. Although these estimates capture the correct threshold for $r^*$ they do not accurately predict the stationary values of $\mathbb{E}[N], \mathbb{E}[A]$. 

This can be seen in the mismatch between the rates of divergence as $r\to r^*$. Writing $r = r^* + x = g + \sqrt{2bg} + x$ we have
\begin{align*}
    \mathbb{E}[N] = \frac{r^* + x}{\sqrt{x(x+2\sqrt{2bg})}} \approx C x^{-1/2} = C (r-r^*)^{-1/2} \,,
\end{align*}
for $r\to r^*$. Whereas
\begin{align*}
    \mathbb{E}[N] \rightarrow -\frac{b}{(gc + b(1-2c) - rc)} = -\frac{b}{(b(1-2c) - c\sqrt{2bg} - cx)} \approx Cx^{-1} = C(r-r^*)^{-1} \,.
\end{align*}

By using the correspondence with a GW process we have revealed that the stationary distribution is very limited in the types of neuron morphologies it can recreate. Dendrite trees are typically very small, with the expected number of nodes always decaying exponentially with the tree depth. This severely limits any possibility of parameter estimation for different neuron types. 

\section{Depth-varying parameters} \label{Section: Depth-varying parameters}

In this section we consider a generalisation in which the fixed parameters $g,b,r$ are allowed to vary with tree depth giving $g_d,b_d,r_d$, focusing primarily on the existence of a stationary distribution. A similar extension is made in \cite{van1986topological,van2011stochastic} and \cite{donohue2008comparative} shows that path distance (a continuous analogue of tree depth) influences dendritic growth and branching. This extension is also motivated by the fact that all stationary distributions with constant parameters have the unrealistic feature that $\mathbb{E}[n_d]$ decays exponentially with $d$. By allowing parameters to vary with $d$ we may hope to find stationary distributions that can reproduce a broader range of morphologies. 

We make the assumption that $r_d>0$ for all $d\geq0$ and $\sup_d g_d, \sup_d b_d < \infty$ to ensure that the tree remains finite almost surely for all finite times. 

Following the form of the solution to the reversibility equations with constant parameters derived in Section \ref{Section: Stationary distribution} we propose the following generalised version. 

\begin{proposition} \label{Prop: reversibility depth dep}
    The process with depth dependent parameters is reversible for the measure
    \begin{align} \label{Eqn: reversible, depth varying params}
        \pi(T) = \prod_{d=0}^\infty \bigg(\frac{g_d}{2r_{d+1}}\bigg)^{n_d^{(1)}+n_d^{(2)}} \bigg(\frac{b_d}{r_{d+1}}\bigg)^{n_d^{(2)}} \,.
    \end{align}
\end{proposition}
\begin{proof}
    See Appendix \ref{Appendix: reversibility depth dep}. As with Proposition \ref{Prop: reversible} this is shown by directly verifying the reversibility conditions. 
\end{proof}

Again, we need to sum over all possible trees to determine if a normalisation is possible. We begin by defining 
\begin{align*}
    x_d = \frac{g_d}{2r_{d+1}} \,,\quad y_d = \left( \frac{g_d}{2r_{d+1}} \right) \left( \frac{b_d}{r_{d+1}}\right) \,,
\end{align*}
so that 
\begin{align*}
    \pi(T) = \prod_{d=0}^\infty x_d^{n_d^{(1)}} y_d^{n_d^{(2)}} \,.
\end{align*}
The sum over trees in Section \ref{Section: Stationary distribution} was possible due to the appearance of the Catalan series and we cannot expect a similar closed form in the general case. Instead of summing over sequences of node counts we instead sum over trees. 
\begin{align*}
    S_0 &:= \sum_T \left(\prod_{d=0}^\infty x_d^{n_d^{(1)}} y_d^{n_d^{(2)}} \right) \\
    &= \sum_{T, n_1=0} \left(\prod_{d=0}^\infty x_d^{n_d^{(1)}} y_d^{n_d^{(2)}} \right) + 2\sum_{T, n_1=1} \left(\prod_{d=0}^\infty x_d^{n_d^{(1)}} y_d^{n_d^{(2)}} \right)+ \sum_{T, n_1=2} \left(\prod_{d=0}^\infty x_d^{n_d^{(1)}} y_d^{n_d^{(2)}} \right) \\
    &= 1 + 2x_0 \sum_{T, n_1=1} \left(\prod_{d=1}^\infty x_d^{n_d^{(1)}} y_d^{n_d^{(2)}} \right)+ y_0 \sum_{T, n_1=2} \left(\prod_{d=1}^\infty x_d^{n_d^{(1)}} y_d^{n_d^{(2)}} \right) \,.
\end{align*}
Note that the factor of $2$ appears since when $n_1=1$ there are two possible sets of subtrees on the right or left. Considering the case where the root node has one child, define 
\begin{align*}
    S_1 = \sum_{T, n_1=1} \left(\prod_{d=1}^\infty x_d^{n_d^{(1)}} y_d^{n_d^{(2)}} \right) \,.
\end{align*}
This has the same form as $S_0$ but for subtrees beginning with a single node at depth $d=1$. Moreover, as this is a single subtree the possible combinations of node counts are also the same. Therefore
\begin{align*}
    S_1 = \sum_{T \in \mathcal{T}: n_1=1} \left(\prod_{d=1}^\infty x_d^{n_d^{(1)}} y_d^{n_d^{(2)}} \right) = \sum_{T\in\mathcal{T}} \left(\prod_{d=0}^\infty x_{d+1}^{n_d^{(1)}} y_{d+1}^{n_d^{(2)}} \right) \,.
\end{align*}
If instead the root node has two child nodes then these subtrees are independent, with independent node counts. Therefore 
\begin{align*}
    \sum_{T, n_1=2} \left(\prod_{d=1}^\infty x_d^{n_d^{(1)}} y_d^{n_d^{(2)}} \right) = S_1^2 \,,
\end{align*}
so 
\begin{align*}
    S_0 =  1 + 2x_0 S_1 + y_0 S_1^2 \,.
\end{align*}
When considering $S_1$ we can repeat the conditioning on the root node (of the subtree). In general this gives 
\begin{align} \label{Eqn: Sk recursion}
    S_k = 1 + 2x_k S_{k+1} + y_k S_{k+1}^2 \,,
\end{align}
and
\begin{align*}
    S_k = \sum_{T\in\mathcal{T}} \left(\prod_{d=0}^\infty x_{d+k}^{n_d^{(1)}} y_{d+k}^{n_d^{(2)}} \right) \geq 1\,.
\end{align*}

\begin{remark}
    In the constant parameter case 
    \begin{align*}
        S_k = \sum_{T\in\mathcal{T}} \left(\prod_{d=0}^\infty x_{d+k}^{n_d^{(1)}} y_{d+k}^{n_d^{(2)}} \right) = \sum_{T\in\mathcal{T}} \left(\prod_{d=0}^\infty x^{n_d^{(1)}} y^{n_d^{(2)}} \right) = S_1 \,,
    \end{align*}
    giving the recursion $S_k = 1 + 2xS_k + yS_k^2$ which is exactly \eqref{Eqn: S quadratic}.
\end{remark}

Returning to the general case, to have a normalisation with $\pi(\circ)=1/S_0$ we require $1 + 2x_0 S_1 + y_0 S_1^2$ to be finite. This requires $S_1$ to be finite and in turn $S_k$ to be finite for all $k\geq0$. 

Assume there exists some finite $K\geq0$ such that $S_K$ is finite, then $S_k$ is also finite for all $k \leq K$ since each $x_k,y_k$ is finite and the recursion \eqref{Eqn: Sk recursion} is applied at most $K$ times. The key question is therefore if there exists some $k\geq0$ such that $S_k<\infty$. If so, the reversible measure \eqref{Eqn: reversible, depth varying params} can be normalised to obtain a stationary distribution. While we do not answer this question in general we can give one such condition through comparison against the constant-parameter case. 

\begin{proposition} \label{Prop: Finite S_D}
    Assume there exists $D\geq0$ such that $X = \sup_{d\geq D} x_d < \infty$ and $Y = \sup_{d\geq D} y_d < \infty$ satisfy $2X<1$ and $(1-2X)^2 \geq 4Y$, then $S_D$ is finite. 
\end{proposition}
\begin{proof}
    The conditions $2X<1$ and $(1-2X)^2 \geq 4Y$ imply that $X,Y<1$. Using the explicit form of $S_k$, 
    \begin{align*}
        S_D &= \sum_{T\in\mathcal{T}} \left(\prod_{d=0}^\infty x_{d+D}^{n_d^{(1)}} y_{d+D}^{n_d^{(2)}} \right) \\
        &\leq \sum_{T\in\mathcal{T}} \left(\prod_{d=0}^\infty X^{n_d^{(1)}} Y^{n_d^{(2)}} \right) \\
        &\leq \sum_{T\in\mathcal{T}} \left( X^{N^{(1)}} Y^{N^{(2)}} \right) 
    \end{align*}
    Note that this is precisely the same sum as in the constant-parameter case, except that the sum is written over trees rather than possible values of $N^{(1)},N^{(2)}$. Therefore the convergence condition is the same as the constant parameter case and is given by $(1-2X)^2 - 4Y \geq 0 $.
\end{proof}

Since $S_k$ only depends on $x_d$ and $y_d$ for $d\geq k$ we can conclude that it is the tails of the parameter sequences $g_d,b_d,r_d$ that determine convergence rather than their values across all $d\geq0$. This provides much greater flexibility in which parameter values can lead to stationary distributions and therefore in the form of the stationary distribution itself. 

As in Section \ref{Section: Stationary distribution} we consider the corresponding distribution over plane trees
\begin{align*}
    \bar{\pi}(T_p)= \frac{1}{S_0}\,\prod_{d=0}^\infty (2x_d)^{n_d^{(1)}} y_d^{n_d^{(2)}} \,,
\end{align*}
and consider a matching GW process with generation dependence \cite{fearn1972galton}, also known as an inhomogeneous GW process. 

\begin{theorem}
    Assume a stationary distribution exists for the process with depth-dependent parameters. Then the corresponding distribution $\bar{\pi}$ over plane trees matches that of a GW process with offspring distribution 
    \begin{align} \label{Eqn: GW inhomogeneous weights}
        w_{0,d} = \frac{1}{S_d} ,\, w_{1,d} = (2x_d)\left(\frac{S_{d+1}}{S_d}\right) \,, w_{2,d} = y_d \left(\frac{S_{d+1}^2}{S_d}\right) \,, w_{k,d} = 0 \, \forall \, k \geq 3 \,.
    \end{align}
\end{theorem}
\begin{proof}
    As the process is irreducible, if a stationary distribution exists it is proportional to $\pi(T)$ in \eqref{Eqn: reversible, depth varying params}, implying that $S_k$ is finite for all $k \geq 0$. 
    
    We verify that the probabilities in the offspring distribution sum to $1$: 
    \begin{align*}
        \frac{1}{S_d} + (2x_d)\left(\frac{S_{d+1}}{S_d}\right) + y_d \left(\frac{S_{d+1}^2}{S_d}\right) = \frac{1 + 2x_d S_{d+1} + y_d S_{d+1}^2}{S_d} = 1 \,.
    \end{align*}
    Using the proposed offspring distribution, the inhomogeneous GW process has distribution  
    \begin{align*}
        \mathbb{P}_{GW}(T_p) &= \prod_{d\geq0} w_0^{n_d^{(0)}} w_1^{n_d^{(1)}} w_2^{n_d^{(2)}} \\
        &= \prod_{d\geq0} \left(\frac{1}{S_d}\right)^{n_d^{(0)}} \left( (2x_d)\left(\frac{S_{d+1}}{S_d}\right) \right)^{n_d^{(1)}} \left( y_d \left(\frac{S_{d+1}^2}{S_d}\right) \right)^{n_d^{(2)}} \\
        &= \prod_{d\geq0} \left(\frac{S_{d+1}^{n_d^{(1)}+2n_d^{(2)}}}{S_d^{n_d^{(0)}+n_d^{(1)}+n_d^{(2)}} }\right) (2x_d)^{n_d^{(1)}} y_d^{n_d^{(2)}} \\
        &= \prod_{d\geq0} \left(\frac{S_{d+1}^{n_{d+1}}}{S_d^{n_d} }\right) \times\prod_{d\geq0} (2x_d)^{n_d^{(1)}} y_d^{n_d^{(2)}} \,.
    \end{align*}
    The first product is a telescoping product
    \begin{align*}
        \prod_{d\geq0} \left(\frac{S_{d+1}^{n_{d+1}}}{S_d^{n_d} }\right) 
        = \left(\frac{S_{1}^{n_{1}}}{S_0^{n_0} }\right) \left(\frac{S_{2}^{n_{2}}}{S_1^{n_1} }\right) \left(\frac{S_{3}^{n_{3}}}{S_2^{n_2} }\right) ... = \frac{1}{S_0^{n_0} } = \frac{1}{S_0} \,.
    \end{align*}
    Hence
    \begin{align*}
        \mathbb{P}_{GW}(T_p) = \frac{1}{S_0}\prod_{d\geq0} (2x_d)^{n_d^{(1)}} y_d^{n_d^{(2)}} = \bar{\pi}(T_p) \,,
    \end{align*}
    and the proposed offspring distributions \eqref{Eqn: GW inhomogeneous weights} are correct. 
\end{proof}

Note that the finiteness of $S_d$ implies that it is not possible to have $w_{0,d}=0$ at any layer. If $g_d=0$ then $x_d=y_d=0$ and $S_d=1$, meaning $w_{0,d}=1$ and so $w_{1,d}=w_{2,d}=0$. If $g_d>0$ then $w_{1,d}>0$. If $b_d=0$ then $y_d=0$ and so $w_{2,d}=0$. Note that it is not possible to have $w_{1,d}=0$ and $w_{2,d}>0$, meaning arbitrary GW trees cannot be found as stationary distributions in this model. 

Applying results from \cite{fearn1972galton,rasmussen2025modeling} this gives
\begin{align} \label{Eqn: depth dependent En, Ea}
    \mathbb{E}[n_d] = \prod_{k=0}^{d-1} m_k ,\quad \mathbb{E}[n_d^{(i)}] = w_{i,d} \,\prod_{k=0}^{d-1} m_k \,.
\end{align}
This can also be seen through the tower property of expectations 
\begin{align*}
    \mathbb{E}[n_d] &= \mathbb{E}[ \mathbb{E}[n_d \,|\, n_{d-1}]] = \mathbb{E}[ n_{d-1} m_{d-1} ] = m_{d-1} \, \mathbb{E}[n_{d-1}] \,.
\end{align*}

\begin{figure}[ht!]
    \centering
    \includegraphics[width=0.7\linewidth]{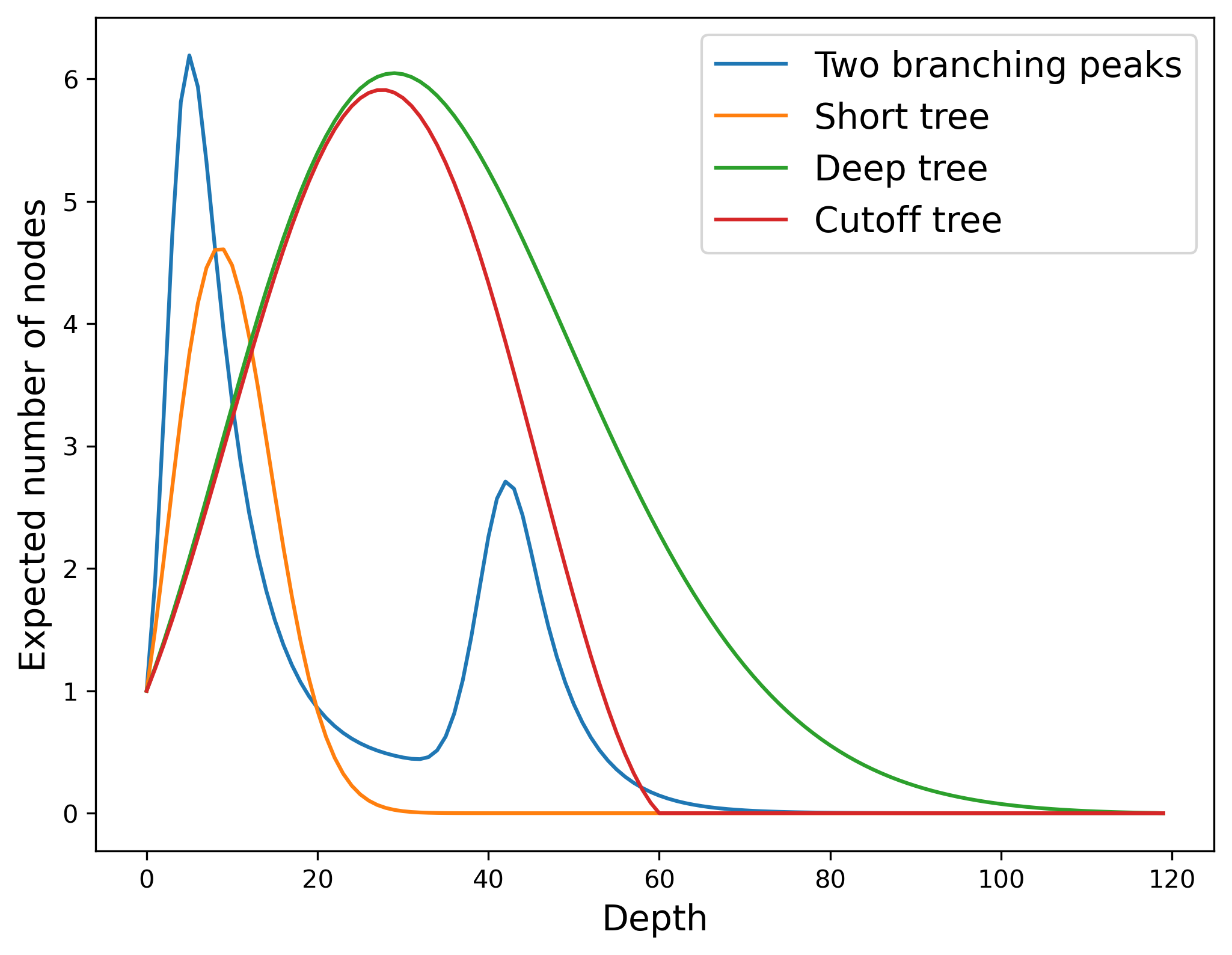}
    \caption{Several example showing the expected number of nodes $\mathbb{E}[n_d]$ using different depth-varying parameters. These parameters can be found at the end of Section \ref{Section: Depth-varying parameters}. This demonstrates the flexibility of the stationary distribution when using depth-varying parameters.}
    \label{fig:examples shapes}
\end{figure}

We visualise this for Several example in Figure \ref{fig:examples shapes}, using parameter sequences which have limiting values $g_\infty,b_\infty,r_\infty$ with $r_\infty>0$. We must also calculate $S$: assume that for some sufficiently large $k$ we may take $S_k$ as the solution of $S_k = 1 + 2x_\infty S_k + y_\infty S_k^2$, then iteratively calculate $S_{k-1}$ using \eqref{Eqn: Sk recursion} until reaching $S$. We can then calculate the means
\begin{align*}
    m_d = (2x_d)\left(\frac{S_{d+1}}{S_d}\right)+  (2y_d) \left(\frac{S_{d+1}^2}{S_d}\right) \,, 
\end{align*}
and therefore the expected node counts. In practice we calculate $\log(S_d)$ as values may become large at small depths.

Recall that for fixed parameters $\mathbb{E}[n_d]$ is always exponentially decreasing in $d$. The curves in Figure \ref{fig:examples shapes} show several possible shapes for $\mathbb{E}[n_d]$ using different depth-varying parameters, demonstrating the flexibility this provides. Precise parameter functions are given below. The red and green curves mirror common results observed in Sholl analysis which counts the number of dendrites present as a function of the distance from the neuron's centre, see for example \cite{bird2019dissecting,ferreira2014neuronal,langhammer2010automated}. The blue curve is produced by allowing a spike in branching near the cell centre and a further spike at a depth $d=40$. The orange curve shows a shortened tree whose depth decays rapidly after an initial increase, while the green and red curves show deeper trees. The red curve is cut off at $d=60$ as growth and branching rates are set to zero above this. This demonstrates that both the overall shape and the tail behaviour can be controlled.  

Parameters: Note that the precise numerical values in these parameters were chosen so that all examples would be comparable in size, they are not intended to reflect a particular data set or neural morphology. While the results are plotted up to depth $d=120$, higher values of $k$ were chosen so that $x_d$ and $y_d$ were close to their limits when solving $S_k = 1 + 2x_\infty S_k + y_\infty S_k^2$. Below $\mathds{1}$ denotes the indicator function. 
\begin{itemize}
    \item Two branching peaks (blue): $g_d=1,\, b_d=1.7(0.06 e^{-0.072(d-40)^2} + 0.22e^{-0.06d^2}),\,r_d=1.2$. 
    \item Short tree (orange): $g_d=1,\,b_d=0.1,\,r_d = 1 + 4.2/(1 + e^{-0.1(0.5d - 30)})$. 
    \item Deep tree (green): $g_d=1,\,b_d=0.1,\,r_d = 1 + 8.92/(1 + e^{-0.1(0.01d - 30)})$. 
    \item Cut-off tree (red): $g_d=\mathds{1}\{d<60\},\,b_d=0.1\times\mathds{1}\{d<60\},\,r_d = 1.43$. 
\end{itemize}

Rather than depth-varying parameters it is also possible to consider different parameters for primary, secondary, tertiary, etc nodes. Details of this setup and results for the corresponding stationary distribution are given in Appendix \ref{Appendix: order dep params}.

\section{Parameter estimation} \label{Section: parameter fitting}

Having demonstrated in Figure \ref{fig:examples shapes} that depth-dependent parameters can produce a variety of stationary profiles we now aim to fit these to neuron imaging data available from NeuroMorpho.org \cite{ascoli2007neuromorpho}. We do not necessarily assume that neurons fluctuate in the stationary distribution long term (see Section \ref{Section: slow down} for a discussion of slow-down during development) but rather that following their initial growth the stationary distribution may provide a reasonable approximation of the distribution of real neuron morphologies. 

The SWC files from NeuroMorpho.org provide the spatial position of points along the dendritic arbour. Fixing some spatial distance $\varepsilon>0$ corresponding to the distance along a dendrite path between tree depths we can estimate $\mathbb{E}[n_d]$ and $\mathbb{E}[a_d]=\mathbb{E}[n_d^{(0}]$ from this data by looping through each branch in each SWC file and identifying at which tree depths it is present. These values can then be interpolated with a spline to give smooth curves; denote these calculated expectations as $\eta_d$ and $\alpha_d$ respectively. In practice we take a spline of the log of the results then calculate the exponential to ensure the smoothed $\eta_d,\alpha_d$ are non-negative. 

We consider two approaches to parameter estimation, firstly a direct calculation by inverting \eqref{Eqn: depth dependent En, Ea} and secondly an optimisation to obtain parameters that vary smoothly with depth. These methods are demonstrated on various datasets from NeuroMorpho.org. 

\subsection{Direct parameter fitting} \label{Section: direct estimates}

Morphological data available from NeuroMorpho.org consist of single snapshots of neurons rather than timeseries, so it is most appropriate to attempt to fit to the stationary distribution of the process. We show below that the rates $(b_d, r_d)_{d \geq 0}$ are uniquely identifiable from the stationary distribution once we set $g_d \equiv 1$. This normalisation is necessary as data from a single timepoint carries no information about the timescale, so only the relative rates of events can be recovered and the parameters of the dynamic process cannot be fully identified. The rates $(b_d, r_d)_{d \geq 0}$ can therefore either be viewed as the parameters of a dynamic process or as a new parameterisation of static neuron morphology.

\begin{proposition} \label{Prop: Rates identifiable}
    Let the values of $\mathbb{E}[n_d]$ and $\mathbb{E}[a_d]$ be given for $d\geq0$. Assume that there exists some maximum depth $D<\infty$ such that $\mathbb{E}[n_d],\mathbb{E}[n_d]>0$ for $d\leq D$ and $\mathbb{E}[n_d],\mathbb{E}[a_d]=0$ for $d>D$. Assume $g_d\equiv1$ for all $d\geq0$. Then the rates $(b_d,r_d)_{d\geq0}$ can be determined uniquely. 
\end{proposition}
\begin{remark}
    The stationary distribution does not depend on the rates directly but on the ratios $x_d$ and $y_d$, hence it is only possible to infer the relative rates by setting one of the parameters equal to one. 
\end{remark}
\begin{proof}
    Firstly note that the assumption regarding the maximum depth is necessary as having for example $\mathbb{E}[a_d]=0$ at some intermediate depth would require $w_{0,d}=0$ which is not possible with finite $S_d$. If $S_d$ were infinite then it would be infinite for all smaller depths and a stationary distribution could not exist. 
    
    From \eqref{Eqn: depth dependent En, Ea} we have that 
    \begin{align*}
        m_d = \frac{\mathbb{E}[n_{d+1}]}{\mathbb{E}[n_d]} \,,\quad w_{0,d} = \frac{\mathbb{E}[a_d]}{\mathbb{E}[n_d]} \,.
    \end{align*}
    Since $m_d = w_{1,d} + 2w_{2,d} = w_{1,d} + 2(1- w_{0,d} - w_{1,d})$ we can find
    \begin{align*}
        w_{1,d} = 2 - 2\left(\frac{\mathbb{E}[a_d]}{\mathbb{E}[n_d]} \right) - \left(\frac{\mathbb{E}[n_{d+1}]}{\mathbb{E}[n_d]} \right) \,.
    \end{align*}
    From this we can rearrange \eqref{Eqn: GW inhomogeneous weights} to determine
    \begin{align*}
        x_d &= \frac{w_{1,d}}{2} \left( \frac{S_d}{S_{d+1}} \right) = \frac{w_{1,d}}{2} \left( \frac{w_{0,d+1}}{w_{0,d}} \right) \\
        &= \frac{\left(2\mathbb{E}[n_d] - 2\mathbb{E}[a_d] - \mathbb{E}[n_{d+1}] \right)\mathbb{E}[a_{d+1}]}{2\mathbb{E}[n_{d+1}]\mathbb{E}[a_d]} \,,\\[1em]
        y_d &= w_{2,d} \left(\frac{S_d}{S_{d+1}^2}\right) = w_{2,d} \left( \frac{w_{0,d+1}^2}{w_{0,d}} \right) \\
        &= \frac{\left( \mathbb{E}[a_d] + \mathbb{E}[n_{d+1}] - \mathbb{E}[n_{d}]\right)\mathbb{E}[a_{d+1}]^2}{\mathbb{E}[n_{d+1}]^2\mathbb{E}[a_d]} \,.
    \end{align*}
    Finally we have that 
    \begin{subequations} \label{eqn: r_d and b_d}
    \begin{align} 
        r_d &= \frac{1}{2x_{d-1}} = \frac{\mathbb{E}[n_{d}]\mathbb{E}[a_{d-1}]}{\left(2\mathbb{E}[n_{d-1}] - 2\mathbb{E}[a_{d-1}] - \mathbb{E}[n_{d}] \right)\mathbb{E}[a_{d}]} \,,\\[1em]
        b_d &= \frac{y_d}{2x_d^2} 
        = \frac{2\left( \mathbb{E}[a_d] + \mathbb{E}[n_{d+1}] - \mathbb{E}[n_{d}]\right) \mathbb{E}[a_d] }{\left(2\mathbb{E}[n_d] - 2\mathbb{E}[a_d] - \mathbb{E}[n_{d+1}] \right)^2} \,.
    \end{align}
    \end{subequations}
\end{proof}

This identifiability result indicates that if we estimate $\mathbb{E}[n_d], \mathbb{E}[a_d]$ from a sufficiently large dataset (to avoid interior zeros in the estimates) we can successfully fit rates $r_d,b_d$. Note that this does not imply that the distribution of trees actually resembles the distribution from the corresponding GW process, this must be tested by examining other features such as the path length and maximum depth (see Section \ref{Section: datasets and results} for more details).

Recall that $\varepsilon>0$ denotes the physical distance (in $\mu m$) along a dendrite that corresponds to one tree depth. We consider how our direct estimates for $r_d$ and $b_d$ change as we take $\varepsilon\to0$. Decreasing $\varepsilon$ increases number of nodes and the fit to the underlying branches, but the number of branching points and the number of endpoints remains constant. We can use this to understand how our calculations for $r_d$ and $b_d$ \eqref{eqn: r_d and b_d} scale with $\varepsilon$. 

Consider rates as a continuous function of depth and assume these functions are smooth. We may take $b(d),r(d)$ as approximately constant around some chosen depth $\Tilde{d}$, that is we assume $b(d)=\Tilde{b}$ and $r(d)=\Tilde{r}$ for $d \in [\Tilde{d}- \delta, \Tilde{d}+\delta]$ where $\delta>0$ is a small constant. Across the data let $N_T$ be the observed number of dendrite tips, $N_B$ the number of observed branches and $N$ be the total number of nodes for $d \in [\Tilde{d}- \delta, \Tilde{d}+\delta]$. As the stationary distribution follows a GW process we can estimate the offspring distribution near $\title{d}$ with the maximum likelihood estimates
\begin{align*}
    w_0 = \frac{N_T}{N} \,,\quad w_1 = \frac{N-N_T-N_B}{N} \,,\quad w_2  =\frac{N_B}{N} \,.
\end{align*}
The number of nodes $N$ scales as $N \approx  C\varepsilon^{-1}$ while $N_T$ and $N_B$ do not change with $\varepsilon$. Using $g=1$, $\Tilde{r}=1/w_1$ we have 
\begin{align} \label{eqn: r_d scaling}
    \Tilde{r}-1 = \frac{\varepsilon (N_T+N_B)}{1 - \varepsilon (N_T+N_B)} = O(\varepsilon) \,.
\end{align}
Rearranging \eqref{Eqn: GW inhomogeneous weights} gives $\Tilde{b}=w_0 w_2 2\Tilde{r}^2$ so
\begin{align} \label{eqn: b_d scaling}
    \Tilde{b} = \frac{2N_T N_B \varepsilon^2}{(1 - \varepsilon (N_T+N_B))^2} = O(\varepsilon^2) \,.
\end{align}
So at first order $\Tilde{r}-1$ scales with $\varepsilon$ while $\Tilde{b}$ scales with $\varepsilon^2$. 

\begin{figure}[htb!]
    \centering
    \includegraphics[width=.9\linewidth]{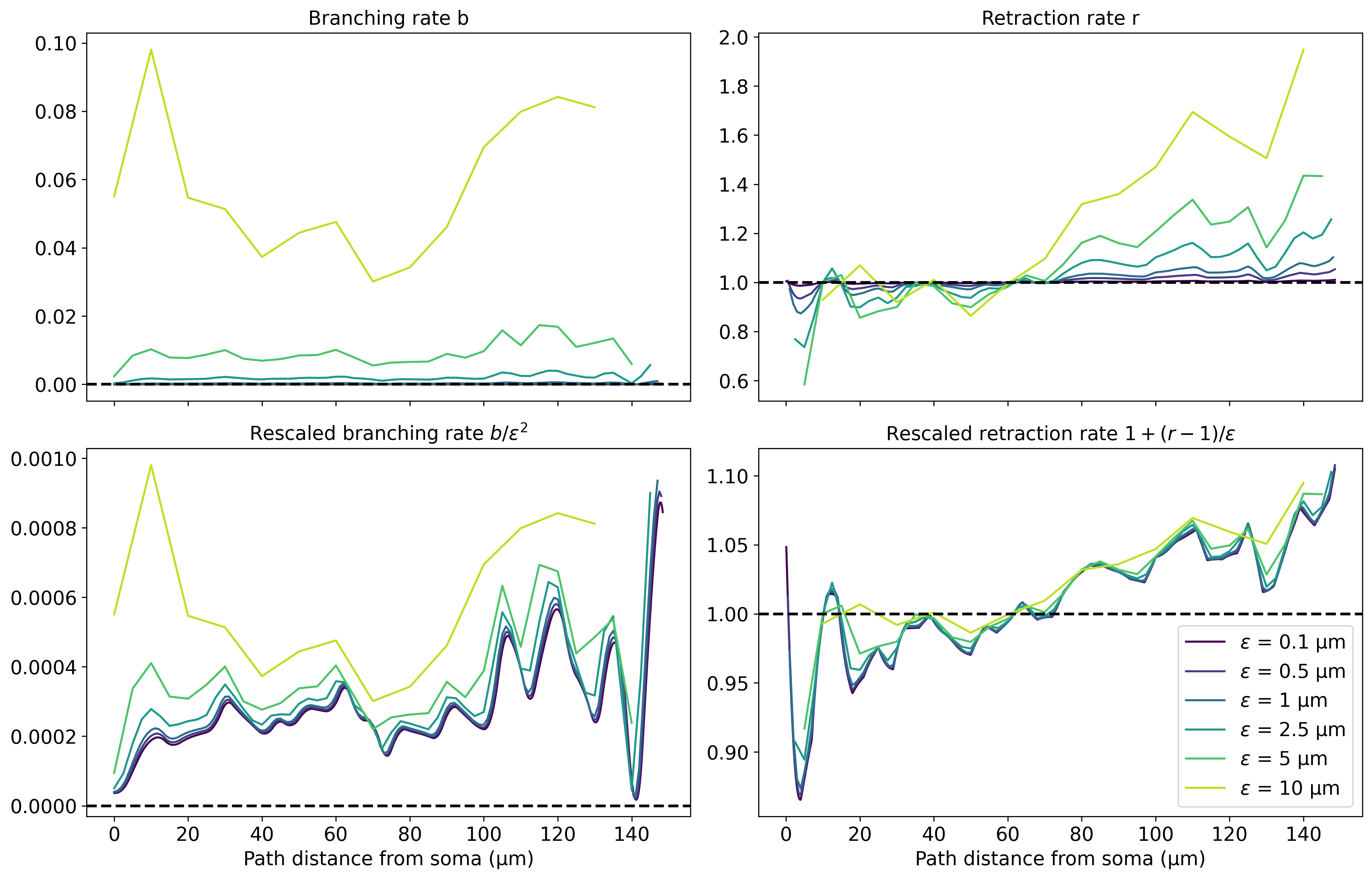}
    \caption{Direct estimates for $b_d,r_d$ using \eqref{eqn: r_d and b_d} with various choices for $\varepsilon$ (the distance in $\mu$m per tree depth). The top row of figures shows the rates without any scaling: $b_d$ quickly approaches 0 and $r_d$ approaches 1 at all depths as $\varepsilon$ becomes smaller. The bottom row of figures shows the rescaled versions $b_d \varepsilon^{-2}$ and $1 + (r_d-1)\varepsilon^{-1}$ identified by the scalings \eqref{eqn: b_d scaling} and \eqref{eqn: r_d scaling} respectively. These rescaled versions quickly converge to non-trivial rates for $\varepsilon \leq 5\mu m$.}
    \label{fig:direct estimates}
\end{figure}

For a particular dataset (the basal dendrites of Dataset 2 from section \ref{Section: datasets and results}) the rates $r_d,b_d$ from the exact calculations \eqref{eqn: r_d and b_d} are shown for various choices of $\varepsilon$ in Figure \ref{fig:direct estimates}. As $\varepsilon$ becomes small the estimated branching rate $b_d$ collapses to zero and $r_d$ to one. However, the normalised versions $b_d \varepsilon^{-2}$ and $(r_d-1)\varepsilon^{-1}$ quickly converge to non-trivial limits that are consistent for $\varepsilon\leq5 \mu$m. However, this also shows that such estimates remain noisy. This is perhaps unsurprising due to the highly non-linear nature of \eqref{eqn: r_d and b_d}. We therefore introduce an optimisation problem to find suitable rates that are also smooth. 

\subsection{Smooth parameter fitting} \label{Section: smooth fitting}

The goal of the smooth parameter fitting in this section, compared to the direct parameter fitting discussed above, is to obtain more interpretable and consistent results for the rates $r_d,b_d$. From our calculated $\eta_d$ we identify a maximum tree depth $D$ after which $\eta_d=0$. We then spread $K$ fitting points uniformly in the range $0,\dots,D$ and define values $b_k,r_k$ for $k=1,\dots,K$. The functions $b(d),r(d)$ are then determined by taking a smoothed spline between these points (again taking a spline of the log to ensure positivity). This also allows us to extend the functions to observe the limiting values $b_\infty,r_\infty$. Using this smoothed function we find the full range of rates $(b_d,r_d)_{d\geq0}$, calculate $S_d$ and $m_d$ values and therefore our reconstructed $\mathbb{E}[n_d], \mathbb{E}[a_d]$ as in Section \ref{Section: Depth-varying parameters}. Define the cost function
\begin{align}
    C\left( (b_k,r_k)_{k=1,\dots,K} \right) &= \sum_{d=0}^D \left( \frac{\eta_d - \mathbb{E}[n_d]}{\eta_d} \right)^2 + \left( \frac{\alpha_d - \mathbb{E}[a_d]}{\alpha_d} \right)^2 \nonumber\\
    &+ \nu_1 \left( \sum_{k=1}^{K-1} (b_{k+1} - b_{k-1})^2 + (r_{k+1} - r_{k-1})^2 \right) \nonumber\\
    &+ \nu_2 \,\mathds{1}\{ r_\infty < 1 + \sqrt{2b_\infty} \} \,.
\end{align}
Here $\nu_1$ is the strength of the smoothing regularisation and $\nu_2$ is a very high penalty that is added if the condition for existence of a stationary distribution is not met. This cost function (or its log) can then be optimised using a standard optimisation algorithm such as the L-BFGS algorithm implemented in scipy. 

For the majority of the fitting below we use a distance of $\varepsilon=5 \,\mu$m per tree depth, although in principle the fitting is agnostic to this choice. If for example we wished to have a retraction rate of $r=2$ at a depth of 10 $\mu$m then we could take $\varepsilon=5 \,\mu$m and set $r_2=2$. Alternatively we could take $\varepsilon=1 \,\mu$m and set $r_{10}=2$ or any $\varepsilon>0 $ and set $r_{10/\varepsilon}=2$. The only computational difference is the number of points at which the depth is specified, with larger values of $\varepsilon$ potentially leading to a loss of resolution and smaller values of $\varepsilon$ increasing the dimension of the optimisation problem. 

Related fitting problems have been studied for other stochastic models of dendrite growth. In \cite{cavarretta2025mathematical}, the movement of dendrite tips is modelled using branching and annihilating random walks, with the probabilities of branching and annihilation estimated from data. In \cite{chou2020generation} Chou et al. estimate the branching rate along dendritic paths using a heterogeneous point process, similar to our depth-dependent parameter $b_d$, and \cite{samsonovich2005statistical} use a hidden Markov model to infer termination and bifurcation probabilities as functions of distance from the soma. Since branching and termination correspond in our model to nodes with two and zero offspring respectively, the methods developed here are comparable to these approaches to reconstructing observed morphologies, although here we aim specifically to find depth-dependent event rates that would describe not just the observed morphology but also the development that led to it. 

\subsection{Datasets and results} \label{Section: datasets and results}

To demonstrate the smooth parameter fitting outlined in Section \ref{Section: smooth fitting} above we consider several datasets available on NeuroMorpho.org \cite{ascoli2007neuromorpho}. These datasets were chosen as they display distinct features and showcase the range of the model. The fitting could equally be applied to any similar dataset. 

In each case we take $K=50$ fitting points and run the L-BFGS algorithm for 2000 steps. The regularisations are $\nu_1 = 10$ and $\nu_2=100$. Throughout we take a distance of 5 $\mu$m per tree depth. The node counts are taken per primary dendrite. 

Note that due to Proposition \ref{Prop: Rates identifiable} it is possible to fit rates for any curve with smoothing parameter $\nu_1=0$, therefore we may expect good fits for small values of this regularisation. Our hope is that encouraging smoothness in the rates $b_d$, $r_d$ will make it easier to identify how different arbour shapes are generated. 

In addition we examine whether these fitted rates recover three other features: the distribution of path lengths, the maximum tree depth, and the total arbour length. As we consider a copy of the process to correspond to a primary dendrite (see the diagram in Figure \ref{fig:cell centre and copies}) the last two statistics are calculated per primary dendrite. Paths are defined following the convention discussed in Section \ref{Section: branching rate limits}, meaning that paths end at nodes with zero or two offspring. 

For our fitted rates $b_d,r_d$ the stationary distribution corresponds to a GW process with generation-dependent parameters. We do not derive analytical expressions for the distribution of path lengths, maximum depth or total arbour size but instead estimate these distributions by calculating the statistics on 10,000 sampled trees. 

The following datasets are considered. 

\begin{itemize}
    \item Dataset 1: 219 CA1 mouse hippocampal pyramidal neurons from \cite{herring2021genetic}, with data separated into basal and apical dendrites. Results for this dataset are given below. The basal dendrites of this dataset is also used in the creation of Figure \ref{fig:direct estimates}. 
    \item Dataset 2: 244 mouse retinal ganglion cells from \cite{kong2005diversity}, with basal dendrites only. Results for this dataset are given in Appendix \ref{Section: dataset 2}. 
    \item Dataset 3: A smaller dataset of only 18 mouse hippocampal pyramidal neurons from \cite{krieger2007synaptic}, with both basal and apical dendrites. This dataset was selected as the apical dendrites display a clear and consistent `tuft'. Results for this dataset are given in Appendix \ref{Section: dataset 3}. 
    \item Simulated data: From the rate functions $b_d$, $r_d$ for the `short tree' in Figure \ref{fig:examples shapes} we sample $200$ neurons using the corresponding GW process. These simulated neurons are then analysed in the same way, showing in Appendix \ref{Appendix: reconstructing rates} that the known rates can be successfully reconstructed. 
\end{itemize}
 
\subsubsection{Dataset 1} 

\begin{figure}[ht!]
    \centering
    \includegraphics[width=\linewidth]{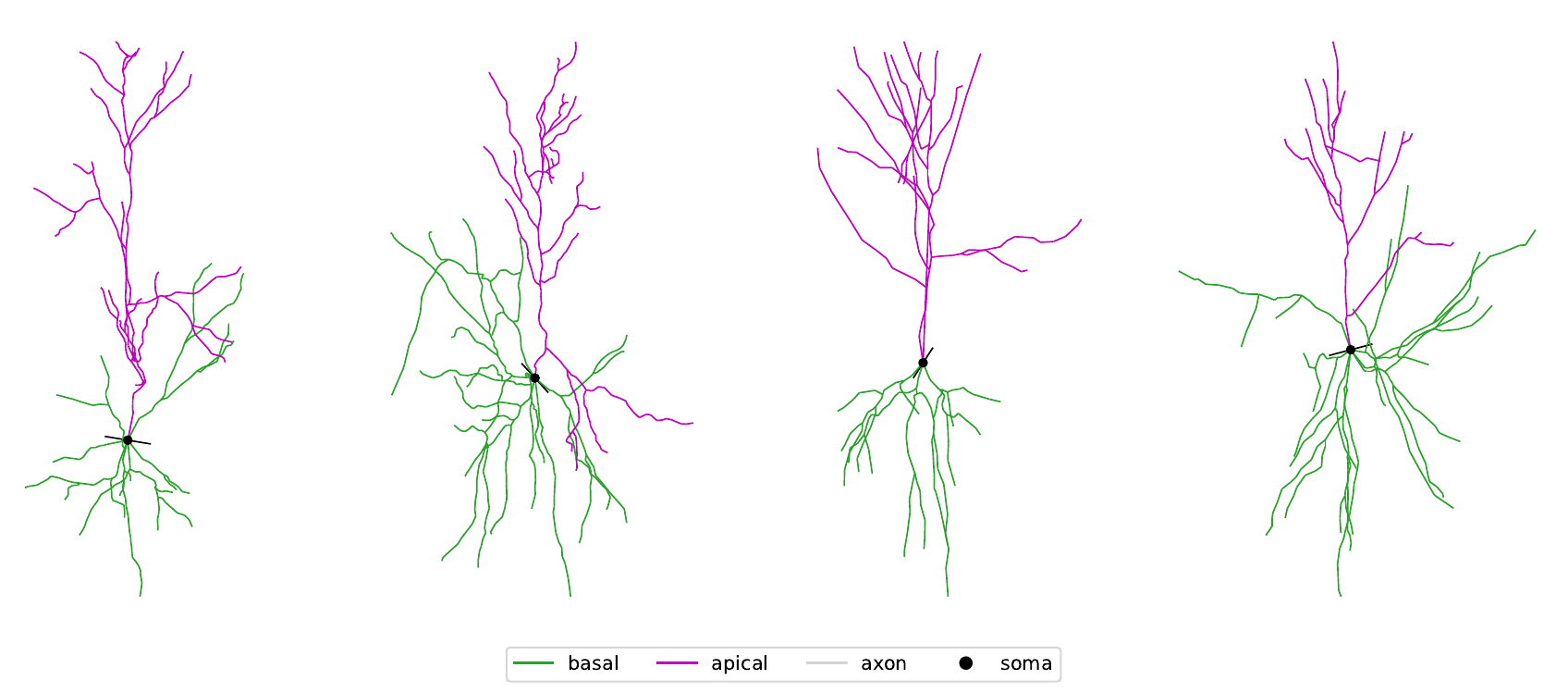}
    \caption{Example neurons from Dataset 1 \cite{herring2021genetic}, with basal dendrites in green and apical dendrites in magenta.}
    \label{fig:dataset 1 examples}
\end{figure}

Several example neurons are shown in Figure \ref{fig:dataset 1 examples} with basal dendrites shown in green and apical dendrites in magenta (following the colour scheme in Neuromorpho.org, these colours are kept throughout the analysis). Note that dendrite types are already indicated in the SWC files and are not determined here. 

\begin{figure}[ht!]
    \centering
    \includegraphics[width=\linewidth]{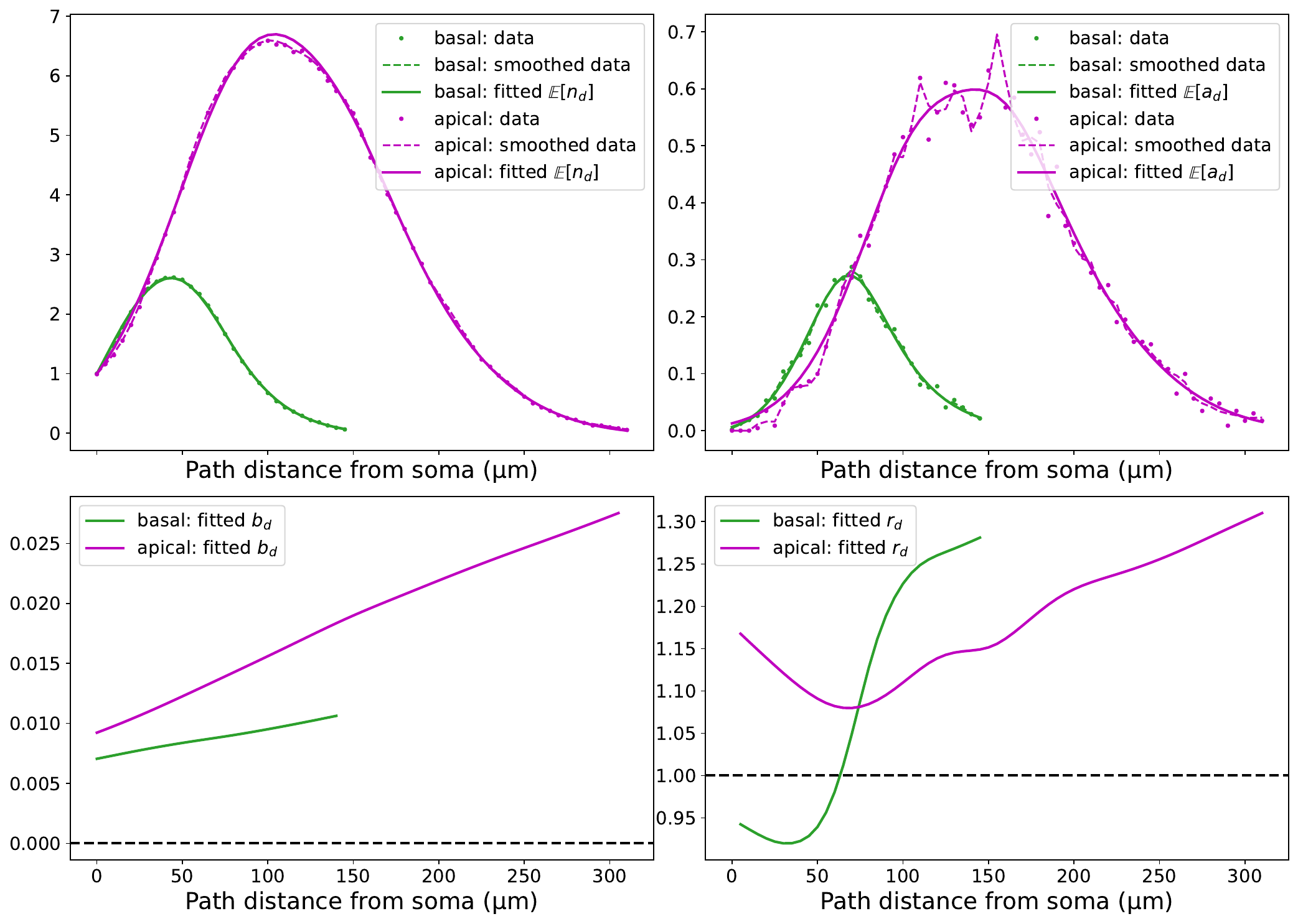}
    \caption{Results of data fitting with depth-dependent parameters for Dataset 1 \cite{herring2021genetic}. The top panels show $\mathbb{E}[n_d]$ and $\mathbb{E}[a_d]$ calculated from data (dots), smoothed data (dashed) and from the optimal parameters (solid). The bottom panels show the corresponding branching rates $b_d$ and retraction rates $r_d$.}
    \label{fig:dataset 1 fitting}
\end{figure}

Results of the smooth parameter fitting are shown in Figure \ref{fig:dataset 1 fitting}. These two dendrite types (basal and apical) are fit separately and in both cases the fitted parameters match extremely well to the data. For both basal and apical dendrites $b_d$ is increasing linearly with $d$, however the two dendrite types have different behaviours in $r_d$. For basal dendrites the shape of $r_d$ is similar to a logistic curve, initially beginning below $1$ then increasing to approximately $r=1.3$. In contrast for apical dendrites $r_d$ is non-monotonic, initially decreasing for $0\leq d\leq 75$ then increasing again. It is interesting to note that, while the curves for $\mathbb{E}[n_d]$ have a visually similar shape for the two dendrite types, their different scales produce different depth-dependent rates.

\begin{figure}[ht!]
    \centering
    \includegraphics[trim = {0 0 0 0.7cm}, clip, width=\linewidth]{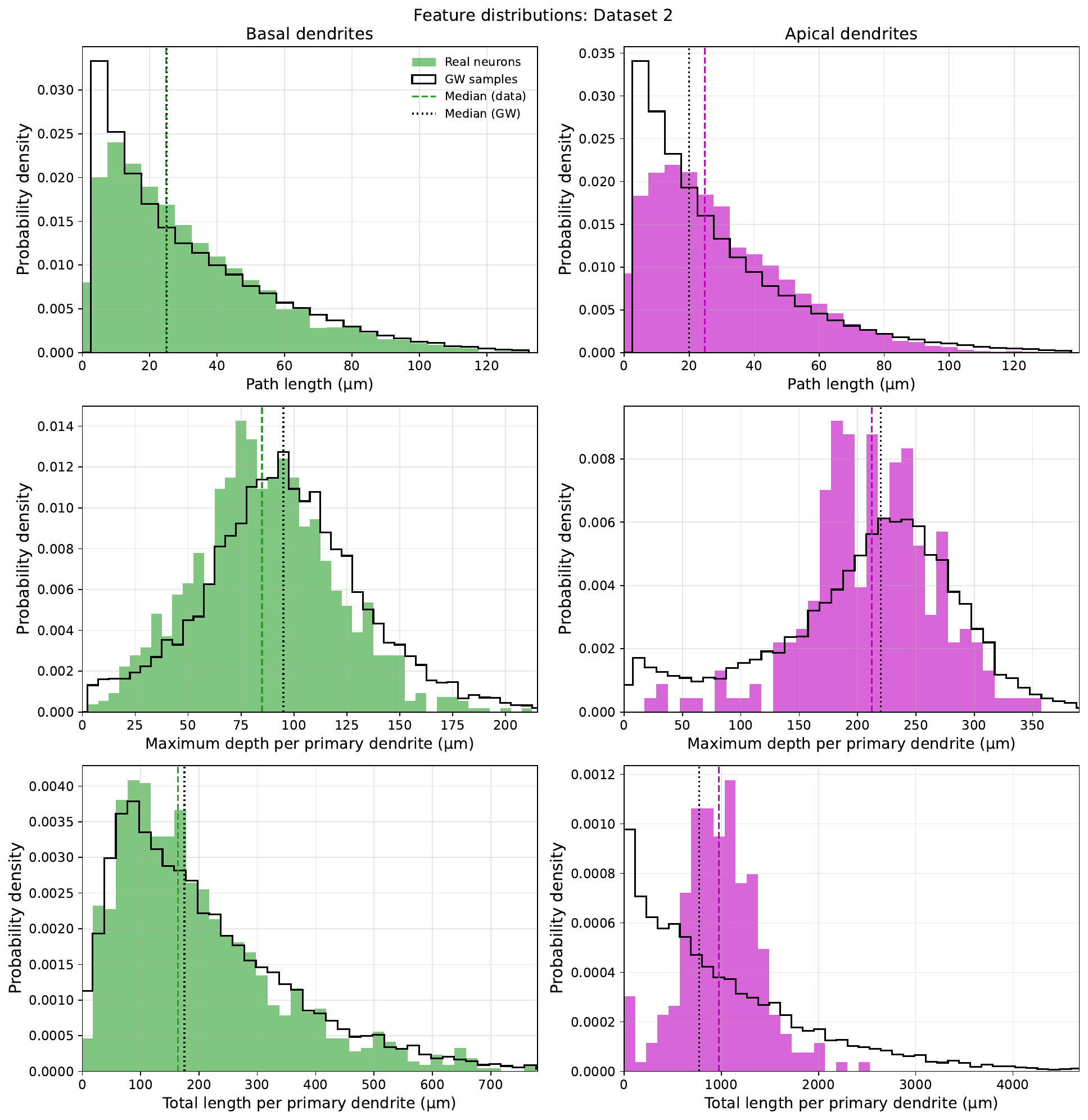}
    \caption{Distributions of features (path length, maximum depth, total arbour size) for Dataset 1 \cite{herring2021genetic}. Basal/apical dendrites are shown on the left/right with the solid green/magenta histogram showing results from real neurons and the black line showing results for simulated neurons (sampled from the GW process corresponding to the fitted rates shown in Figure \ref{fig:dataset 1 fitting}).}
    \label{fig:dataset 1 features}
\end{figure}

In Figure \ref{fig:dataset 1 features} we compare the additional features of the dendritic arbours. All three feature distributions (path length, maximum depth and total length) are captured well for basal dendrites, shown in the left column. In the top left we see a slight overestimation of short paths in the GW process. One possible explanation is that extremely short paths (approximately 5$\mu$m) might be missed in imaging data, leading to a slight undercounting. 

For the apical dendrites, shown in the right column, the differences are more pronounced. Again the GW process predicts too many short paths with lengths $\ell \leq 20 \mu$m. There is also some discrepancy in the distribution of maximum depths, with the GW process predicting generally shorter trees. The largest failure is in capturing the distribution of the total tree length. The expected value is 
\begin{align*}
    \mathbb{E}[\text{total arbour length}] = \varepsilon \mathbb{E}[N] = \varepsilon \sum_{d\geq0} \mathbb{E}[n_d] = \varepsilon \sum_{d\geq0} \left(\prod_{k=0}^{d-1} m_k \right) \,,
\end{align*}
and so is determined directly by the rates. As a result we expect the mean of this distribution to be captured well, but the shape is completely wrong. The GW process follows an exponential distribution while the true distribution is essentially symmetric about its mean. It should be noted that the number of samples is significantly smaller for apical dendrites as each neuron typically has only one primary apical dendrite, whereas they may have several primary basal dendrites. 

These results suggest that a GW process, even with fitted depth-dependent rates, cannot correctly capture all features of the apical dendrites. Therefore the stationary distribution is not a suitable description of these dendrites. In contrast the fit of the stationary distribution to the basal dendrites appears to be much more successful. 

\subsubsection{Dataset 2}

Results for Dataset 2 are shown in Appendix \ref{Section: dataset 2} and are similar to the basal dendrites in Dataset 1. The fitted rates match the calculated node counts extremely well. There is a slight mismatch in the distribution of maximum depths, with the GW process predicting higher trees depths, shifting the distribution to the right. The distribution of paths lengths and total lengths match very well. 

\subsubsection{Dataset 3}

Results for Dataset 3 are shown in Appendix \ref{Section: dataset 3}. These are mouse hippocampal pyramidal neurons, the same cell type as Dataset 1, but with a more distinctive tuft in the apical dendrites leading to a second peak in $\mathbb{E}[n_d]$. Again the fitted rates accurately recreate the node counts, and the distributions across all features fit extremely well for the basal dendrites. As with Dataset 1 there is discrepancy in the distribution of the maximum depth and total length for the apical dendrites. As in Figure \ref{fig:dataset 1 features} the GW process predicts an exponential distribution for total lengths that does not match the data. In addition the GW process predicts a bimodal distribution for the maximum depths with one peak centred around 350$\mu$m and another centred around 900$\mu$m. The latter peak matches the data well but the earlier peak is entirely absent from the data. These short trees are sampled neurons whose GW process stopped before reaching the apical tuft, indicating that this feature is not reliably recreated in the GW process and again that apical dendrites are not well-described by the stationary distribution. 

\subsection{Mixing time}

The results for the datasets above indicate that the fitted stationary distributions are generally successful in capturing the morphology of basal dendrites but less successful for apical dendrites. This is not to suggest that basal dendrites necessarily continue to fluctuate in the stationary distribution once the neuron has reached maturity, instead they may become fixed at some state (see Section \ref{Section: slow down} for further details) but that their distribution is close to that of the stationary distribution when this happens. 

\begin{figure}[ht!]
    \centering
    \includegraphics[width=0.75\linewidth]{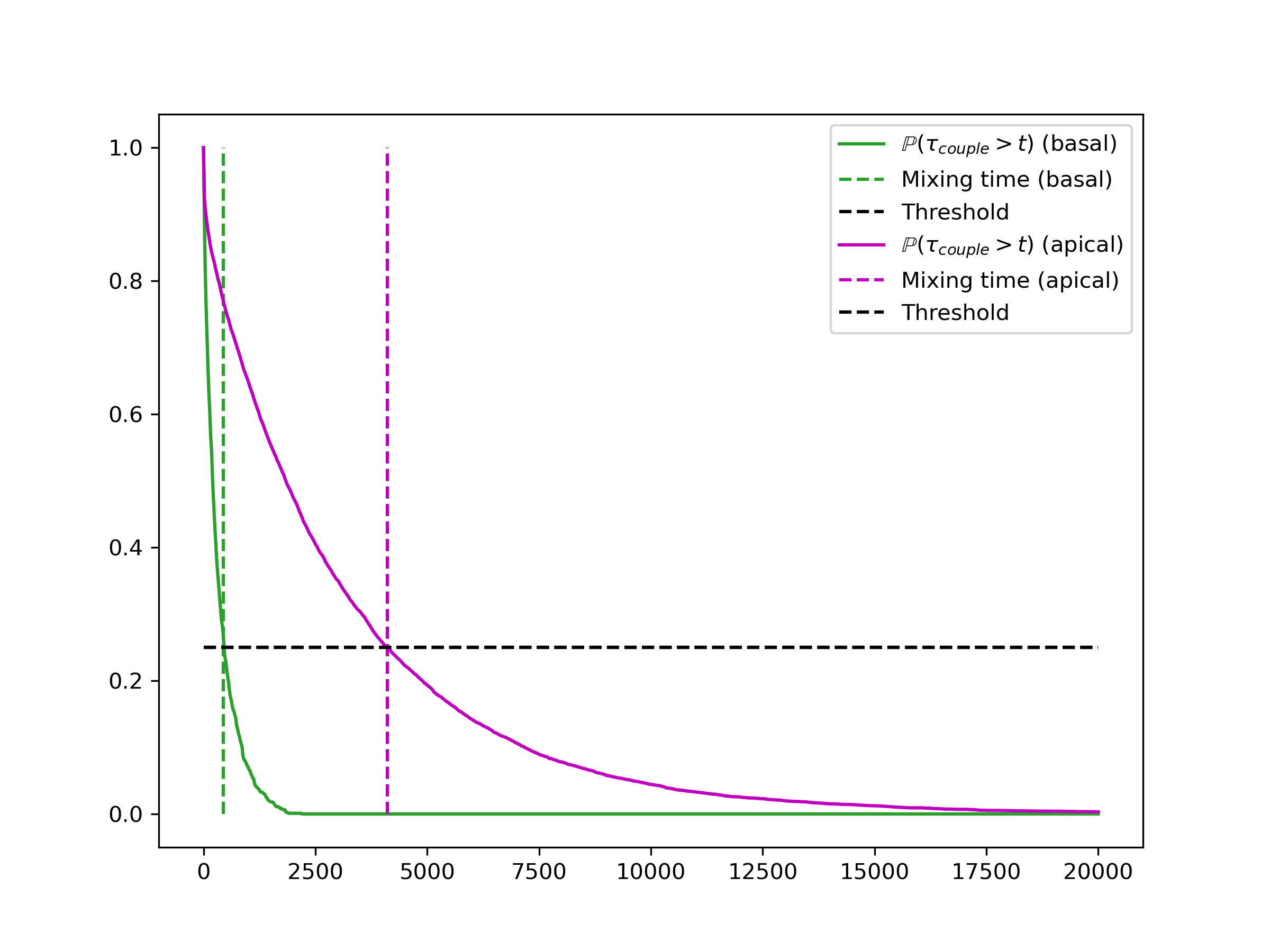}
    \caption{The empirical probabilities $\mathbb{P}(\tau > t)$ from the subtree coupling using fitted rates for Dataset 1.}
    \label{fig:mixing times}
\end{figure}

To support this we examine the mixing time of the stationary distribution for Dataset 1. The mixing time describes how quickly we expect the distribution over the state space to converge to the stationary distribution and is often measured using the total variation distance \cite{levin2026markov}. As we are interested in development we consider the process started from the single node $\circ$ and so wish to estimate the difference between the distribution at time $t$, given by $\mathbb{P}_t(T \, | T_0 = \circ)$ and the stationary distribution $\pi(T)$. This can be estimated using a coupling, see \cite[Section 5.2]{levin2026markov} for details. In fact we may use the subtree coupling introduced in Lemma \ref{Lemma: Subtree coupling} (which is essentially the same for depth-dependent rates) in the following way: take one copy of the process $T_t$ with $T_0 = \circ$ and another copy $T_t'$ with $T_0 \sim \pi$, run the processes using the coupling so that $T_t \preceq T_t' \, \forall \, t\geq0$, record the time $\tau$ at which the processes first meet, that is 
\begin{align*}
    \tau = \inf_{t\geq0} \{ t : T_t = T_t' \} \,.
\end{align*}
By construction of the coupling once the processes meet they will then continue to move together. Applying Theorem 5.2 from \cite{levin2026markov} we have that 
\begin{align*}
    \| \mathbb{P}_t(\cdot \, | T_0 = \circ) - \pi(\cdot) \|_{TV} \leq \mathbb{P}(\tau > t) \,.
\end{align*}
By simulating the coupled process many times we can empirically approximate $\mathbb{P}(\tau > t)$. Following the standard approach in \cite{levin2026markov} we set a threshold of $\epsilon = 1/4$ and find the mixing time 
\begin{align*}
    t^* = \inf_{t\geq 0} \{ t : \mathbb{P}(\tau > t) \leq 1/4 \} \,.
\end{align*}
Results are shown for Dataset 1 in Figure \ref{fig:mixing times}. For basal dendrites we have $t^*=440$ while for apical dendrites $t^*=4104$. This indicates that the stationary distribution for basal dendrites is approached significantly quicker than the stationary distribution for apical dendrites. This supports the interpretation that the distribution of real basal dendrites could rapidly approach the model's stationary distribution, explaining the good fit observed without the assumption that dendrites continue to fluctuate once they are mature. Apical dendrites meanwhile are not well represented by the stationary distribution, which in any case is approached on a much slower timescale. 

It should be noted that the simulations above use the fitted rates and so take $g_d\equiv1$. It is possible that a complete fit of all rates from video data would show differences in timescales between apical and basal dendrites which could affect the mixing times. Setting $g_d\equiv1$ is necessary as we only have single timepoint data and gives both dendrite types the same overall timescale.

\section{Supercritical regime} \label{Section: supercritical}

The results above indicate that the stationary distribution is successful in fitting certain dendrites but not others. In particular, apical dendrites of pyramidal neurons do not appear to follow a distribution of this form but may be better described by parameters in the supercritical $r<r^*$ regime in which no stationary distribution exists. We therefore turn our attention back to the analysis of the model in this regime. For simplicity we study the case with constant parameters. 

The argument in Section \ref{Section: Critical retraction rate} indicates that the expected number of nodes will continue to grow when $r<r^*$. However, this makes use of several approximations (including treating $(A,N)$ as a Markov process, using $A\approx cN$, and a mean-field scaling for $c$) that cannot be made rigorous. In this section we give two results on cases in which the process is indeed transient. 

\begin{proposition} \label{Prop: transient for r<g}
    The process is transient for any $r<g$. 
\end{proposition}
\begin{proof}
    From the limiting processes discussed in Section \ref{Section: branching rate limits} we see that when $b=0$ the process is transient if $r<g$. Using the coupling result \ref{Prop: b coupling} this implies that the process is transient when $r<g$ for any $b\geq0$.
\end{proof}

This leaves a gap for $g<r<r^*$ in which the process may be either transient or null-recurrent. While we cannot provide a complete closure of this gap in all cases, we give several results below in this direction. 

\begin{theorem} \label{Thm: Transience}
    For $g \geq b/2$ and $r<g + \sqrt{2bg}$ the process is transient. 
\end{theorem}
\begin{proof}
    See Appendix \ref{Appendix: Transience} for the full proof. The strategy of the proof is to use techniques from \cite{lyons2005probability} which draws an analogy between reversible processes and flows through an electrical network. We construct a specific flow with finite energy that shows the process is transient. This construction requires growing trees node-by-node while still matching the GW distribution, which is only possible for $g \geq b/2$ (see \cite{fleurat2024growing,janson2006conditioned}). 
\end{proof}

We can then use a coupling to improve upon this result. 

\begin{proposition} \label{Prop: increasing b gives more transience}
    For fixed $g$ and $r$, if the process with branching rate $b$ is transient then it is also transient with branching rate $b'>b$. 
\end{proposition}
\begin{proof}
    Let $T$ be a version of the process with branching rate $b$ and $T'$ a version with branching rate $b'$. Assume $T_0=T'_0$. We use the coupling of Proposition \ref{Prop: b coupling} to give that $T_t \preceq T'_t$. Thus $T'$ can return to the state $\circ$ only when $T$ does, hence transience of $T$ implies transience of $T'$. This is natural since increasing $b$ simply causes the tree to grow faster. 
\end{proof}

\begin{corollary} \label{Cor: additional transience}
    For $r < 3g$, the process is transient for $b > (r-g)^2/(2g)$. 
\end{corollary}
\begin{proof}
    For $b=2g$ the threshold for $r$ becomes $r^*=g+\sqrt{2bg} = 3g$, so Theorem \ref{Thm: Transience} gives the result for $b=2g$. Proposition \ref{Prop: increasing b gives more transience} then extends this to all higher values of $b$. 
\end{proof}

\begin{figure}[ht!]
    \centering
    \includegraphics[width=0.5\linewidth]{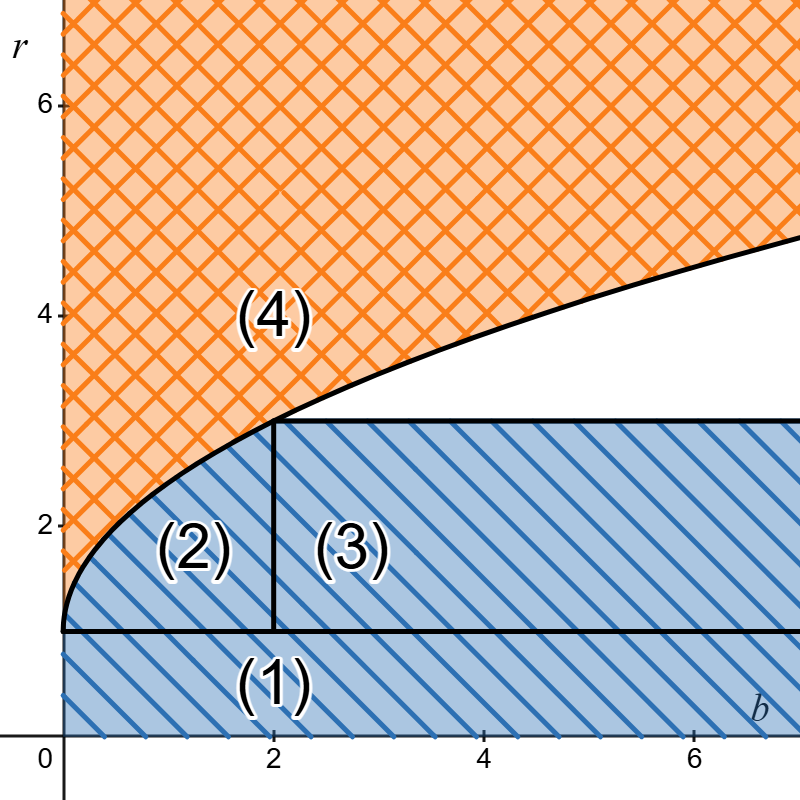}
    \caption{Diagram of long-term behaviour with $g=1$. In orange (cross-hatched) regions the process has a unique stationary distribution. In blue (dashed) regions the process is transient. In white regions the process is conjectured to be transient but this is not covered by existing results. Each number corresponds to a different result.}
    \label{fig:transience regions}
\end{figure}

Figure \ref{fig:transience regions} summarises our results on the long-term behaviour. Time is rescaled such that $g=1$. In the upper orange, cross-hatched region (4) we have $r\geq 1 + \sqrt{2b}$ and so the process has a unique stationary distribution by Theorem \ref{Thm: Stationary dist}. The blue, dashed regions cover areas the process is transient: region (1) from Proposition \ref{Prop: transient for r<g}, region (2) from Theorem \ref{Thm: Transience}, and region (3) from Corollary \ref{Cor: additional transience}. In the remaining white space, where $b>2$ and $3 < r < 1 + \sqrt{2b}$, we conjecture that the process is again transient but a new proof method is required. This does not address the case with depth-dependent parameters, but again we expect that the process is transient where a stationary distribution does not exist. 

We conclude this section by noting that, just as the process with extinction goes extinct almost surely for $r\geq r^*$, the process has a non-zero probability of surviving indefinitely exactly in the regions in which the process without extinction is transient. 

\section{Slow-down} \label{Section: slow down}

We have shown in Section \ref{Section: datasets and results} that the stationary distribution does not fit well to some apical dendrites, suggesting they may lie in a supercritical transient regime. However, such dendrites do not grow to become infinitely large, indicating that some other effect curtails their growth. This could be a natural slowdown in activity as the neuron matures, a change in the environment making activity more challenging (e.g. available space being occupied by neighbouring neurons), or an external signal to stop development. Several existing models of neurons also include time-dependent parameters, for example \cite{shree2022dynamic,ferreira2020achieving}. Each of the phenomena discussed gives rise to a slow-down of the dynamics, which could be applied to either the model with constant parameters or depth-dependent parameters. In this section we examine how this can be incorporated in our model. 

We begin with the simplest case that after some specified timepoint $t^*$ the process begins to slow down. This corresponds to a time rescaling by $\xi(t)\leq 1$ where $\xi(t)=1$ for $t\leq t^*$ and $\xi(t)<1$ thereafter. If the integral 
\begin{align} \label{Eqn: xi integral}
    t^* + \int_{t^*}^t \xi(s) \, ds \,,
\end{align}
converges to a finite limit $\Xi$ as $t\to\infty$, then the probability distribution of the slowed process converges to a limit $\mathbb{P}_\infty$ given by 
\begin{align*}
    \mathbb{P}_\infty(T) = \sum_{T_0 \in \mathcal{T}} \mathbb{P}(T_{\Xi}= T \,|\, T_0) \, P_0(T_0) \,,
\end{align*}
where $P_0$ is the initial distribution. Hence the behaviour of the slowed process can be understood by studying the behaviour of the original process at time $t=\Xi$. If the above limit \eqref{Eqn: xi integral} does not converge then the long-time behaviour of the slowed process is the same at that of the original process. 

A similar result holds if the slowdown is random, provided that the limit \eqref{Eqn: xi integral} converges almost surely. In this case we would have a probability distribution for the `final' time $\Xi$ that could be integrated against to give the limiting distribution. Similarly the fixed time $t^*$ could be replaced with a stopping time, such at $N$ hitting some target size $\Tilde{N}$, or the receipt of some external signal. In this case we again require that the integral \eqref{Eqn: xi integral} is finite almost surely (meaning both the stopping time and accumulated slow down must be finite) and we would have a distribution over $\Xi$. In this case the initial distribution $P_0$ would be replaced with the distribution of the process at the stopping time.

Naturally if the slow-down is not uniform across the growth, branching and retraction events and across depths then the correspondence with a time rescaling breaks down and a different process emerges. 

An alternative view on slow-down is that event rates may have some dependence on the overall tree size. For example the growth rate could scale as $g N^{-1}$. This introduces a state-dependent time rescaling, resulting in a `slowed model'. The original generator $\mathcal{L}f(T)$ is replaced by $\xi(T) \mathcal{L}f(T)$ where $0<\xi(T)\leq 1$ is the slow-down applied to state $T$. The earlier example has $\xi(T) = N^{-1}$. The requirement $\xi(T)>0$ prevents the process becoming deterministically frozen at a particular state. Such a change does not affect the transition probabilities of the jump chain, only the timescale of jumps, hence if the original process is transient the slowed process is also transient. In all regions where the long-time behaviour has been rigorously established for the original model it is unchanged in the slowed model.

\section{Discussion} \label{section: discussion}

This paper adapts the segment discretisation model of dendrites introduced in \cite{nugent2026construction} by allowing different growth and retraction rates, giving a stochastic tree with growth, branching and retraction events. Above the critical retraction threshold $r^* = g + \sqrt{2bg}$ the process reaches a stationary distribution whose properties were studied in Section \ref{Section: Stationary distribution}. This revealed that in the constant parameter case, expected tree size in the stationary distribution is very small unless $r$ is only slightly above $r^*$ (see Figure \ref{fig:expected values N and A}) and the shape, described through $\mathbb{E}[n_d]$, does not match typical neuron morphologies. This means the stationary distribution is unlikely to reflect a real dendritic arbour, however some features such as exponentially distributed branch lengths are recovered. The extension introduced in Section \ref{Section: Depth-varying parameters} offers a possible solution to this problem by allowing the parameters to vary with node depth, creating significantly more flexibility in the stationary distribution. In Section \ref{Section: datasets and results} we showed that this can be fit to multiple different datasets. In all cases there is a good fit to $\mathbb{E}[n_d]$ and $\mathbb{E}[a_d]$ but agreement with other features such as maximum tree depth and total length were less consistent. In the datasets tested, basal dendrites fit well to the GW process while apical dendrites did not. This suggests that the distribution of mature basal dendrites is well-captured by the stationary distribution. As the mixing time in this case is also relatively short this distribution is approached rapidly, suggesting the fitted parameters may accurately recreate basal dendrite growth (although this would need to be verified using time-lapse video data). As apical dendrites are not well-captured by the fitted stationary distribution this suggests they may lie in a supercritical parameter regime and require some additional signal, either internal or external, to prevent indefinite growth. 

With the data available on NeuroMorpho.org we cannot estimate all rates, only the relative rates in the stationary distribution. A natural direction for future research is to fit the model to timeseries data, this would allow an estimation of all three rates and a description of either the approach to the stationary distribution or growth in the supercritical regime. However, this would require tracked morphologies over time with a sufficiently high temporal resolution. In addition the correspondence with a GW process holds only in the stationary distribution and so cannot be used to describe dynamic behaviour. Therefore an alternative method would be needed to identify the dynamics of $\mathbb{E}[n_d^{(i)}]$ and describe the tree's growth.

When originally introduced in \cite{nugent2026construction} the segment discretisation was proposed as a means of simulating a model with continuous dendrite paths. Letting $\varepsilon$ be the length of each segment, the original continuous model is recovered in the limit $\varepsilon\to0$. Parameters are also scaled such that $g=r=\alpha \varepsilon^{-2}$ and $b = \beta\varepsilon$, although alternative scalings could be explored (including those suggested in Section \ref{Section: direct estimates}). In this paper we considered exclusively finite trees but the graphical construction of the process could allow an extension to infinite trees. Scaling $\varepsilon\to0$ means that such infinite trees could represent continuous dendrite paths (rather than infinitely large neurons) and so find a practical application. In this limit there is also a natural comparison with continuum random trees \cite{duquesne2002random} which arise as the limit of rescaled GW trees, providing a direct link with the stationary distribution of our process. Techniques for continuous random trees could be useful in studying the dynamics in the $\varepsilon\to0$ limit. 

As noted in the Introduction, models of branching morphogenesis have applications outside neuroscience. An interesting future direction would be to apply this model to other scenarios such as root growth, in which the arbour density at different depths affects competition and ecological outcomes \cite{van2026vegetation}. Overall, the process studied in this paper has significant potential as a model of dendrites and other instances of branching morphogenesis, as well as posing several interesting mathematical challenges. 

\bibliography{bibliography}

@book{yin2012continuous,
  title={Continuous-time Markov chains and applications: a singular perturbation approach},
  author={Yin, George G and Zhang, Qing},
  year={2012},
  publisher={Springer}
}

@article{yin2004two,
  title={Two-time-scale Markov chains and applications to quasi-birth-death queues},
  author={Yin, G and Zhang, Hanqin},
  journal={SIAM journal on applied mathematics},
  volume={65},
  number={2},
  pages={567--586},
  year={2004},
  publisher={SIAM}
}

@article{nugent2026construction,
  title={Construction and simulation of a path-valued model of dendrite development},
  author={Nugent, Andrew and Page, Karen M and Zaikin, Alexey and Andreae, Laura C},
  journal={Journal of Mathematical Biology},
  volume={93},
  number={6},
  pages={78},
  year={2026},
  publisher={Springer}
}

@book{liggett1985interacting,
  title={Interacting particle systems},
  author={Liggett, Thomas Milton and Liggett, Thomas M},
  volume={2},
  year={1985},
  publisher={Springer}
}

@book{chung2005markov,
  title={Markov processes, Brownian motion, and time symmetry},
  author={Chung, Kai Lai and Walsh, John B},
  year={2005},
  publisher={Springer}
}

@book{doob1984classical,
  title={Classical potential theory and its probabilistic counterpart},
  author={Doob, Joseph L and others},
  volume={19},
  year={1984},
  publisher={Springer}
}

@article{mode1971multitype,
  title={Multitype branching processes: theory and applications},
  author={Mode, Charles J},
  journal={(No Title)},
  year={1971}
}

@book{athreya2012branching,
  title={Branching processes},
  author={Athreya, Krishna B and Ney, Peter E},
  year={2012},
  publisher={Springer Science \& Business Media}
}

@book{harrison2010shaping,
  title={The shaping of life: the generation of biological pattern},
  author={Harrison, Lionel G},
  year={2010},
  publisher={Cambridge University Press},
  address = {Cambridge}
}

@article{hannezo2018statistical,
  title={Statistical theory of branching morphogenesis},
  author={Hannezo, Edouard and Simons, Benjamin D},
  journal={Development, Growth \& Differentiation},
  volume={60},
  number={9},
  pages={512--521},
  year={2018},
  publisher={Wiley Online Library}
}

@article{iber2013control,
  title={The control of branching morphogenesis},
  author={Iber, Dagmar and Menshykau, Denis},
  journal={Open biology},
  volume={3},
  number={9},
  year={2013},
  publisher={The Royal Society}
}

@book{fleury2013branching,
  title={Branching in nature: dynamics and morphogenesis of branching structures, from cell to river networks},
  author={Fleury, Vincent and Gouyet, J-F and L{\'e}onetti, Marc},
  year={2013},
  publisher={Springer Science \& Business Media}
}

@article{shree2022dynamic,
  title={Dynamic instability of dendrite tips generates the highly branched morphologies of sensory neurons},
  author={Shree, Sonal and Sutradhar, Sabyasachi and Trottier, Olivier and Tu, Yuhai and Liang, Xin and Howard, Jonathon},
  journal={Science Advances},
  volume={8},
  number={26},
  pages={eabn0080},
  year={2022},
  publisher={American Association for the Advancement of Science}
}

@article{kirchner2025dendritic,
  title={Dendritic growth and synaptic organization from activity-independent cues and local activity-dependent plasticity},
  author={Kirchner, Jan H and Euler, Lucas and Fritz, Ingo and Ferreira Castro, Andr{\'e} and Gjorgjieva, Julijana},
  journal={Elife},
  volume={12},
  pages={RP87527},
  year={2025},
  publisher={eLife Sciences Publications, Ltd}
}

@article{cuntz2012scaling,
  title={A scaling law derived from optimal dendritic wiring},
  author={Cuntz, Hermann and Mathy, Alexandre and H{\"a}usser, Michael},
  journal={Proceedings of the National Academy of Sciences},
  volume={109},
  number={27},
  pages={11014--11018},
  year={2012},
  publisher={National Academy of Sciences}
}

@article{hannezo2017unifying,
  title={A unifying theory of branching morphogenesis},
  author={Hannezo, Edouard and Scheele, Colinda LGJ and Moad, Mohammad and Drogo, Nicholas and Heer, Rakesh and Sampogna, Rosemary V and Van Rheenen, Jacco and Simons, Benjamin D},
  journal={Cell},
  volume={171},
  number={1},
  pages={242--255},
  year={2017},
  publisher={Elsevier}
}

@article{kiddie2005biologically,
  title={Biologically plausible models of neurite outgrowth},
  author={Kiddie, Gregor and McLean, Douglas and Van Ooyen, Arjen and Graham, Bruce},
  journal={Progress in Brain Research},
  volume={147},
  pages={67--80},
  year={2005},
  publisher={Elsevier}
}

@article{luczak2006spatial,
  title={Spatial embedding of neuronal trees modeled by diffusive growth},
  author={Luczak, Artur},
  journal={Journal of Neuroscience Methods},
  volume={157},
  number={1},
  pages={132--141},
  year={2006},
  publisher={Elsevier}
}

@article{van2011stochastic,
  title={Stochastic continuous time neurite branching models with tree and segment dependent rates},
  author={Van Elburg, Ronald AJ},
  journal={Journal of Theoretical Biology},
  volume={276},
  number={1},
  pages={159--173},
  year={2011},
  publisher={Elsevier}
}

@article{oliveri2022mathematical,
  title={Mathematical models of neuronal growth},
  author={Oliveri, Hadrien and Goriely, Alain},
  journal={Biomechanics and Modeling in Mechanobiology},
  volume={21},
  number={1},
  pages={89--118},
  year={2022},
  publisher={Springer}
}

@article{van1997natural,
  title={Natural variability in the number of dendritic segments: model-based inferences about branching during neurite outgrowth},
  author={Van Pelt, Jaap and Dityatev, Alexander E and Uylings, Harry BM},
  journal={Journal of Comparative Neurology},
  volume={387},
  number={3},
  pages={325--340},
  year={1997},
  publisher={Wiley Online Library}
}

@article{spruston2008pyramidal,
  title={Pyramidal neurons: dendritic structure and synaptic integration},
  author={Spruston, Nelson},
  journal={Nature Reviews Neuroscience},
  volume={9},
  number={3},
  pages={206--221},
  year={2008},
  publisher={Nature Publishing Group UK London}
}

@article{makarov2023dendrites,
  title={Dendrites and efficiency: Optimizing performance and resource utilization},
  author={Makarov, Roman and Pagkalos, Michalis and Poirazi, Panayiota},
  journal={Current Opinion in Neurobiology},
  volume={83},
  pages={102812},
  year={2023},
  publisher={Elsevier}
}

@article{matthews2007dendrite,
  title={Dendrite self-avoidance is controlled by {D}scam},
  author={Matthews, Benjamin J and Kim, Michelle E and Flanagan, John J and Hattori, Daisuke and Clemens, James C and Zipursky, S Lawrence and Grueber, Wesley B},
  journal={Cell},
  volume={129},
  number={3},
  pages={593--604},
  year={2007},
  publisher={Elsevier}
}

@article{soba2007drosophila,
  title={Drosophila sensory neurons require {D}scam for dendritic self-avoidance and proper dendritic field organization},
  author={Soba, Peter and Zhu, Sijun and Emoto, Kazuo and Younger, Susan and Yang, Shun-Jen and Yu, Hung-Hsiang and Lee, Tzumin and Jan, Lily Yeh and Jan, Yuh-Nung},
  journal={Neuron},
  volume={54},
  number={3},
  pages={403--416},
  year={2007},
  publisher={Elsevier}
}

@article{emoto2004control,
  title={Control of dendritic branching and tiling by the {T}ricornered-kinase/{F}urry signaling pathway in {D}rosophila sensory neurons},
  author={Emoto, Kazuo and He, Ying and Ye, Bing and Grueber, Wesley B and Adler, Paul N and Jan, Lily Yeh and Jan, Yuh-Nung},
  journal={Cell},
  volume={119},
  number={2},
  pages={245--256},
  year={2004},
  publisher={Elsevier}
}

@article{ferreira2020achieving,
  title={Achieving functional neuronal dendrite structure through sequential stochastic growth and retraction},
  author={Ferreira Castro, Andr{\'e} and Baltruschat, Lothar and St{\"u}rner, Tomke and Bahrami, Amirhoushang and Jedlicka, Peter and Tavosanis, Gaia and Cuntz, Hermann},
  journal={Elife},
  volume={9},
  pages={e60920},
  year={2020},
  publisher={eLife Sciences Publications, Ltd}
}

@article{ouyang2025neurons,
  title={Neurons exploit stochastic growth to rapidly and economically build dense radially oriented dendritic arbors},
  author={Ouyang, Xiaoyi and Sutradhar, Sabyasachi and Trottier, Olivier and Shree, Sonal and Yu, Qiwei and Tu, Yuhai and Howard, Jonathon},
  journal={bioRxiv},
  year={2025}
}

@article{hely2001computational,
  title={A computational model of dendrite elongation and branching based on MAP2 phosphorylation},
  author={Hely, Tim A and Graham, Bruce and Van Ooyen, Arjen},
  journal={Journal of theoretical biology},
  volume={210},
  number={3},
  pages={375--384},
  year={2001},
  publisher={Elsevier}
}

@article{palavalli2021deterministic,
  title={Deterministic and stochastic rules of branching govern dendrite morphogenesis of sensory neurons},
  author={Palavalli, Amrutha and Tiz{\'o}n-Escamilla, Nicol{\'a}s and Rupprecht, Jean-Fran{\c{c}}ois and Lecuit, Thomas},
  journal={Current Biology},
  volume={31},
  number={3},
  pages={459--472},
  year={2021},
  publisher={Elsevier}
}

@article{van1986topological,
  title={Topological properties of binary trees grown with order-dependent branching probabilities},
  author={Van Pelt, J and Verwer, RWH},
  journal={Bulletin of mathematical biology},
  volume={48},
  number={2},
  pages={197--211},
  year={1986},
  publisher={Elsevier}
}

@article{van1983exact,
  title={The exact probabilities of branching patterns under terminal and segmental growth hypotheses},
  author={Van Pelt, J and Verwer, RWH},
  journal={Bulletin of mathematical biology},
  volume={45},
  number={2},
  pages={269--285},
  year={1983},
  publisher={Elsevier}
}

@article{van1992tree,
  title={Tree asymmetry—a sensitive and practical measure for binary topological trees},
  author={Van Pelt, Jaap and Uylings, Harry BM and Verwer, Ronald WH and Pentney, Roberta J and Woldenberg, Michael J},
  journal={Bulletin of mathematical biology},
  volume={54},
  number={5},
  pages={759--784},
  year={1992},
  publisher={Elsevier}
}

@article{van2001need,
  title={The need for integrating neuronal morphology databases and computational environments in exploring neuronal structure and function},
  author={van Pelt, Jaap and van Ooyen, Arjen and Uylings, Harry BM},
  journal={Anatomy and embryology},
  volume={204},
  number={4},
  pages={255--265},
  year={2001},
  publisher={Springer}
}

@article{cuntz2010one,
  title={One rule to grow them all: a general theory of neuronal branching and its practical application},
  author={Cuntz, Hermann and Forstner, Friedrich and Borst, Alexander and H{\"a}usser, Michael},
  journal={PLoS computational biology},
  volume={6},
  number={8},
  pages={e1000877},
  year={2010},
  publisher={Public Library of Science San Francisco, USA}
}

@article{lin2018modelling,
  title={Modelling brain-wide neuronal morphology via rooted Cayley trees},
  author={Lin, Congping and Huang, Yuanfei and Quan, Tingwei and Zhang, Yiwei},
  journal={Scientific reports},
  volume={8},
  number={1},
  pages={15666},
  year={2018},
  publisher={Nature Publishing Group UK London}
}

@article{bansaye2026growing,
  title={Growing random planar network with oriented branching and fusion},
  author={Bansaye, Vincent and Raoul, Gael and Tomasevic, Milica},
  journal={arXiv preprint arXiv:2604.19184},
  year={2026}
}

@article{bean2008markovian,
  title={Markovian trees: properties and algorithms},
  author={Bean, Nigel G and Kontoleon, Nectarios and Taylor, Peter G},
  journal={Annals of Operations Research},
  volume={160},
  number={1},
  pages={31--50},
  year={2008},
  publisher={Springer}
}

@inproceedings{aldous1998tree,
  title={Tree-valued Markov chains derived from Galton-Watson processes},
  author={Aldous, David and Pitman, Jim},
  booktitle={Annales de l'Institut Henri Poincare (B) Probability and Statistics},
  volume={34},
  number={5},
  pages={637--686},
  year={1998},
  organization={Elsevier}
}

@article{lambert2013birth,
  title={Birth--death models and coalescent point processes: The shape and probability of reconstructed phylogenies},
  author={Lambert, Amaury and Stadler, Tanja},
  journal={Theoretical population biology},
  volume={90},
  pages={113--128},
  year={2013},
  publisher={Elsevier}
}

@article{nee1994reconstructed,
  title={The reconstructed evolutionary process},
  author={Nee, Sean and May, Robert M and Harvey, Paul H},
  journal={Philosophical Transactions: Biological Sciences},
  pages={305--311},
  year={1994},
  publisher={JSTOR}
}

@article{arthreya2005branching,
  title={Branching-coalescing particle systems},
  author={Arthreya, Siva R and Swart, Jan M},
  journal={Probability theory and related fields},
  volume={131},
  number={3},
  pages={376--414},
  year={2005},
  publisher={Springer}
}

@article{sturm2015particle,
  title={A particle system with cooperative branching and coalescence},
  author={Sturm, Anja and Swart, Jan M},
  year={2015}
}

@article{lucas2026minimal,
  title={Minimal branching and fusion morphogenesis approaches biological multi-objective optimality},
  author={Lucas, Maxime and Bisot, Corentin and Petri, Giovanni and Declerck, St{\'e}phane and Carletti, Timoteo},
  journal={arXiv preprint arXiv:2601.03877},
  year={2026}
}

@article{guo2017recursive,
  title={A recursive algorithm for trees and forests},
  author={Guo, Song and Guo, Victor JW},
  journal={Discrete Mathematics},
  volume={340},
  number={4},
  pages={695--703},
  year={2017},
  publisher={Elsevier}
}

@article{etherington1940some,
  title={Some problems of non-associative combinations (I)},
  author={Etherington, IMH},
  journal={Edinburgh Mathematical Notes},
  volume={32},
  pages={i--vi},
  year={1940},
  publisher={Cambridge University Press}
}

@article{ganguly2016morphology,
  title={Morphology of fly larval class IV dendrites accords with a random branching and contact based branch deletion model},
  author={Ganguly, Sujoy and Trottier, Olivier and Liang, Xin and Bowne-Anderson, Hugo and Howard, Jonathon},
  journal={arXiv preprint arXiv:1611.05918},
  year={2016}
}

@article{vormberg2017universal,
  title={Universal features of dendrites through centripetal branch ordering},
  author={Vormberg, Alexandra and Effenberger, Felix and Muellerleile, Julia and Cuntz, Hermann},
  journal={PLoS computational biology},
  volume={13},
  number={7},
  pages={e1005615},
  year={2017},
  publisher={Public Library of Science San Francisco, CA USA}
}

@article{van2026vegetation,
  title={Vegetation pattern formation induced by local growth outpacing susceptibility to non-local competition},
  author={Van Der Voort, Jelle and Martinez-Garcia, Ricardo and Doelman, Arjen},
  journal={Journal of Theoretical Biology},
  pages={112441},
  year={2026},
  publisher={Elsevier}
}

@article{meir1978altitude,
  title={On the altitude of nodes in random trees},
  author={Meir, Amram and Moon, John W},
  journal={Canadian journal of Mathematics},
  volume={30},
  number={5},
  pages={997--1015},
  year={1978},
  publisher={Cambridge University Press}
}

@article{seelbach2022distinct,
  title={Distinct fringe subtrees in random trees},
  author={Seelbach Benkner, Louisa and Wagner, Stephan},
  journal={Algorithmica},
  volume={84},
  number={12},
  pages={3686--3728},
  year={2022},
  publisher={Springer}
}

@article{janson2012simply,
  title={Simply generated trees, conditioned Galton―Watson trees, random allocations and condensation},
  author={Janson, Svante},
  journal={Discrete Mathematics \& Theoretical Computer Science},
  year={2012},
  publisher={Episciences. org}
}

@article{otter1949multiplicative,
  title={The multiplicative process},
  author={Otter, Richard},
  journal={The Annals of Mathematical Statistics},
  pages={206--224},
  year={1949},
  publisher={JSTOR}
}

@article{dwass1969total,
  title={The total progeny in a branching process and a related random walk},
  author={Dwass, Meyer},
  journal={Journal of Applied Probability},
  volume={6},
  number={3},
  pages={682--686},
  year={1969},
  publisher={Cambridge University Press}
}

@inproceedings{fearn1972galton,
  title={Galton-Watson processes with generation dependence},
  author={Fearn, Dean H},
  booktitle={Proceedings of the Sixth Berkeley Symposium on Mathematical Statistics and Probability (Univ. California, Berkeley, Calif., 1970/1971)},
  volume={4},
  pages={159--172},
  year={1972}
}

@article{rasmussen2025modeling,
  title={Modeling electrical distribution networks with inhomogeneous Galton-Watson trees},
  author={Rasmussen, Jakob G and Pedersen, Troels and Olsen, Rasmus L},
  journal={Methodology and Computing in Applied Probability},
  volume={27},
  number={4},
  pages={92},
  year={2025},
  publisher={Springer}
}

@article{bird2019dissecting,
  title={Dissecting sholl analysis into its functional components},
  author={Bird, Alex D and Cuntz, Hermann},
  journal={Cell reports},
  volume={27},
  number={10},
  pages={3081--3096},
  year={2019},
  publisher={Elsevier}
}

@article{ferreira2014neuronal,
  title={Neuronal morphometry directly from bitmap images},
  author={Ferreira, Tiago A and Blackman, Arne V and Oyrer, Julia and Jayabal, Sriram and Chung, Andrew J and Watt, Alanna J and Sj{\"o}str{\"o}m, P Jesper and Van Meyel, Donald J},
  journal={Nature methods},
  volume={11},
  number={10},
  pages={982--984},
  year={2014},
  publisher={Nature Publishing Group US New York}
}

@article{langhammer2010automated,
  title={Automated Sholl analysis of digitized neuronal morphology at multiple scales: whole cell Sholl analysis versus Sholl analysis of arbor subregions},
  author={Langhammer, Christopher G and Previtera, Michelle L and Sweet, Eric S and Sran, Simranjeet S and Chen, Maxine and Firestein, Bonnie L},
  journal={Cytometry Part A},
  volume={77},
  number={12},
  pages={1160--1168},
  year={2010},
  publisher={Wiley Online Library}
}

@book{godsil2001algebraic,
  title={Algebraic graph theory},
  author={Godsil, Christopher David and Royle, Gordon and Godsil, CD},
  volume={207},
  year={2001},
  publisher={Springer New York}
}

@article{lohr2020aldous,
  title={The Aldous chain on cladograms in the diffusion limit},
  author={L{\"o}hr, Wolfgang and Mytnik, Leonid and Winter, Anita},
  year={2020},
  journal={The Annals of Probability},
  volume={48},
  number={5},
  pages={2565-90}
}

@article{evans2006subtree,
 author={Evans, Steven N and Winter, Anita},
 journal = {The Annals of Probability},
 number = {3},
 pages = {918--961},
 publisher = {Institute of Mathematical Statistics},
 title = {Subtree Prune and Regraft: A Reversible Real Tree-Valued Markov Process},
 urldate = {2026-10-03},
 volume = {34},
 year = {2006}
}

@article{bialas1996phase,
  title={Phase transition in fluctuating branched geometry},
  author={Bialas, Piotr and Burda, Zdzislaw},
  journal={Physics Letters B},
  volume={384},
  number={1-4},
  pages={75--80},
  year={1996},
  publisher={Elsevier}
}

@article{ambjorn1997quantum,
  title={Quantum geometry},
  author={Ambjorn, J and Durhuus, B and Jonsson, T},
  journal={Cambridge, Cambridge},
  year={1997}
}

@book{harris1963theory,
  title={The theory of branching processes},
  author={Harris, Theodore Edward and others},
  volume={6},
  year={1963},
  publisher={Springer Berlin}
}

@article{liao2023topology,
  title={Topology recapitulates morphogenesis of neuronal dendrites},
  author={Liao, Maijia and Bird, Alex D and Cuntz, Hermann and Howard, Jonathon},
  journal={Cell reports},
  volume={42},
  number={11},
  year={2023},
  publisher={Elsevier}
}

@article{cavarretta2025mathematical,
  title={A mathematical model for data-driven synthesis of neuron morphologies based on random walks},
  author={Cavarretta, Francesco},
  journal={Frontiers in Applied Mathematics and Statistics},
  volume={11},
  pages={1632271},
  year={2025},
  publisher={Frontiers Media SA}
}

@article{chou2020generation,
  title={Generation of granule cell dendritic morphologies by estimating the spatial heterogeneity of dendritic branching},
  author={Chou, Zane Z and Yu, Gene J and Berger, Theodore W},
  journal={Frontiers in Computational Neuroscience},
  volume={14},
  pages={23},
  year={2020},
  publisher={Frontiers Media SA}
}

@article{samsonovich2005statistical,
  title={Statistical determinants of dendritic morphology in hippocampal pyramidal neurons: a hidden Markov model},
  author={Samsonovich, Alexei V and Ascoli, Giorgio A},
  journal={Hippocampus},
  volume={15},
  number={2},
  pages={166--183},
  year={2005},
  publisher={Wiley Online Library}
}

@article{donohue2008comparative,
  title={A comparative computer simulation of dendritic morphology},
  author={Donohue, Duncan E and Ascoli, Giorgio A},
  journal={PLoS computational biology},
  volume={4},
  number={6},
  pages={e1000089},
  year={2008},
  publisher={Public Library of Science San Francisco, USA}
}

@article{heathcote1967refinement,
  title={A refinement of two theorems in the theory of branching processes},
  author={Heathcote, Christopher R and Seneta, Eugene and Vere-Jones, David},
  journal={Theory of Probability \& Its Applications},
  volume={12},
  number={2},
  pages={297--301},
  year={1967},
  publisher={SIAM}
}

@book{duquesne2002random,
  title={Random trees, L{\'e}vy processes and spatial branching processes},
  author={Duquesne, Thomas and Le Gall, Jean-Fran{\c{c}}ois},
  volume={281},
  year={2002},
  publisher={Soci{\'e}t{\'e} math{\'e}matique de France Paris, France}
}

@book{lyons2005probability,
  title={Probability on trees and networks},
  author={Lyons, Russell and Peres, Yuval},
  volume={42},
  year={2005},
  publisher={Cambridge University Press Cambridge}
}

@article{fleurat2024growing,
  title={Growing conditioned BGW trees with log-concave offspring distributions},
  author={Fleurat, William},
  journal={arXiv preprint arXiv:2411.03065},
  year={2024}
}

@article{janson2006conditioned,
  title={Conditioned Galton-Watson trees do not grow},
  author={Janson, Svante},
  journal={Discrete Mathematics \& Theoretical Computer Science},
  year={2006},
  publisher={Episciences. org}
}

@article{kong2005diversity,
  title={Diversity of ganglion cells in the mouse retina: unsupervised morphological classification and its limits},
  author={Kong, Jee-Hyun and Fish, Daniel R and Rockhill, Rebecca L and Masland, Richard H},
  journal={Journal of Comparative Neurology},
  volume={489},
  number={3},
  pages={293--310},
  year={2005},
  publisher={Wiley Online Library}
}

@article{herring2021genetic,
  title={Genetic knockdown of Klk8 has sex-specific multi-targeted therapeutic effects on Alzheimer’s pathology in mice},
  author={Herring, Arne and Kurapati, Nirup K and Krebs, Sofia and Grammon, Nils and Scholz, Luisa M and Voss, Gerrit and Miah, Muhammad R and Budny, Vanessa and Mairinger, Fabian and Haase, Katharina and others},
  journal={Neuropathology and Applied Neurobiology},
  volume={47},
  number={5},
  pages={611--624},
  year={2021},
  publisher={Wiley Online Library}
}

@article{krieger2007synaptic,
  title={Synaptic connections between layer 5B pyramidal neurons in mouse somatosensory cortex are independent of apical dendrite bundling},
  author={Krieger, Patrik and Kuner, Thomas and Sakmann, Bert},
  journal={The Journal of Neuroscience},
  volume={27},
  number={43},
  pages={11473--11482},
  year={2007},
  publisher={Society for Neuroscience}
}

@article{ascoli2007neuromorpho,
  title={NeuroMorpho. Org: a central resource for neuronal morphologies},
  author={Ascoli, Giorgio A and Donohue, Duncan E and Halavi, Maryam},
  journal={The Journal of Neuroscience},
  volume={27},
  number={35},
  pages={9247--9251},
  year={2007},
  publisher={Society for Neuroscience}
}

@misc{cuntz2011trees,
  title={The TREES toolbox—probing the basis of axonal and dendritic branching},
  author={Cuntz, Hermann and Forstner, Friedrich and Borst, Alexander and H{\"a}usser, Michael},
  year={2011},
  publisher={Springer}
}

@book{levin2026markov,
  title={Markov chains and mixing times},
  author={Levin, David A and Peres, Yuval},
  year={2026},
  publisher={American Mathematical Society}
}
\bibliographystyle{unsrt}

\section*{Acknowledgements}

This work was supported by a Leverhulme Trust Research Project Grant (RPG-2024-360) to LCA and KMP. The authors would like to thank Joshua Looker, Daniel Higgins and Sasha Glendinning for reviewing a draft of the manuscript. 

\vspace{1em}
\noindent CRediT author statement: 

\noindent\textbf{Andrew Nugent:} Conceptualisation, methodology, software, formal analysis, investigation, writing - original draft, writing - review \&  editing, visualisation. 

\textbf{Karen M. Page:} Conceptualisation, writing - review \& editing, supervision, project administration, funding acquisition.

\textbf{Laura C. Andreae:} Conceptualisation, writing - review \& editing, supervision, project administration, funding acquisition.

\vspace{1em}
\noindent Data Availability Statement: All data used is publicly available at \url{https://neuromorpho.org} 

\newpage
\appendix

\section{Summary of notation} \label{Section: Summary of notation}

\begin{tabular}{l l}
    $\mathcal{T}$ & Space of left/right labelled trees. \\
    $T$ & An element of $\mathcal{T}$ (with node set $V$ and edge set $E$). \\
    $T_p$ & The plane tree corresponding to $T\in\mathcal{T}$. \\
    $v_p$ & The parent of a node $v \in V$. \\
    $v_s$ & The sibling of a node $v\in V$. \\
    $v_l$ & The left child of a node $v \in V$. \\
    $v_r$ & The right child of a node $v \in V$. \\
    $k_v$ & The number of child nodes from a node $v \in V$. \\
    $N$ & The total number of nodes in a tree. \\
    $N^{(i)}$ & The number of nodes in a tree with $i$ child nodes. \\
    $A$ & The number of leaf nodes in a tree. Note $A=N^{(0)}$. \\
    $d$ & The tree-depth of a node. \\
    $n_d$ & The number of nodes with tree-depth $d$. \\
    $n_d^{(i)}$ & The number of nodes with exactly $i$ child nodes and tree-depth $d$. \\
    $a_d$ & The number of leaf nodes with tree-depth $d$. Note $a_d=n_d^{(0)}$. \\
    $\circ$ & The tree containing only the root node. \\
    $g$ & The rate of growth events. Replaced by $g_d$ in the depth-dependent case. \\
    $b$ & The rate of branching events. Replaced by $b_d$ in the depth-dependent case.\\
    $r$ & The rate of retraction events. Replaced by $r_d$ in the depth-dependent case.\\
    $q(T,T')$ & The rate of transition from tree $T$ to tree $T'$. \\
    $\preceq$ & A relation between trees. See Definition \ref{Eqn: preceq def}. \\
    $\ell$ & The length of a branch, see Section \ref{Section: branching rate limits}. \\
    $\pi$ & The reversible measure of a stochastic process. \\
    $S$ & The normalisation of a reversible measure (where such a normalisation exists). \\
    $S_k$ & The normalisation of a reversible measure starting from a node at depth $k$. See Section \ref{Section: Depth-varying parameters}. \\
    $\mathbb{P}_{GW}$ & The probability distribution of a Galton-Watson process. \\
    $p_i$ & The probability of a node having exactly $i$ offspring in a Galton-Watson process. \\
    & Replaced by $w_{i,d}$ in the depth-dependent case. \\
    $m$ & The mean number of offspring for a node in a Galton-Watson process. \\
    & Replaced by $m_d$ in the depth-dependent case. \\
    $\xi$ & Parameter slowdown rate, see Section \ref{Section: slow down}. 
\end{tabular}

\newpage
\section{Non-exchangeability} \label{Appendix: non-exchangeability}

In this appendix we give two examples to show that it is not sufficient to track plane trees or node counts in the dynamics. 

\subsection{Plane trees}

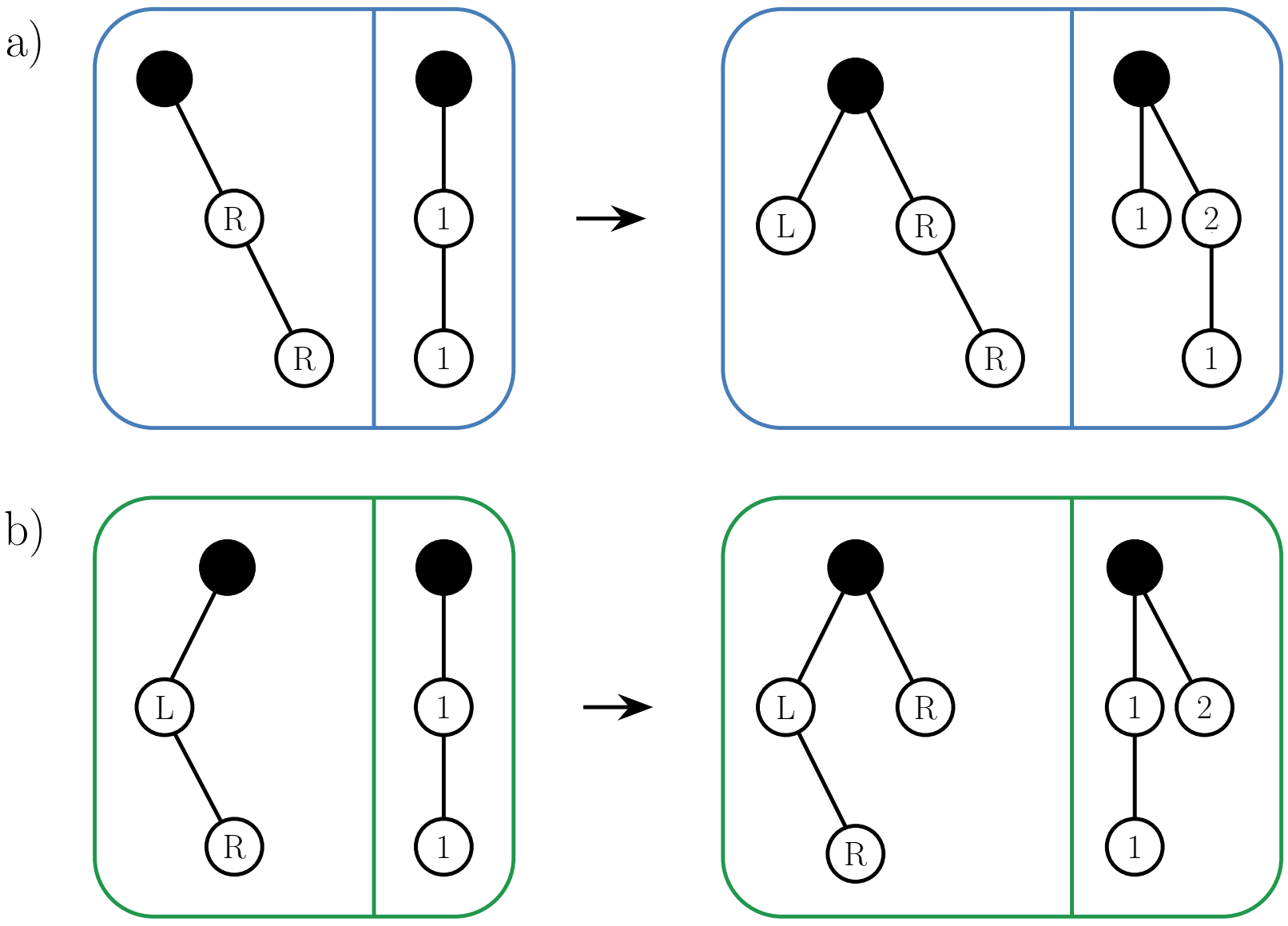
\begin{figure}[!ht]
\centering
\resizebox{0.8\textwidth}{!}{
\begin{circuitikz}
\tikzstyle{every node}=[font=\fontsize{18.2pt}{23.7pt}\selectfont]
\draw [line width=2pt, short] (23.625,15.5) -- (22.375,13);
\draw [ fill={rgb,255:red,255; green,255; blue,255}, fill opacity=1, line width=2pt ] (22.375,13) circle (0.5cm) node[ inner xsep=0.080cm, inner ysep=0.085cm, rounded corners=0.020cm, font=\fontsize{18.2pt}{23.7pt}\selectfont] {L} ;
\draw [line width=2pt, short] (11.25,15.625) -- (12.5,13.125);
\draw [line width=2pt, short] (12.5,13.125) -- (13.75,10.625);
\draw [ fill={rgb,255:red,0; green,0; blue,0}, fill opacity=1] (11.25,15.625) circle (0.5cm);
\draw [ fill={rgb,255:red,255; green,255; blue,255}, fill opacity=1, line width=2pt ] (12.5,13.125) circle (0.5cm) node[ inner xsep=0.080cm, inner ysep=0.085cm, rounded corners=0.020cm, font=\fontsize{18.2pt}{23.7pt}\selectfont] {R} ;
\draw [ fill={rgb,255:red,255; green,255; blue,255}, fill opacity=1, line width=2pt ] (13.75,10.625) circle (0.5cm) node[ inner xsep=0.080cm, inner ysep=0.085cm, rounded corners=0.020cm, font=\fontsize{18.2pt}{23.7pt}\selectfont] {R} ;
\node [font=\fontsize{27.9pt}{36.2pt}\selectfont, inner xsep=0.080cm, inner ysep=0.085cm, rounded corners=0.020cm] at (8.75,16.25) {a)};
\node [font=\fontsize{27.9pt}{36.2pt}\selectfont, inner xsep=0.080cm, inner ysep=0.085cm, rounded corners=0.020cm] at (8.75,7.5) {b)};
\draw [line width=2pt, short] (12.375,6.875) -- (11.125,4.375);
\draw [line width=2pt, short] (11.25,4.25) -- (12.5,1.875);
\draw [ fill={rgb,255:red,0; green,0; blue,0}, fill opacity=1] (12.375,6.875) circle (0.5cm);
\draw [ fill={rgb,255:red,255; green,255; blue,255}, fill opacity=1, line width=2pt ] (12.5,1.875) circle (0.5cm) node[ inner xsep=0.080cm, inner ysep=0.085cm, rounded corners=0.020cm, font=\fontsize{18.2pt}{23.7pt}\selectfont] {R} ;
\draw [line width=2pt, short] (23.625,15.5) -- (24.875,13);
\draw [line width=2pt, short] (24.875,13) -- (26.125,10.625);
\draw [ fill={rgb,255:red,0; green,0; blue,0}, fill opacity=1] (23.625,15.5) circle (0.5cm);
\draw [ fill={rgb,255:red,255; green,255; blue,255}, fill opacity=1, line width=2pt ] (24.875,13) circle (0.5cm) node[ inner xsep=0.080cm, inner ysep=0.085cm, rounded corners=0.020cm, font=\fontsize{18.2pt}{23.7pt}\selectfont] {R} ;
\draw [ fill={rgb,255:red,255; green,255; blue,255}, fill opacity=1, line width=2pt ] (26.125,10.625) circle (0.5cm) node[ inner xsep=0.080cm, inner ysep=0.085cm, rounded corners=0.020cm, font=\fontsize{18.2pt}{23.7pt}\selectfont] {R} ;
\draw [line width=2pt, short] (23.625,6.875) -- (22.375,4.375);
\draw [line width=2pt, short] (23.625,6.875) -- (24.875,4.375);
\draw [ fill={rgb,255:red,0; green,0; blue,0}, fill opacity=1] (23.625,6.875) circle (0.5cm);
\draw [ fill={rgb,255:red,255; green,255; blue,255}, fill opacity=1, line width=2pt ] (24.875,4.375) circle (0.5cm) node[ inner xsep=0.080cm, inner ysep=0.085cm, rounded corners=0.020cm, font=\fontsize{18.2pt}{23.7pt}\selectfont] {R} ;
\draw [line width=2pt, -{Stealth[scale=1.5]}, ] (18.625,13.125) -- (19.875,13.125);
\draw [line width=2pt, -{Stealth[scale=1.5]}, ] (18.75,4.375) -- (20,4.375);
\draw [line width=2pt, short] (22.375,4.375) -- (23.625,1.875);
\draw [ fill={rgb,255:red,255; green,255; blue,255}, fill opacity=1, line width=2pt ] (23.625,1.75) circle (0.5cm) node[ inner xsep=0.080cm, inner ysep=0.085cm, rounded corners=0.020cm, font=\fontsize{18.2pt}{23.7pt}\selectfont] {R} ;
\draw [line width=2pt, short] (16.25,15.625) -- (16.25,13.125);
\draw [line width=2pt, short] (16.25,13.125) -- (16.25,10.625);
\draw [ fill={rgb,255:red,0; green,0; blue,0}, fill opacity=1] (16.25,15.625) circle (0.5cm);
\draw [ fill={rgb,255:red,255; green,255; blue,255}, fill opacity=1, line width=2pt ] (16.25,13.125) circle (0.5cm) node[ inner xsep=0.080cm, inner ysep=0.085cm, rounded corners=0.020cm, font=\fontsize{18.2pt}{23.7pt}\selectfont] {1} ;
\draw [ fill={rgb,255:red,255; green,255; blue,255}, fill opacity=1, line width=2pt ] (16.25,10.625) circle (0.5cm) node[ inner xsep=0.080cm, inner ysep=0.085cm, rounded corners=0.020cm, font=\fontsize{18.2pt}{23.7pt}\selectfont] {1} ;
\draw [line width=2pt, short] (28.75,15.625) -- (28.75,13.125);
\draw [line width=2pt, short] (30,13.125) -- (30,10.625);
\draw [ fill={rgb,255:red,0; green,0; blue,0}, fill opacity=1] (28.75,15.625) circle (0.5cm);
\draw [ fill={rgb,255:red,255; green,255; blue,255}, fill opacity=1, line width=2pt ] (30,10.625) circle (0.5cm) node[ inner xsep=0.080cm, inner ysep=0.085cm, rounded corners=0.020cm, font=\fontsize{18.2pt}{23.7pt}\selectfont] {1} ;
\draw [line width=2pt, short] (28.75,15.5) -- (30,13.125);
\draw [line width=2pt, short] (28.625,6.875) -- (28.625,4.375);
\draw [line width=2pt, short] (28.625,4.375) -- (28.625,1.875);
\draw [ fill={rgb,255:red,0; green,0; blue,0}, fill opacity=1] (28.625,6.875) circle (0.5cm);
\draw [ fill={rgb,255:red,255; green,255; blue,255}, fill opacity=1, line width=2pt ] (28.625,4.375) circle (0.5cm) node[ inner xsep=0.080cm, inner ysep=0.085cm, rounded corners=0.020cm, font=\fontsize{18.2pt}{23.7pt}\selectfont] {1} ;
\draw [ fill={rgb,255:red,255; green,255; blue,255}, fill opacity=1, line width=2pt ] (28.625,1.875) circle (0.5cm) node[ inner xsep=0.080cm, inner ysep=0.085cm, rounded corners=0.020cm, font=\fontsize{18.2pt}{23.7pt}\selectfont] {1} ;
\draw [line width=2pt, short] (28.625,6.75) -- (29.875,4.375);
\draw [line width=2pt, short] (16.25,6.875) -- (16.25,4.375);
\draw [line width=2pt, short] (16.25,4.375) -- (16.25,1.875);
\draw [ fill={rgb,255:red,0; green,0; blue,0}, fill opacity=1] (16.25,6.875) circle (0.5cm);
\draw [ fill={rgb,255:red,255; green,255; blue,255}, fill opacity=1, line width=2pt ] (16.25,4.375) circle (0.5cm) node[ inner xsep=0.080cm, inner ysep=0.085cm, rounded corners=0.020cm, font=\fontsize{18.2pt}{23.7pt}\selectfont] {1} ;
\draw [ fill={rgb,255:red,255; green,255; blue,255}, fill opacity=1, line width=2pt ] (16.25,1.875) circle (0.5cm) node[ inner xsep=0.080cm, inner ysep=0.085cm, rounded corners=0.020cm, font=\fontsize{18.2pt}{23.7pt}\selectfont] {1} ;
\draw [ color={rgb,255:red,71; green,125; blue,184}, draw opacity=1 , line width=2pt , rounded corners = 30.0] (10,16.875) rectangle (17.5,9.375);
\draw [ color={rgb,255:red,71; green,125; blue,184}, draw opacity=1, line width=2pt, short] (15,16.875) -- (15,9.375);
\draw [ color={rgb,255:red,71; green,125; blue,184}, draw opacity=1 , line width=2pt , rounded corners = 30.0] (21.25,16.875) rectangle (31.25,9.375);
\draw [ color={rgb,255:red,71; green,125; blue,184}, draw opacity=1, line width=2pt, short] (27.5,16.875) -- (27.5,9.375);
\draw [ color={rgb,255:red,33; green,151; blue,76}, draw opacity=1 , line width=2pt , rounded corners = 30.0] (10,8.125) rectangle (17.5,0.625);
\draw [ color={rgb,255:red,33; green,151; blue,76}, draw opacity=1, line width=2pt, short] (15,8.125) -- (15,0.625);
\draw [ color={rgb,255:red,33; green,151; blue,76}, draw opacity=1, line width=2pt, short] (27.5,8.125) -- (27.5,0.625);
\draw [ color={rgb,255:red,33; green,151; blue,76}, draw opacity=1 , line width=2pt , rounded corners = 30.0] (21.25,8.125) rectangle (31.25,0.625);
\draw [ fill={rgb,255:red,255; green,255; blue,255}, fill opacity=1, line width=2pt ] (28.75,13.125) circle (0.5cm) node[ inner xsep=0.080cm, inner ysep=0.085cm, rounded corners=0.020cm, font=\fontsize{18.2pt}{23.7pt}\selectfont] {1} ;
\draw [ fill={rgb,255:red,255; green,255; blue,255}, fill opacity=1, line width=2pt ] (30,13.125) circle (0.5cm) node[ inner xsep=0.080cm, inner ysep=0.085cm, rounded corners=0.020cm, font=\fontsize{18.2pt}{23.7pt}\selectfont] {2} ;
\draw [ fill={rgb,255:red,255; green,255; blue,255}, fill opacity=1, line width=2pt ] (11.25,4.375) circle (0.5cm) node[ inner xsep=0.080cm, inner ysep=0.085cm, rounded corners=0.020cm, font=\fontsize{18.2pt}{23.7pt}\selectfont] {L} ;
\draw [ fill={rgb,255:red,255; green,255; blue,255}, fill opacity=1, line width=2pt ] (22.375,4.375) circle (0.5cm) node[ inner xsep=0.080cm, inner ysep=0.085cm, rounded corners=0.020cm, font=\fontsize{18.2pt}{23.7pt}\selectfont] {L} ;
\draw [ fill={rgb,255:red,255; green,255; blue,255}, fill opacity=1, line width=2pt ] (29.875,4.375) circle (0.5cm) node[ inner xsep=0.080cm, inner ysep=0.085cm, rounded corners=0.020cm, font=\fontsize{18.2pt}{23.7pt}\selectfont] {2} ;
\draw [short] (30,12.875) -- (30,12.875);
\draw [short] (29.875,12.625) -- (29.875,12.625);
\draw [short] (36.625,11.75) -- (36.625,11.75);
\draw [short] (30.125,13) -- (30.125,13);
\end{circuitikz}
}
\caption{Demonstration that it is not possible to consider dynamics on the equivalence classes of plane trees since the same event (here branching at the root node) may lead to different outcomes.}
\label{fig:planar trees not lumpable}
\end{figure}

For plane trees this is demonstrated in Figure \ref{fig:planar trees not lumpable}. This diagram shows two scenarios a) and b). Each tree is shown in a box with the tree $T$ on the left, with nodes labelled $L$ or $R$, and the plane tree $T_p$ on the right with nodes labelled $1$ or $2$. Initially the two left/right labelled trees are different but their plane trees are the same. However, after a branching event from the root node, the plane trees are no longer the same. Therefore we cannot consider dynamics on the equivalence classes of plane trees. 
 
\subsection{Node counts}

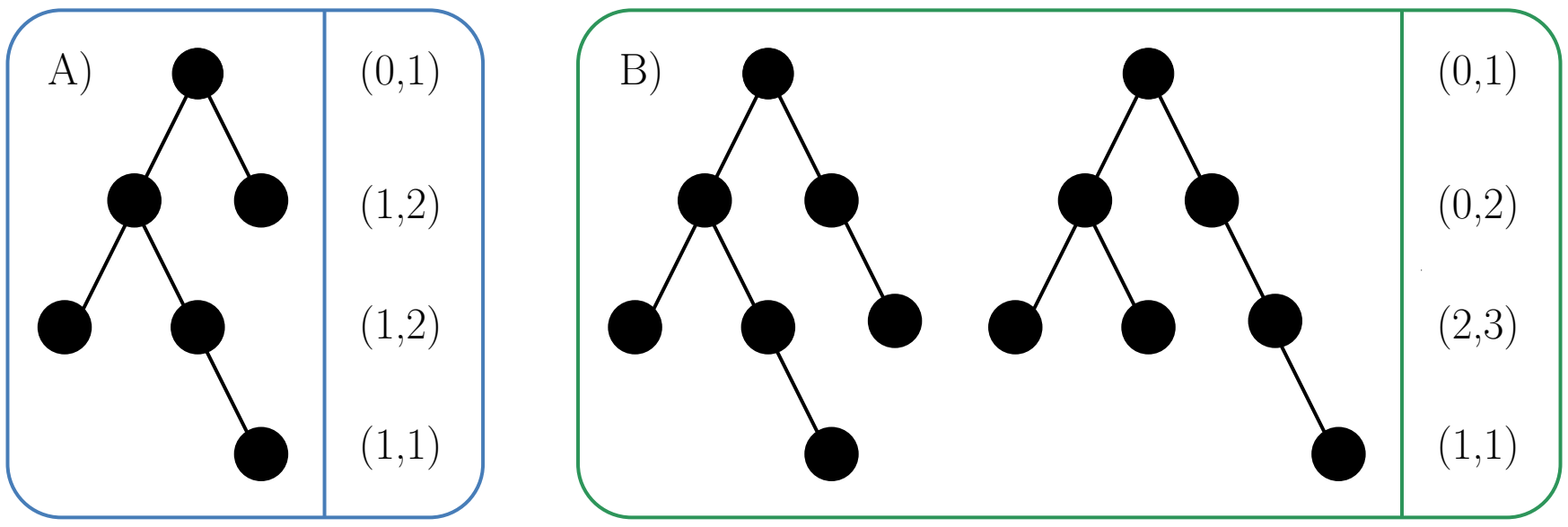
\begin{figure}[!ht]
\centering
\resizebox{.7\textwidth}{!}{
\begin{circuitikz}
\tikzstyle{every node}=[font=\fontsize{27.9pt}{36.2pt}\selectfont]
\draw [line width=2pt, short] (12.5,15.625) -- (13.75,13.125);
\draw [ fill={rgb,255:red,0; green,0; blue,0}, fill opacity=1] (12.5,15.625) circle (0.5cm);
\draw [ fill={rgb,255:red,0; green,0; blue,0}, fill opacity=1, line width=2pt ] (13.75,13.125) circle (0.5cm) node[ inner xsep=0.080cm, inner ysep=0.085cm, rounded corners=0.020cm, font=\fontsize{18.2pt}{23.7pt}\selectfont] {R} ;
\draw [ color={rgb,255:red,71; green,125; blue,184}, draw opacity=1 , line width=2pt , rounded corners = 30.0] (8.75,16.875) rectangle (18.125,6.875);
\draw [ color={rgb,255:red,71; green,125; blue,184}, draw opacity=1, line width=2pt, short] (15,16.875) -- (15,6.875);
\draw [short] (36.625,11.75) -- (36.625,11.75);
\draw [ fill={rgb,255:red,0; green,0; blue,0}, fill opacity=1, line width=2pt ] (11.25,13.125) circle (0.5cm) node[ inner xsep=0.080cm, inner ysep=0.085cm, rounded corners=0.020cm, font=\fontsize{18.2pt}{23.7pt}\selectfont] {R} ;
\draw [ fill={rgb,255:red,0; green,0; blue,0}, fill opacity=1, line width=2pt ] (12.5,10.625) circle (0.5cm) node[ inner xsep=0.080cm, inner ysep=0.085cm, rounded corners=0.020cm, font=\fontsize{18.2pt}{23.7pt}\selectfont] {R} ;
\draw [ fill={rgb,255:red,0; green,0; blue,0}, fill opacity=1, line width=2pt ] (9.875,10.625) circle (0.5cm) node[ inner xsep=0.080cm, inner ysep=0.085cm, rounded corners=0.020cm, font=\fontsize{18.2pt}{23.7pt}\selectfont] {R} ;
\draw [ fill={rgb,255:red,0; green,0; blue,0}, fill opacity=1, line width=2pt ] (13.75,8.125) circle (0.5cm) node[ inner xsep=0.080cm, inner ysep=0.085cm, rounded corners=0.020cm, font=\fontsize{18.2pt}{23.7pt}\selectfont] {R} ;
\draw [line width=2pt, short] (12.5,15.625) -- (11.25,13.125);
\draw [line width=2pt, short] (11.25,13) -- (10,10.5);
\draw [line width=2pt, short] (11.25,13) -- (12.5,10.5);
\draw [line width=2pt, short] (12.5,10.5) -- (13.75,8);
\node [font=\fontsize{27.9pt}{36.2pt}\selectfont, inner xsep=0.080cm, inner ysep=0.085cm, rounded corners=0.020cm] at (16.5,15.625) {(0,1)};
\node [font=\fontsize{27.9pt}{36.2pt}\selectfont, inner xsep=0.080cm, inner ysep=0.085cm, rounded corners=0.020cm] at (16.5,13) {(1,2)};
\node [font=\fontsize{27.9pt}{36.2pt}\selectfont, inner xsep=0.080cm, inner ysep=0.085cm, rounded corners=0.020cm] at (16.5,10.625) {(1,2)};
\node [font=\fontsize{27.9pt}{36.2pt}\selectfont, inner xsep=0.080cm, inner ysep=0.085cm, rounded corners=0.020cm] at (16.5,8.25) {(1,1)};
\draw [line width=2pt, short] (31.25,15.625) -- (32.5,13.125);
\draw [ fill={rgb,255:red,0; green,0; blue,0}, fill opacity=1] (31.25,15.625) circle (0.5cm);
\draw [ fill={rgb,255:red,0; green,0; blue,0}, fill opacity=1, line width=2pt ] (32.5,13.125) circle (0.5cm) node[ inner xsep=0.080cm, inner ysep=0.085cm, rounded corners=0.020cm, font=\fontsize{18.2pt}{23.7pt}\selectfont] {R} ;
\draw [ color={rgb,255:red,45; green,149; blue,90}, draw opacity=1 , line width=2pt , rounded corners = 30.0] (20,16.875) rectangle (39.375,6.875);
\draw [ color={rgb,255:red,45; green,149; blue,90}, draw opacity=1, line width=2pt, short] (36.25,16.875) -- (36.25,6.875);
\draw [ fill={rgb,255:red,0; green,0; blue,0}, fill opacity=1, line width=2pt ] (30,13.125) circle (0.5cm) node[ inner xsep=0.080cm, inner ysep=0.085cm, rounded corners=0.020cm, font=\fontsize{18.2pt}{23.7pt}\selectfont] {R} ;
\draw [ fill={rgb,255:red,0; green,0; blue,0}, fill opacity=1, line width=2pt ] (31.25,10.625) circle (0.5cm) node[ inner xsep=0.080cm, inner ysep=0.085cm, rounded corners=0.020cm, font=\fontsize{18.2pt}{23.7pt}\selectfont] {R} ;
\draw [ fill={rgb,255:red,0; green,0; blue,0}, fill opacity=1, line width=2pt ] (28.625,10.625) circle (0.5cm) node[ inner xsep=0.080cm, inner ysep=0.085cm, rounded corners=0.020cm, font=\fontsize{18.2pt}{23.7pt}\selectfont] {R} ;
\draw [ fill={rgb,255:red,0; green,0; blue,0}, fill opacity=1, line width=2pt ] (35,8.125) circle (0.5cm) node[ inner xsep=0.080cm, inner ysep=0.085cm, rounded corners=0.020cm, font=\fontsize{18.2pt}{23.7pt}\selectfont] {R} ;
\draw [line width=2pt, short] (31.25,15.625) -- (30,13.125);
\draw [line width=2pt, short] (30,13) -- (28.75,10.5);
\draw [line width=2pt, short] (30,13) -- (31.25,10.5);
\draw [line width=2pt, short] (33.75,10.5) -- (35,8);
\node [font=\fontsize{27.9pt}{36.2pt}\selectfont, inner xsep=0.080cm, inner ysep=0.085cm, rounded corners=0.020cm] at (37.75,15.625) {(0,1)};
\node [font=\fontsize{27.9pt}{36.2pt}\selectfont, inner xsep=0.080cm, inner ysep=0.085cm, rounded corners=0.020cm] at (37.75,13) {(0,2)};
\node [font=\fontsize{27.9pt}{36.2pt}\selectfont, inner xsep=0.080cm, inner ysep=0.085cm, rounded corners=0.020cm] at (37.75,10.625) {(2,3)};
\node [font=\fontsize{27.9pt}{36.2pt}\selectfont, inner xsep=0.080cm, inner ysep=0.085cm, rounded corners=0.020cm] at (37.75,8.25) {(1,1)};
\draw [line width=2pt, short] (32.5,13.25) -- (33.75,10.75);
\draw [ fill={rgb,255:red,0; green,0; blue,0}, fill opacity=1, line width=2pt ] (33.75,10.75) circle (0.5cm) node[ inner xsep=0.080cm, inner ysep=0.085cm, rounded corners=0.020cm, font=\fontsize{18.2pt}{23.7pt}\selectfont] {R} ;
\draw [line width=2pt, short] (23.75,15.625) -- (25,13.125);
\draw [ fill={rgb,255:red,0; green,0; blue,0}, fill opacity=1] (23.75,15.625) circle (0.5cm);
\draw [ fill={rgb,255:red,0; green,0; blue,0}, fill opacity=1, line width=2pt ] (25,13.125) circle (0.5cm) node[ inner xsep=0.080cm, inner ysep=0.085cm, rounded corners=0.020cm, font=\fontsize{18.2pt}{23.7pt}\selectfont] {R} ;
\draw [ fill={rgb,255:red,0; green,0; blue,0}, fill opacity=1, line width=2pt ] (22.5,13.125) circle (0.5cm) node[ inner xsep=0.080cm, inner ysep=0.085cm, rounded corners=0.020cm, font=\fontsize{18.2pt}{23.7pt}\selectfont] {R} ;
\draw [ fill={rgb,255:red,0; green,0; blue,0}, fill opacity=1, line width=2pt ] (23.75,10.625) circle (0.5cm) node[ inner xsep=0.080cm, inner ysep=0.085cm, rounded corners=0.020cm, font=\fontsize{18.2pt}{23.7pt}\selectfont] {R} ;
\draw [ fill={rgb,255:red,0; green,0; blue,0}, fill opacity=1, line width=2pt ] (21.125,10.625) circle (0.5cm) node[ inner xsep=0.080cm, inner ysep=0.085cm, rounded corners=0.020cm, font=\fontsize{18.2pt}{23.7pt}\selectfont] {R} ;
\draw [ fill={rgb,255:red,0; green,0; blue,0}, fill opacity=1, line width=2pt ] (25,8.125) circle (0.5cm) node[ inner xsep=0.080cm, inner ysep=0.085cm, rounded corners=0.020cm, font=\fontsize{18.2pt}{23.7pt}\selectfont] {R} ;
\draw [line width=2pt, short] (23.75,15.625) -- (22.5,13.125);
\draw [line width=2pt, short] (22.5,13) -- (21.25,10.5);
\draw [line width=2pt, short] (22.5,13) -- (23.75,10.5);
\draw [line width=2pt, short] (23.75,10.5) -- (25,8);
\draw [line width=2pt, short] (25,13.25) -- (26.25,10.75);
\draw [ fill={rgb,255:red,0; green,0; blue,0}, fill opacity=1, line width=2pt ] (26.25,10.75) circle (0.5cm) node[ inner xsep=0.080cm, inner ysep=0.085cm, rounded corners=0.020cm, font=\fontsize{18.2pt}{23.7pt}\selectfont] {R} ;
\node [font=\fontsize{27.9pt}{36.2pt}\selectfont, inner xsep=0.080cm, inner ysep=0.085cm, rounded corners=0.020cm] at (10,15.625) {A)};
\node [font=\fontsize{27.9pt}{36.2pt}\selectfont, inner xsep=0.080cm, inner ysep=0.085cm, rounded corners=0.020cm] at (21.25,15.625) {B)};
\end{circuitikz}
}
\caption{Example equivalence classes for node counts $\big(a_d,n_d\big)_{d\geq0}$ that show exchangeability is not preserved.}
\label{fig: exchangeability not preserved}
\end{figure}

The definition of $(a_d,n_d)_{d\geq0}$ also defines a set of equivalence classes on $\mathcal{T}$ if they have the same node counts. Denote this equivalence relation by $\sim$ and the equivalence class of $T$ by $[T]_c$ (with $c$ for counts). This mapping is certainly not a bijection, even discounting left/right labels. The two trees in group B) of Figure \ref{fig: exchangeability not preserved} are not isomorphic but are part of the same equivalence class (indeed this is the smallest such example). 

\begin{proposition}
    These equivalence classes of node counts have the following size
    \begin{align} \label{Eqn: Size of equivalence classes}
        |[T]_c| = \prod_{d\geq0} 2^{n_d^{(1)}} \, \begin{pmatrix}
            n_d \\ a_d
        \end{pmatrix}
        \begin{pmatrix}
            n_d - a_d \\ 2(n_d-a_d) - n_{d+1}
        \end{pmatrix} \,.
    \end{align}
\end{proposition}
\begin{proof}
    At each depth $d\geq0$ we need to choose which nodes will have which number of child nodes, there are
    \begin{align*}
        \begin{pmatrix}
            n_d \\ a_d
        \end{pmatrix}
        \begin{pmatrix}
            n_d - a_d \\ n_d^{(1)}
        \end{pmatrix}
    \end{align*}
    options (first choosing $a_d$ active nodes then $n_d^{(1)}$ nodes with one child from the remainder). For nodes with zero or one child nodes there are no further choices to be made. For nodes with one child we must choose if this is the left or right child, hence there is an additional factor of $2^{n_d^{(1)}}$, giving the result. 
\end{proof}

As with the plane trees above the node counts themselves are not Markov. Consider two leaf nodes in layer $d$, one with a sibling and one without. If the node with a sibling retracts then $n_{d-1}^{(2)}$ would decrease by $1$ and $n_{d-1}^{(1)}$ would increase by $1$, whereas if the node without a sibling retracts then instead $n_{d-1}^{(1)}$ decreases by $1$. Therefore retraction events can cause different outcomes. One potential solution to this problem is to choose one of these outcomes for layer $d-1$ randomly. This requires a loss of information about the precise structure of the tree; any assignment of child nodes to parent nodes must be equally likely. We refer to a reassignment of child and parent nodes as a permutation of a tree, denoted $\sigma(T)$. 

\begin{definition}
    Let $\mu$ be a probability distribution over $\mathcal{T}$. We say that $\mu$ is \textit{exchangeable} if $\mu(T)=\mu(\sigma(T))$ for all trees $T$ and all permutations $\sigma$. 
\end{definition}

Unfortunately, exchangeability is not preserved by the dynamics. Consider the two equivalence classes shown in Figure \ref{fig: exchangeability not preserved}. All trees in Class A are isomorphic to the example shown, whereas in Class B there are two possible tree structures. Assume that $\mu(T)$ is exchangeable, then all elements of Class A have the same probability. A growth event on the leaf node at depth $d=1$ takes elements of Class A to Class B. However, only the left tree structure in Class B is reachable from Class A. Therefore, after this transition, the distribution is not exchangeable. As a result, even if we assume the initial distribution is exchangeable, we cannot recover a Markov process on the node counting equivalence classes. 

\section{Reversibility and long-time behaviour}

\subsection{Solving critical retraction rate equation} \label{Appendix: messy equations}

In this section we aim to find a relationship between $b$ and $r$ such that
\begin{align*}
    (1-r)c^*(b,r) + b(1 - 2c^*(b,r)) =0 \,. 
\end{align*}
Using the simplified expression for $c^*$ when $g=1$ this is equivalent to
\begin{align*}
    & (1-r)\frac{-3b + \sqrt{b^2 + 4b + 4b r}}{2-4b + 2r} + b\left(1 - 2\frac{-3b + \sqrt{b^2 + 4b + 4b r}}{2-4b + 2r} \right) = 0 \\
    \iff & (1-r)(-3b + \sqrt{b^2 + 4b + 4b r}) + b\left((2-4b + 2r) - 2(-3b + \sqrt{b^2 + 4b + 4b r})\right) = 0 \\
    \iff & -3b + 3br + (1-r)\sqrt{b^2 + 4b + 4b r} + 2b-4b^2 + 2br + 6b^2 - 2b\sqrt{b^2 + 4b + 4b r} = 0 \\
    \iff & -b(1 - 5r - 2b) + (1-r-2b)\sqrt{b^2 + 4b + 4b r} = 0 \\
    \iff & \sqrt{b^2 + 4b + 4b r} = \frac{b(1 - 5r - 2b)}{(1-r-2b)} \,.
\end{align*}
To simplify the multiplication let $u=1-2b$. Then
\begin{align*}
    \iff & b^2 + 4b + 4b r = \frac{b^2(u - 5r)^2}{(u-r)^2} \\
    \iff & b + 4 + 4r = \frac{b(u - 5r)^2}{(u-r)^2} \\
    \iff & ((1-u)/2 + 4 + 4r)(u-r)^2 = \frac{1}{2}(1-u)(u - 5r)^2 \\
    \iff & (-u + 9 + 8r)(u-r)^2 = (1-u)(u - 5r)^2 \\
    \iff & (-u + 9 + 8r)(u^2 -2ru + r^2) = (1-u)(u^2 - 10ur + 25r^2) \\
    \iff & -u^3 + (9+10r) u^2 - (18r + 17r^2) u + 9r^2 + 8r^3 
    = -u^3 + (1 + 10r)u^2 - (10r + 25r^2)u + 25r^2 \\
    \iff & 8u^2 - (8r - 8r^2) u - 16r^2 + 8r^3 = 0 \\
    \iff & u^2 - (r - r^2) u - (2r^2-r^3) = 0 \\
    \iff & (u+r)(u - (2r-r^2)) = 0 \,.
\end{align*}
This first root gives $1-r-2b=0$ which is the denominator of the quadratic, so this root is discarded. The second root gives $1-2b=2r-r^2 \iff b = (r-1)^2/2$. 

\subsection{Reversibility} \label{Appendix: reversibility proof}

\textbf{Proof of Proposition \ref{Prop: reversible}}

\begin{proof}
    A distribution $\pi(i)$ is reversible if for all $i,j$, 
    \begin{align} \label{Eqn: Reversibility}
        \pi(i) \, q(i,j) = \pi(j) \, q(j,i) \,,
    \end{align}
    where $q(i,j)$ is the transition rate from state $i$ to state $j$. 
    
    Let $T$ be a tree with at least one active node other than the root node. Denote by $T^-$ the result of removing one of these active nodes. Then
    \begin{align*}
        q(T,T^-) &= r \,,\\
        q(T^-,T) &= \begin{cases}
            g/2 & \text{ if the sibling node is not present} \\
            b & \text{ if the sibling node is present}
        \end{cases} \,.
    \end{align*}
    Hence if the sibling node is not present we require
    \begin{align*}
        \pi(T) r = \frac{g}{2} \pi(T^-) \iff \pi(T) = \frac{g}{2r} \pi(T^-) \,,
    \end{align*}
    and if the sibling node is present we require
    \begin{align*}
        \pi(T) r = b \pi(T^-) \iff \pi(T) = \frac{b}{r} \pi(T^-) \,.
    \end{align*}
    We may repeat this reduction, removing each active node at the maximum depth until eventually we arrive at the root node  (whose state is denoted by $\circ$). This gives 
    \begin{align*}
        \pi(T) = \bigg(\frac{g}{2r}\bigg)^{N^{(1)}+N^{(2)}} \bigg(\frac{b}{r}\bigg)^{N^{(2)}} \pi(\circ) \,,
    \end{align*}
    where $N^{(1)}$ and $N^{(2)}$ are the total number of nodes with one and two child nodes respectively in $T$. The power $N^{(1)}+N^{(2)}$ appears since after we remove one child from an $N^{(2)}$ node it becomes an $N^{(1)}$ node. The factor $\pi(\circ)$ is simply a rescaling so is not relevant for establishing reversibility. This gives our candidate expression \eqref{Eqn: reversible}. 
    
    We next verify that using this expression, \eqref{Eqn: Reversibility} holds for all pairs of states. Let $T$ and $T'$ be two trees. If they differ by more than one node then $q(T,T')=q(T',T)=0$ and \eqref{Eqn: Reversibility} is satisfied. Assume therefore that they differ by one node and, without loss of generality, that $T\subset T'$. Hence $T'$ is reached from $T$ by either a growth or branching event and $T$ is reached from $T'$ by a retraction event. 
    
    \textbf{Case 1:} $T'$ is reached from $T$ by a growth event. 
    
    In this case $N^{(2)'} = N^{(2)}$ and $N^{(1)'}=N^{(1)}+1$. Transitions occur at rates $q(T,T')=g/2$ and $q(T',T)=r$. Hence we have 
    \begin{align*}
        \pi(T') \, q(T',T) 
        &= r \,\bigg(\frac{g}{2r}\bigg)^{N^{(1)'}+N^{(2)'}} \bigg(\frac{b}{r}\bigg)^{N^{(2)'}}  \\
        &= r \,\bigg(\frac{g}{2r}\bigg)^{N^{(1)}+1+N^{(2)}} \bigg(\frac{b}{r}\bigg)^{N^{(2)}}  \\
        & = \frac{g}{2} \,\bigg(\frac{g}{2r}\bigg)^{N^{(1)}+N^{(2)}} \bigg(\frac{b}{r}\bigg)^{N^{(2)}}  \\
        &= \pi(T) \,q(T,T') \,.
    \end{align*}
    
    \textbf{Case 2:} $T'$ is reached from $T$ by a branching event. 
    
    In this case $N^{(2)'} = N^{(2)}+1$ and $N^{(1)'}=N^{(1)}-1$. Transitions occur at rates $q(T,T')=b$ and $q(T',T)=r$. Hence
    \begin{align*}
        \pi(T') \, q(T',T) 
        &= r \,\bigg(\frac{g}{2r}\bigg)^{N^{(1)'}+N^{(2)'}} \bigg(\frac{b}{r}\bigg)^{N^{(2)'}}  \\
        &= r \,\bigg(\frac{g}{2r}\bigg)^{N^{(1)}+N^{(2)}} \bigg(\frac{b}{r}\bigg)^{N^{(2)}+1}  \\
        & = b \,\bigg(\frac{g}{2r}\bigg)^{N^{(1)}+N^{(2)}} \bigg(\frac{b}{r}\bigg)^{N^{(2)}}  \\
        &= \pi(T) \,q(T,T') \,.
    \end{align*}
    
    This verifies that \eqref{Eqn: reversible} satisfies the conditions for reversibility. 
\end{proof}

\subsection{Stationary distribution} \label{Appendix: stationary dist}

\textbf{Proof of Theorem \ref{Thm: Stationary dist}.}

\begin{proof}
    Both conditions ensure that $r>0$ so we may apply the results of Proposition \ref{Prop: reversible}. If the reversible measure $\pi$ can be normalised to give a distribution then this is the unique stationary distribution (since the process is irreducible). 
    
    As $\pi(T)$ depends only on $N^{(1)}$ and $N^{(2)}$, it is sufficient to enumerate over $N^{(1)},N^{(2)}\geq0$ and multiply by the number of different trees with given values of $N^{(1)},N^{(2)}$. Using \cite{guo2017recursive,etherington1940some} we have that this number of combinations is 
    \begin{align*}
        \mathcal{N}(N^{(1)},N^{(2)}) = 2^{N^{(1)}}\frac{(N-1)!}{N^{(0)}! N^{(1)}! N^{(2)}!} \,,
    \end{align*}
    where using consistency we have that $N-1=N^{(1)}+2N^{(2)}$ and $N^{(0)} = N^{(2)} + 1$. Note the $2^{N^{(1)}}$ term appears as this is the only case in which we have a choice about which child (left or right) is present. Rewriting this in terms of $N^{(1)},N^{(2)}$ gives
    \begin{align*}
        \mathcal{N}(N^{(1)},N^{(2)}) = \frac{2^{N^{(1)}}(N^{(1)}+2N^{(2)})!}{N^{(1)}! (N^{(2)})! (N^{(2)}+1)!} \,. 
    \end{align*}
    Note that 
    \begin{align*}
        \begin{pmatrix}
            N^{(1)} + 2N^{(2)} \\ N^{(1)}
        \end{pmatrix}
        = \frac{(N^{(1)} + 2N^{(2)})!}{N^{(1)}! (2N^{(2)})!} \iff 
        \frac{(N^{(1)} + 2N^{(2)})!}{N^{(1)}!} = (2N^{(2)})! \begin{pmatrix}
            N^{(1)} + 2N^{(2)} \\ N^{(1)}
        \end{pmatrix}\,.
    \end{align*}
    We therefore study the sum
    \begin{align*}
        S &= \sum_{N^{(1)}\geq0} \sum_{N^{(2)}\geq0} \frac{2^{N^{(1)}}(N^{(1)}+2N^{(2)})!}{N^{(1)}! (N^{(2)})! (N^{(2)}+1)!}\bigg(\frac{g}{2r}\bigg)^{N^{(1)}+N^{(2)}} \bigg(\frac{b}{r}\bigg)^{N^{(2)}} \,, \\
        &= \sum_{N^{(1)}\geq0} \sum_{N^{(2)}\geq0} \frac{(2N^{(2)})!}{(N^{(2)})! (N^{(2)}+1)!} \begin{pmatrix}
            N^{(1)} + 2N^{(2)} \\ N^{(1)}
        \end{pmatrix}2^{N^{(1)}}\bigg(\frac{g}{2r}\bigg)^{N^{(1)}+N^{(2)}} \bigg(\frac{b}{r}\bigg)^{N^{(2)}} \,,\\
        &= \sum_{N^{(2)}\geq0} \frac{(2N^{(2)})!}{(N^{(2)})! (N^{(2)}+1)!} \bigg[\bigg(\frac{g}{2r}\bigg) \bigg(\frac{b}{r}\bigg) \bigg]^{N^{(2)}}\sum_{N^{(1)}\geq0}
        \begin{pmatrix}
            N^{(1)} + 2N^{(2)} \\ N^{(1)}
        \end{pmatrix} \bigg(\frac{g}{r}\bigg)^{N^{(1)}} \,.
    \end{align*}
    
    The interior sum over $N^{(1)}$ is 
    \begin{align*}
        \sum_{N^{(1)}\geq0}
        \begin{pmatrix}
            N^{(1)} + 2N^{(2)} \\ N^{(1)}
        \end{pmatrix} 
        \bigg(\frac{g}{r}\bigg)^{N^{(1)}}
        &= \sum_{N^{(1)}\geq0}
        \begin{pmatrix}
            N^{(1)} + 2N^{(2)} \\ N^{(1)}
        \end{pmatrix} 
        (2x)^{N^{(1)}}
        = \frac{1}{(1-2x)^{2N^{(2)}+1}} \,,
    \end{align*}
    with this power series convergence valid for $|2x|<1$. Therefore we must have that $r > g$ if $b=0$. Hence
    \begin{align*}
        S &= \left(\frac{1}{1-2x}\right) \sum_{N^{(2)}\geq0} \frac{(2N^{(2)})!}{(N^{(2)})! (N^{(2)}+1)!} \left(\frac{y}{(1-2x)^2}\right)^{N^{(2)}} \,.
    \end{align*}
    
    Looking at the factorials, 
    \begin{align*}
        \frac{(2N^{(2)})!}{(N^{(2)})! (N^{(2)}+1)!} = \frac{1}{N^{(2)}+1} \frac{(2N^{(2)})!}{(N^{(2)})! (N^{(2)})!} = \frac{1}{N^{(2)}+1} \begin{pmatrix}
            2N^{(2)} \\ N^{(2)}
        \end{pmatrix} = C_{N^{(2)}} \,,
    \end{align*}
    where $C_n$ are the Catalan numbers. Denoting the generating function by 
    \begin{align*}
        C(z) = \sum_{n\geq0} C_n z^n = \frac{1 - \sqrt{1-4z}}{2z} \,,
    \end{align*}
    we have that 
    \begin{align*} 
        S &= \left(\frac{1}{1-2x}\right) C\left( \frac{y}{(1-2x)^2}\right) \,.
    \end{align*}
    Also, using the generating function of the Catalan numbers, $S$ satisfies 
    \begin{align*} 
        S = 1 + 2xS + yS^2 \,.
    \end{align*}
    This gives a solution for $S$ when
    \begin{align*} 
        & (1-2x)^2 - 4y \geq 0 \\
        &\iff \left(\frac{r-g}{r}\right)^2 - 4\bigg(\frac{gb}{2r^2}\bigg) \geq 0 \nonumber \\
        & \iff r \geq g + \sqrt{2bg} \,. \nonumber
    \end{align*}
    In this case $S$ is given by 
    \begin{align*}
        S 
        &= \frac{(1-2x) - \sqrt{(1-2x)^2 - 4y}}{2y} = \frac{2r}{(r-g) + \sqrt{(r-g)^2 - 2gb}} \,.
    \end{align*}
    In the case that $r\geq r^* := g + \sqrt{2bg}$, $S<\infty$ and we have the stationary distribution
    \begin{align*} 
        \pi(T) = \frac{1}{S} \bigg(\frac{g}{2r}\bigg)^{N^{(1)}+N^{(2)}} \bigg(\frac{b}{r}\bigg)^{N^{(2)}} \,.
    \end{align*}
    When $r<r^*$ this invariant measure cannot be normalised. If a stationary distribution existed in this case then, since the process is irreducible, it would be positive recurrent. Hence invariant measures are unique up to scaling and so the stationary distribution must be proportional to $\pi$ calculated above, leading to a contradiction. Hence there is no stationary distribution when $r<r^*$.
\end{proof}

\subsection{Transience} \label{Appendix: Transience}

\textbf{Proof of Theorem \ref{Thm: Transience}.}

\begin{proof}
    When $b=0$, $r<g + \sqrt{2bg}$ becomes simply $r<g$ and the result is established, so we assume $b>0$. 

    From Proposition \ref{Prop: reversible} we have that the process is reversible with respect to $\pi(T)$ defined by \eqref{Eqn: reversible}. We therefore follow techniques from \cite[Chapter 2]{lyons2005probability} for reversible processes, using the analogy with electrical networks. Let $G$ be an infinite, weighted network whose nodes $V(G)$ are the states $T \in \mathcal{T}$. Edges $E(G)$ are determined by the possible transitions of the process, with the evolution of $T_t$ mirroring a random walk on $G$. For two states $T,T'$ the weight of the edge from $T$ to $T'$ is referred to as the conductance and denoted $c(T,T')$. If it is not possible to transition from $T$ to $T'$ then $c(T,T')=0$. Otherwise, either $T$ is a subtree of $T'$ or vice-versa, with transitions corresponding to a retraction event or growth/branching event. Denote by $T^+$ the `larger' of the two trees (more precisely $T^+\in\{T,T'\}$ with $T,T'\subset T^+$). Then $c(T,T')$ is defined as 
    \begin{align*}
        c(T,T') := q(T,T') \, \pi(T) = q(T',T) \,\pi(T') = r \, \pi(T^+) \,.
    \end{align*}
    By \cite[Theorem 2.11]{lyons2005probability} we can show that the process is transient by constructing a unit flow of finite energy from the root node $\circ$ to infinity. This means constructing an antisymmetric function $\theta:E(G)\to\mathbb{R}$ such that the following hold: 
    \begin{enumerate}[label=\alph*)]
        \item $\theta$ is a flow: for all $T \in \mathcal{T}$, $\sum_{(T,T') \in E(G)} |\theta(T,T')| < \infty$. 
        \item $\theta$ is a unit flow from $\circ$ to $\infty$: for all $T\neq\circ$, $\sum_{(T,T') \in E(G)} \theta(T,T') = 0$ and $\sum_{(\circ,T') \in E(G)} \theta(\circ,T') = 1$. 
        \item $\theta$ has finite energy: $\mathcal{E}(\theta):= \sum_{(T,T') \in E^{1/2}(G)} \theta(T,T')^2 c(T,T')^{-1} < \infty$. 
    \end{enumerate}
    In the final condition $E^{1/2}(G)$ denotes the edge set of $G$ with only one copy of each edge included, that is either $(T,T')$ or $(T',T)$ but not both. 
    
    To construct $\theta$ we make use the random-path method \cite[Chapter 2.5]{lyons2005probability}. Let $(e_n)_{n\geq0}$ be a path in $G$ from $\circ$ to $\infty$, meaning that $e_0$ starts in $\circ$ and no vertex is visited infinitely many times. We will give some rule for randomly constructing such paths and let $\mathcal{P}$ be the resulting probability distribution over paths. Define
    \begin{align} \label{Eqn: theta definition}
        \theta(T,T') = \sum_{n\geq0} \left( \mathcal{P}[e_n=(T,T')] - \mathcal{P}[e_n=(T',T)] \right) \,,
    \end{align}
    provided that
    \begin{align} \label{Eqn: theta summability condition}
        \sum_{n\geq0} \left( \mathcal{P}[e_n=(T,T')] + \mathcal{P}[e_n=(T',T)] \right) < \infty \,. 
    \end{align}
    More specifically, we construct a path from $\circ$ to $\infty$ by sequentially growing the tree using allowed growth and branching steps. At each step in the path a node will be added, meaning that after $n$ steps in the path we have a tree with $n+1$ nodes. This means that \eqref{Eqn: theta definition} and \eqref{Eqn: theta summability condition} are both immediately satisfied by defining $\theta(T,T')$ as the probability the path passes through the edge $(T,T')$. This setup closely mirrors the usage of the random path method in \cite[Chapter 2.5]{lyons2005probability} to prove transience of the random walk on the nearest-neighbour graph of $\mathbb{Z}^3$. 
    
    The crucial step lies in defining a random growth rule, and so a distribution $\mathcal{P}$, such that $\theta$ has finite energy. Note that the growth rule used to construct $\mathcal{P}$ can only use growth/branching events that are allowed in the original process (i.e. adding leaf nodes to parent nodes with at most one current offspring) but does not necessarily need to use the transition probabilities of the original process. A major difficulty is that there are many possible paths through $G$ that lead to the same tree, with the number of paths depending of the precise structure of the tree. Even a simple growth rule, such as choosing the position of the new leaf node randomly amongst the possible parent nodes, gives a combinatorially complex distribution for $\mathcal{P}$ that involves counting all possible paths, which must then be summed over all possible edges. Rather than choosing the growth rule and trying to determine $\mathcal{P}$ we instead pick a target $\mathcal{P}$ and ask if there exists a growth rule giving this distribution.
    
    Splitting the sum over edges by $n$ and by start/end nodes we can rewrite the energy. Note that as the path is always growing we will have $T^+=T'$.
    \begin{align}
        \mathcal{E}(\theta)
        &= \sum_{n\geq1} \sum_{\{T' \, : \, N_{T'}=n+1\}} \sum_{\{T\,:\,(T,T')\in E(G)\}} \frac{\theta(T,T')^2}{c(T,T')} \nonumber\\
        &= \sum_{n\geq1} \sum_{\{T' \, : \, N_{T'}=n+1\}} \frac{1}{r \pi(T')}\sum_{\{T\,:\,(T,T')\in E(G)\}} \theta(T,T')^2 \nonumber\\
        &\leq \sum_{n\geq1} \sum_{\{T' \, : \, N_{T'}=n+1\}} \frac{1}{r \pi(T')} \left(\sum_{\{T\,:\,(T,T')\in E(G)\}} \theta(T,T')\right)^2 \nonumber\\
        &= \frac{1}{r}\sum_{n\geq1} \sum_{\{T' \, : \, N_{T'}=n+1\}} \frac{\mathcal{P}_{n+1}(T')^2}{\pi(T')} \,, \label{Eqn: Energy upper bound}
    \end{align} 
    where $\mathcal{P}_{n+1}$ is the probability distribution over the trees with $n+1$ nodes. This transforms the problem from calculating the probability of edges $\theta(T,T')$ being visited in the path to the probability of states $T'$ be visited. From \eqref{Eqn: Energy upper bound} we can also see that a good target distribution is $\mathcal{P}_{n+1}(T') \propto \pi(T')$. This may also be a feasible target distribution due to the similarity between $\pi$ and the distribution of a GW process.
    If $\mathcal{P}_{n+1}(T') \propto \pi(T')$ then for a normalisation $Z_{n+1}$ we would have 
    \begin{align*}
        \mathcal{P}_{n+1}(T') = \frac{\pi(T')}{Z_{n+1}} \,,
    \end{align*}
    and the energy becomes
    \begin{align}
        \mathcal{E}(\theta)
        &\leq \frac{1}{r}\sum_{n\geq1} \sum_{\{T' \, : \, N_{T'}=n+1\}} \frac{\mathcal{P}_{n+1}(T')^2}{\pi(T')} \nonumber\\
        &= \sum_{n\geq1} \sum_{\{T' \, : \, N_{T'}=n+1\}} \frac{1}{r \pi(T')} \frac{\pi(T')^2}{Z_{n+1}^2}\nonumber\\
        &= \frac{1}{r} \sum_{n\geq1} \frac{1}{Z_{n+1}^2} \sum_{\{T' \, : \, N_{T'}=n+1\}} \pi(T')\nonumber\\
        &= \frac{1}{r} \sum_{n\geq1} \frac{1}{Z_{n+1}} \,. \label{Eqn: Energy bound using Zn's}
    \end{align} 
    To summarise: we aim to find a growth rule such that the distribution over paths satisfies $\mathcal{P}_{n+1}(T') \propto \pi(T')$, as this yields the estimate \eqref{Eqn: Energy bound using Zn's} for the corresponding flow. To do this we will use the connection between $\pi(T)$ and a GW process. 
    
    Recall that
    \begin{align*}
        \pi(T) = \left(\frac{g}{2r}\right)^{N^{(1)}} \left(\frac{gb}{2r^2}\right)^{N^{(2)}} \,.
    \end{align*}
    Consider a left/right-labelled GW process with offspring distribution 
    \begin{align*}
        p_0 = \alpha\,, p_L = \alpha \beta\left(\frac{g}{2r}\right) \,, p_R = \alpha \beta\left(\frac{g}{2r}\right) \,, p_2 = \alpha \beta^2 \left(\frac{gb}{2r^2}\right) \,.
    \end{align*}
    Here $\beta$ is a free parameter that will be chosen later and $\alpha$ will be chosen to normalise the offspring distribution. Denote by $\mathbb{P}_{GW}$ the resulting probability distribution on trees. Assuming $\beta>0$ there is a non-zero probability of observing a tree of any size. Therefore for some normalisation $Z_n^{GW}>0$, 
    \begin{align*}
        \mathbb{P}_{GW}(T \, | \, N_T = n) &= \frac{1}{Z_n^{GW}} p_0^{N^{(0)}} \,p_L^{N^{(1)}_L}\,p_R^{N^{(1)}_R}\,p_2^{N^{(2)}} \\
        &= \frac{1}{Z_n^{GW}}\alpha^{N^{(0)}} \,\left( \alpha \beta\left(\frac{g}{2r}\right) \right)^{N^{(1)}_L}\,\left( \alpha \beta\left(\frac{g}{2r}\right) \right)^{N^{(1)}_R}\,\left( \alpha \beta^2 \left(\frac{gb}{2r^2}\right) \right)^{N^{(2)}} \\
        &= \frac{1}{Z_n^{GW}}\alpha^{N^{(0)}} \,\left( \alpha \beta \right)^{N^{(1)}}\,\left( \alpha \beta^2 \right)^{N^{(2)}}\left(\frac{g}{2r}\right)^{N^{(1)}}\,\left(\frac{gb}{2r^2}\right)^{N^{(2)}} \\
        &= \frac{1}{Z_n^{GW}}\alpha^{N^{(0)}} \,\left( \alpha \beta \right)^{N^{(1)}}\,\left( \alpha \beta^2 \right)^{N^{(2)}} \pi(T) \\
        &= \frac{1}{Z_n^{GW}}\alpha^{N^{(0)}+N^{(1)}+N^{(2)}} \, \beta ^{N^{(1)}+2N^{(2)}}\,\pi(T) \\
        &= \frac{1}{Z_n^{GW}}\alpha^{n} \beta^{n-1} \, \pi(T) \,.
    \end{align*}
    Using Theorem 1 and Section 5 of \cite{fleurat2024growing} there exists a growth rule such that $\mathcal{P}_n(T) = \mathbb{P}_{GW}(T \, | \, N_T = n)$ (referred to as `growing' the random tree) if $(p_L+p_R)^2 \geq p_0 p_2$. This corresponds to a log-concavity condition on the offspring distribution (without left/right labels). In terms of model parameters this condition is
    \begin{align*}
        (p_L+p_R)^2 \geq p_0 p_2 \iff \alpha^2 \beta^2 \left(\frac{g}{r}\right)^2 \geq \alpha^2 \beta^2 \left(\frac{gb}{2r^2}\right) \iff \frac{g^2}{r^2} \geq \frac{gb}{2r^2} \iff g \geq \frac{b}{2} \,,
    \end{align*}
    which is precisely our assumption in the theorem statement. Under this assumption there exists a growth rule such that
    \begin{align*}
        \mathcal{P}_n(T) = \frac{1}{Z_n^{GW}}\alpha^{n} \beta^{n-1} \, \pi(T) \,,
    \end{align*}
    and so \eqref{Eqn: Energy bound using Zn's} becomes
    \begin{align*}
        \mathcal{E}(\theta) 
        \leq \frac{1}{r} \sum_{n\geq1} \frac{\alpha^{n+1} \beta^{n}}{Z_{n+1}^{GW}} \,.
    \end{align*}
    Note that we have still not specified $\alpha$ and $\beta$. The normalisation $Z_n^{GW}$ is equal to the probability $\mathbb{P}_{GW}(N_T=n)$, the scaling of which is simplest when the GW process is critical with $\mathbb{P}_{GW}(N_T=n) \sim N^{-3/2}$. This would give $\alpha^{n} \beta^{n-1} / Z_n^{GW} \sim \alpha^{n} \beta^{n-1} n^{3/2} $ and so finite energy if $\alpha \beta < 1$. 

    The mean number of offspring is 
    \begin{align*}
        m = p_L + p_R + 2p_2 = \alpha \beta\left(\frac{g}{r}\right) + 2\alpha \beta^2 \left(\frac{gb}{2r^2}\right) \,.
    \end{align*}
    To normalise the distribution we require
    \begin{align} \label{Eqn: alpha}
        \alpha = \left( 1 + \beta \left(\frac{g}{r}\right) + \beta^2 \left(\frac{gb}{2r^2}\right)\right)^{-1} = \frac{2r^2}{2r^2 + 2\beta gr + \beta^2 gb} \,,
    \end{align}
    so the process is critical when
    \begin{align*}
        1 = \frac{\beta\left(\frac{g}{r}\right) + 2 \beta^2 \left(\frac{gb}{2r^2}\right)}{1 + \beta \left(\frac{g}{r}\right) + \beta^2 \left(\frac{gb}{2r^2}\right)} = \frac{2\beta gr + 2 \beta^2 gb}{2r^2 + 2\beta gr + \beta^2 gb} \iff 2r^2=\beta^2 gb \,.
    \end{align*}
    Substituting this into \eqref{Eqn: alpha} gives
    \begin{align*}
        \alpha = \frac{2r^2}{4r^2 + 2\beta gr} = \frac{r}{2r + \beta g} \,,
    \end{align*}
    and so
    \begin{align*}
        \alpha \beta = \frac{\beta r}{2r + \beta g} = \frac{r}{g + 2r/\beta} = \frac{r}{g + \sqrt{2bg}} \,.
    \end{align*}
    Therefore we have finite energy as hence transience precisely if $r < g + \sqrt{2bg}$. 
\end{proof}

\begin{remark}
    The condition $2g\geq b$, which arises from the log-concavity condition in \cite{fleurat2024growing}, is necessary for the current strategy of the proof. It is shown in \cite{janson2006conditioned} that it is not possible in general to `grow' GW trees node-by-node. Indeed their counterexample is a binary tree and applies in exactly the case $2g<b$. It may be possible to find an alternative growth rule that does not connect $\mathcal{P}_n$ with a GW process, although this would require a different estimate on the probabilities $\theta(T,T')$ and a different energy inequality to \eqref{Eqn: Energy upper bound}. Finally, note that the condition does not depend on $\alpha$ and $\beta$ so taking a different choice of these parameters cannot overcome this constraint. 
\end{remark}

\subsection{Depth-dependent parameters} \label{Appendix: reversibility depth dep}

\textbf{Proof of Proposition \ref{Prop: reversibility depth dep}.}

\begin{proof}
    To verify this we again consider the following cases for two trees $T$ and $\Tilde{T}$. Without loss of generality assume $T\subset \Tilde{T}$. 
    
    \textbf{Case 0:} If $T$ and $\Tilde{T}$ differ by more than one node then $q(T,\Tilde{T})=q(\Tilde{T},T)=0$ and the reversibility equations are satisfied. 
    
    \textbf{Case 1:} $\Tilde{T}$ is reached from $T$ by a growth event at depth $d$. 
    
    In this case $\Tilde{n}_i^{(1)} = n_i^{(1)}$ for all $i\neq d$, while $\Tilde{n}_d^{(1)} = n_d^{(1)}+1$. The number of nodes with two child nodes is unchanged at all depths. Transitions occur at rates $q(T,\Tilde{T})=g_d/2$ and $q(\Tilde{T},T)=r_{d+1}$. Hence we have 
    \begin{align*}
        \pi(\Tilde{T}) \, q(\Tilde{T},T) 
        &= r_{d+1} \,\pi(\circ)\prod_{i=0}^\infty \bigg(\frac{g_i}{2r_{i+1}}\bigg)^{\Tilde{n}_i^{(1)}+\Tilde{n}_i^{(2)}} \bigg(\frac{b_i}{r_{i+1}}\bigg)^{\Tilde{n}_i^{(2)}} \\
        &= r_{d+1} \, \bigg(\frac{g_d}{2r_{d+1}}\bigg)^{\Tilde{n}_d^{(1)}+\Tilde{n}_d^{(2)}} \bigg(\frac{b_d}{r_{d+1}}\bigg)^{\Tilde{n}_d^{(2)}} \, \times \pi(\circ)\prod_{ i\neq d} \bigg(\frac{g_i}{2r_{i+1}}\bigg)^{\Tilde{n}_i^{(1)}+\Tilde{n}_i^{(2)}} \bigg(\frac{b_i}{r_{i+1}}\bigg)^{\Tilde{n}_i^{(2)}} \\
        &= r_{d+1} \, \bigg(\frac{g_d}{2r_{d+1}}\bigg)^{n_d^{(1)}+1+n_d^{(2)}} \bigg(\frac{b_d}{r_{d+1}}\bigg)^{n_d^{(2)}} \, \times \pi(\circ)\prod_{ i\neq d} \bigg(\frac{g_i}{2r_{i+1}}\bigg)^{n_i^{(1)}+n_i^{(2)}} \bigg(\frac{b_i}{r_{i+1}}\bigg)^{n_i^{(2)}} \\
        &= r_{d+1} \, \bigg(\frac{g_d}{2r_{d+1}}\bigg) \pi(T) \\
        &= \pi(T) \,q(T,\Tilde{T}) \,.
    \end{align*}
    
    \textbf{Case 2:} $\Tilde{T}$ is reached from $T$ by a branching event at depth $d$. 
    
    In this case $\Tilde{n}_i^{(1)} = n_i^{(1)}$ for all $i\neq d$, while $\Tilde{n}_d^{(1)} = n_d^{(1)}-1$. In addition $\Tilde{n}_i^{(2)} = n_i^{(2)}$ for all $i\neq d$, while $\Tilde{n}_d^{(2)} = n_d^{(2)}+1$. Transitions occur at rates $q(T,\Tilde{T})=b_d$ and $q(\Tilde{T},T)=r_{d+1}$. Hence we have 
    \begin{align*}
        \pi(\Tilde{T}) \, q(\Tilde{T},T) 
        &= r_{d+1} \, \bigg(\frac{g_d}{2r_{d+1}}\bigg)^{\Tilde{n}_d^{(1)}+\Tilde{n}_d^{(2)}} \bigg(\frac{b_d}{r_{d+1}}\bigg)^{\Tilde{n}_d^{(2)}} \, \times \pi(\circ) \prod_{ i\neq d} \bigg(\frac{g_i}{2r_{i+1}}\bigg)^{\Tilde{n}_i^{(1)}+\Tilde{n}_i^{(2)}} \bigg(\frac{b_i}{r_{i+1}}\bigg)^{\Tilde{n}_i^{(2)}} \\
        &= r_{d+1} \, \bigg(\frac{g_d}{2r_{d+1}}\bigg)^{n_d^{(1)}-1+n_d^{(2)}+1} \bigg(\frac{b_d}{r_{d+1}}\bigg)^{n_d^{(2)}+1} \, \times \pi(\circ) \prod_{ i\neq d} \bigg(\frac{g_i}{2r_{i+1}}\bigg)^{n_i^{(1)}+n_i^{(2)}} \bigg(\frac{b_i}{r_{i+1}}\bigg)^{n_i^{(2)}} \\
        &= r_{d+1} \, \bigg(\frac{b_d}{r_{d+1}}\bigg)\pi(T) \\
        &= b_d \,\pi(T) \\
        &= \pi(T) \,q(T,\Tilde{T}) \,.
    \end{align*}
    Hence the solution of the reversibility equations for depth-varying parameters is indeed \eqref{Eqn: reversible, depth varying params}. 
\end{proof}

\section{Order dependent parameters} \label{Appendix: order dep params}

In this section we consider an alternative to depth-dependent parameters, instead investigating order-dependent parameters. Here the `order' of a node indicates if it is a primary/secondary/tertiary/etc. dendrite. As the model uses branching from existing paths rather than tip bifurcations we have a choice when a branching event occurs: we could either keep the current order of existing nodes, or we update the order of downstream nodes to reflect the new branching point. We argue that the first option is both simpler and more accurately reflects the idea of a primary or secondary branch. For example a primary dendrite that has already grown then branches somewhere earlier along its path does not change its features and so should remain a primary dendrite throughout, not partially a primary and partially a secondary dendrite. This means that the order of nodes differs from the standard notion of centrifugal order in a network. Moreover a node's order reflects some information about the history of the process. This also makes it challenging to accurately determine node order from data at a single timepoint, although similarity in growth angles and branch diameters could be used to infer the likely order. 

Our state space must be slightly updated as each node now also tracks its order, denoted $k\geq0$. Growth, branching and retraction events are now defined as:
\begin{itemize}
    \item \textbf{Growth}: a node of order $k$ with no child nodes of order $k$ produces a child node of order $k$. This occurs at rate $g_k$ per leaf node of order $k$.
    \item \textbf{Branching}: a node of order $k$ with no child nodes of order $k+1$ produces a child node of order $k+1$. This occurs at rate $b_k$ per potential parent node. 
    \item \textbf{Retraction}: a leaf node of order $k$ is removed. This occurs at rate $r_k$ per leaf node of order $k$. 
\end{itemize}
Note an important change in the definition of branching as we now allow branching event from leaf nodes. This is necessary for the reversibility of the process and simplifies event types: growth produces child nodes of the same order while branching produces child nodes of higher order. This means that the model is not directly comparable to the original model, even when all rates are constant. 

By beginning at a tree $T$ and considering the removal of all nodes until we arrive at $\circ$ we obtain a candidate reversible measure
\begin{align} \label{Eqn: order dep pi}
    \pi(T) = \left(\frac{g_0}{r_0}\right)^{n_0^{(1)}} \prod_{k\geq1} \left(\frac{b_{k-1}}{r_k}\right)^{n_k^{(0)}} \left(\frac{g_k}{r_k}\right)^{n_k^{(1)}} \,.
\end{align}
Here $n_k^{(i)}$ with $k\geq0$ and $i\in\{0,1\}$ counts the number of nodes in a tree $T$ which are of order $k$ and have $i$ children also of order $k$. The $k=0$ nodes are separated as the root node is of order $0$ so no branching event is needed. Note that in \eqref{Eqn: order dep pi} the power of $\left(\frac{b_{k-1}}{r_k}\right)$ is really the number of branches of order $k$, however this is equal to the number of endpoints of order $k$ and so $n_k^{(0)}$ can be used. 

As with depth-varying parameters we verify reversibility by considering the following cases for two trees $T$ and $\Tilde{T}$. Without loss of generality assume $T\subset \Tilde{T}$. 

\textbf{Case 0:} If $T$ and $\Tilde{T}$ differ by more than one node then $q(T,\Tilde{T})=q(\Tilde{T},T)=0$ and the reversibility equations are satisfied. 

\textbf{Case 1:} $\Tilde{T}$ is reached from $T$ by a growth event at order $k$. 

In this case $\Tilde{n}_i^{(1)} = n_i^{(1)}$ for all $i\neq k$, while $\Tilde{n}_k^{(1)} = n_k^{(1)}+1$. Also $\Tilde{n}_i^{(0)} = n_i^{(0)}$ for all $i$. Transitions occur at rates $q(T,\Tilde{T})=g_k$ and $q(\Tilde{T},T)=r_k$. Hence for $k\geq 1$ we have 
\begin{align*}
    \pi(\Tilde{T}) \, q(\Tilde{T},T) 
    &= r_k \left(\frac{g_0}{r_0}\right)^{\Tilde{n}_0^{(1)}} \prod_{i\geq1} \left(\frac{b_{i-1}}{r_i}\right)^{\Tilde{n}_i^{(0)}} \left(\frac{g_i}{r_i}\right)^{\Tilde{n}_i^{(1)}} \\
    &= r_k \left(\frac{g_k}{r_k}\right) \left(\frac{g_0}{r_0}\right)^{n_0^{(1)}} \prod_{i\geq1} \left(\frac{b_{i-1}}{r_i}\right)^{n_i^{(0)}} \left(\frac{g_i}{r_i}\right)^{n_i^{(1)}} \\
    &= g_k \left(\frac{g_0}{r_0}\right)^{n_0^{(1)}} \prod_{i\geq1} \left(\frac{b_{i-1}}{r_i}\right)^{n_i^{(0)}} \left(\frac{g_i}{r_i}\right)^{n_i^{(1)}} \\
    &= \pi(T) \,q(T,\Tilde{T}) \,.
\end{align*}
Clearly the result is the same for $k=0$. 

\textbf{Case 2:} $\Tilde{T}$ is reached from $T$ by a branching event at order $k-1$ (creating a node of order $k$) for $k\geq1$. Note that it is not possible for branching events to create nodes of order $0$.  

In this case $\Tilde{n}_i^{(0)} = n_i^{(0)}$ for all $i\neq k$, while $\Tilde{n}_{k}^{(0)} = n_{k}^{(0)}+1$. In addition $\Tilde{n}_i^{(1)} = n_i^{(1)}$ for all $i$. Transitions occur at rates $q(T,\Tilde{T})=b_{k-1}$ and $q(\Tilde{T},T)=r_k$. Hence we have 
\begin{align*}
    \pi(\Tilde{T}) \, q(\Tilde{T},T) 
    &= r_k \left(\frac{g_0}{r_0}\right)^{\Tilde{n}_0^{(1)}} \prod_{i\geq1} \left(\frac{b_{i-1}}{r_i}\right)^{\Tilde{n}_i^{(0)}} \left(\frac{g_i}{r_i}\right)^{\Tilde{n}_i^{(1)}} \\
    &= r_k \left(\frac{b_{k-1}}{r_k}\right) \left(\frac{g_0}{r_0}\right)^{n_0^{(1)}} \prod_{i\geq1} \left(\frac{b_{i-1}}{r_i}\right)^{n_i^{(0)}} \left(\frac{g_i}{r_i}\right)^{n_i^{(1)}} \\
    &= b_{k-1} \left(\frac{g_0}{r_0}\right)^{n_0^{(1)}} \prod_{i\geq1} \left(\frac{b_{i-1}}{r_i}\right)^{n_i^{(0)}} \left(\frac{g_i}{r_i}\right)^{n_i^{(1)}} \\
    &= \pi(T) \,q(T,\Tilde{T}) \,.
\end{align*}
Hence the solution of the reversibility equations for order-varying parameters is indeed \eqref{Eqn: order dep pi}. 

To determine if this measure can be normalised we follow a similar approach to depth-dependent parameters in Section \ref{Section: Depth-varying parameters}. Rather than defining a sum $S_d$ for trees beginning at depth $d$ we define a sum $S_k$ for trees beginning at order $k$. Denote 
\begin{align*}
    u_k = \frac{b_{k-1}}{r_k} \text{ for } k\geq 1\,,\quad u_0 = 1\,, \quad v_k = \frac{g_k}{r_k} \text{ for } k\geq 0\,,
\end{align*}so that
\begin{align*}
    \pi(T) = \prod_{k\geq0} u_k^{n_k^{(0)}} v_k^{n_k^{(1)}} \,.
\end{align*}
These variables ($u_k,v_k$) will serve a similar role to $x_d,y_d$ from Section \ref{Section: Depth-varying parameters} but are renamed as they are no longer generalisations of $x,y$ from Section \ref{Section: Stationary distribution}. 

Our initial sum, which will normalise the distribution, is 
\begin{align*}
    S_0 := \sum_T \pi(T) = \sum_T \left(\prod_{k\geq0} u_k^{n_k^{(0)}} v_k^{n_k^{(1)}}\right) \,.
\end{align*}

As in Section \ref{Section: Depth-varying parameters} we split the sum $S_0$ into several contributions depending on the nodes present at depth $1$. If there are no nodes present at depth $1$ then the tree is simply $T=\circ$ and the contribution is $\pi(\circ)=1$. If there is one node present of order $0$ then the corresponding subtrees again begin with order $0$ so this part of the sum contributes $v_0 S_0$. If there is one node present of order $1$ then the corresponding subtrees now begin with order $1$ so this part of the sum contributes $u_1 S_1$. If there are two nodes present then we have one subtree beginning with order $0$ and another beginning with order $1$. As these are independent this part of the sum contributes $v_0 u_1 S_0 S_1$. Therefore
\begin{align*}
    S_0 = 1 + v_0 S_0 + u_1 S_1 + v_0 u_1 S_0 S_1 \,.
\end{align*}
More generally 
\begin{align} \label{Eqn: S_k for order dep}
    S_k = 1 + v_k S_k + u_{k+1} S_{k+1} + v_k u_{k+1} S_k S_{k+1} \iff S_k = \frac{1 + u_{k+1}S_{k+1}}{1 - v_k(1 + u_{k+1}S_{k+1})}\,.
\end{align}
To simplify matters we assume that after some $K>0$ the parameters are constant. In practice is may be sufficient to distinguish only primary dendrites, or only primary and secondary dendrites, from other higher order branches. Unlike depth-varying parameters there is no $\varepsilon\to 0$ limit in which it would be necessary to consider an arbitrarily high order as the distance between depths has no impact on order. We denote these large values simply by $u$ and $v$, with the corresponding $S_k$ denoted by $S$. The recursion relation becomes 
\begin{align*}
    S = 1 + v S + u S + u v  S^2 \iff uvS^2 + (u+v-1)S + 1 = 0 \,.
\end{align*}
Letting $u=b/r$, $v=g/r$ this becomes
\begin{align} \label{Eqn: S quadratic for order dep}
    bg S^2 + r(b+g-r)S + r^2 = 0 \,
\end{align}
which has solutions for positive $S$ if the minimum of this curve lies in $S>0$ and is below zero. The minimum lies at $S^*=-r(b+g-r)/(2bg)$ which is positive if $r>b+g$. The value at $S^*$ is negative if $r > b + g + 2\sqrt{bg}$. 

\begin{remark}
    This has a similar form to the original threshold if we consider that child nodes are now created from leaf nodes at rate $b+g$ rather than the original rate $g$. The second child node is created at either rate $b$ or rate $g$ depending on the order of the first child node so we cannot directly replace $g$ with $b+g$ in $r^*$.   
\end{remark}

For $r > b + g + 2\sqrt{bg}$ the value of $S$ is finite beyond order $K$ and so $S_k$ is finite for all $k$ if the denominator in \eqref{Eqn: S_k for order dep} $1 - v_k(1 + u_{k+1}S_{k+1}) > 0$. This rearranges to 
\begin{align} \label{Eqn: S_k+1 inequality}
    S_{k+1} < \frac{1}{u_{k+1}} \left( \frac{1}{v_k} - 1 \right) = \frac{r_{k+1}(r_k - g_k)}{g_k b_k} \,,
\end{align}
which must hold at all orders. For this to be possible we require $v_k < 1$ at all orders, but this is not sufficient. Unlike the depth-dependent parameters it is not sufficient to control the behaviour at higher order as the process could still grow in an unbounded way using only low-order nodes. 

In the case that $S_0$ is finite we normalise $\pi$ to the distribution
\begin{align*}
    \pi(T) = \frac{1}{S_0} \prod_{k\geq0} u_k^{n_k^{(0)}} v_k^{n_k^{(1)}} \,.
\end{align*}
Again we may draw a connection to a GW process, specifically we now use a multi-type GW process with types $k \in \mathbb{N}$ corresponding to different node orders. For each type $i$ can produce nodes of type $k$ or $k+1$. Let $p_{k,0}$ be the probability that no offspring are produce, $p_{k,(k)}$ the probability that an offspring of type $k$ only is produced, $p_{k,(k+1)}$ the probability that an offspring of type $k+1$ only is produced and $p_{k,2}$ the probability that both offspring are produced. Then the corresponding probability distribution is 
\begin{align*}
    \mathbb{P}_{GW}(T) = \prod_{k \geq 0} p_{k,0}^{n_{k,0}} \, p_{k,(k)}^{n_{k,(k)}} \, p_{k,(k+1)}^{n_{k,(k+1)}} \, p_{k,2}^{n_{k,2}} \,,
\end{align*}
where $n_{k,e}$ is the number of occurrences of event $e \in \{0,(k),(k+1),2\}$ across the tree $T$. Note that these specific events are not tracked in $\pi(T)$, however we have the relationships 
\begin{align*}
    n_k^{(0)} = n_{k,0} + n_{k,(k+1)} \,,\\
    n_k^{(1)} = n_{k,(k)} + n_{k,2} \,.
\end{align*}
In addition $n_{k,(k+1)} + n_{k,2}$ counts the number of start points to paths with order $k+1$. Each of these paths must end in a node with $n_{k+1}^{(0)}$, so we also have the relationship $n_{k,(k+1)} + n_{k,2}=n_{k+1}^{(0)}$. 

We can easily match the probabilities $\pi(T)$ and $\mathbb{P}_{GW}(T)$ for trees $T$ consisting of the root node plus its possible offspring. This gives 
\begin{align*}
    p_{0,0} = \frac{1}{S_0} \,,\quad p_{0,(0)} = v_0 \,,\quad p_{0,(1)} = \frac{u_1 S_1}{S_0} \,,\quad p_{0,2} = u_1 v_0 S_1 \,,
\end{align*}
which suggest the following probabilities for general $k$,
\begin{align} \label{Eqn: order dep GW probs}
    p_{k,0} = \frac{1}{S_k} \,,\quad p_{k,(k)} = v_k \,,\quad p_{k,(k+1)} = \frac{u_{k+1} S_{k+1}}{S_k} \,,\quad p_{k,2} = S_{k+1} v_k u_{k+1} \,.
\end{align}
As a first check we verify that they sum to one, indeed using \eqref{Eqn: S_k for order dep} gives
\begin{align*}
    \frac{1}{S_k} + v_k + u_{k+1}\frac{S_{k+1}}{S_k} + S_{k+1} v_k u_{k+1} = \frac{1 + v_k S_k + u_{k+1} S_{k+1}+ S_k S_{k+1} v_k u_{k+1}}{S_k} = 1 \,.
\end{align*}
As these values are all positive and sum to $1$ they must also all be less than $1$. 

Consider then a general tree $T$, 
\begin{align*}
    \mathbb{P}_{GW}(T) 
    &= \prod_{k \geq 0} \left(\frac{1}{S_k}\right)^{n_{k,0}} \, (v_k)^{n_{k,(k)}} \, \left( \frac{u_{k+1} S_{k+1}}{S_k} \right)^{n_{k,(k+1)}} \, \left( S_{k+1} v_k u_{k+1} \right)^{n_{k,2}} \\
    &= \prod_{k \geq 0} \left(\frac{1}{S_k}\right)^{n_{k,0} +n_{k,(k+1)}} \, (v_k)^{n_{k,(k)}+n_{k,2}} \, \left( u_{k+1} S_{k+1} \right)^{n_{k,(k+1)} + n_{k,2}} \\
    &= \prod_{k \geq 0} \left(\frac{1}{S_k}\right)^{n_k^{(0)}} \, (v_k)^{n_k^{(1)}} \, \left( u_{k+1} S_{k+1} \right)^{n_{k+1}^{(0)}} \\
    &= \prod_{k \geq 0} \left(\frac{S_{k+1}^{n_{k+1}^{(0)}}}{S_k^{n_k^{(0)}}}\right) \times \prod_{k \geq 0} (v_k)^{n_k^{(1)}} \times \prod_{k \geq 0}u_{k+1}^{n_{k+1}^{(0)}} \\
    &= \frac{1}{S_0^{n_0^{(0)}}} \frac{1}{u_{0}^{n_{0}^{(0)}}} \prod_{k \geq 0} (v_k)^{n_k^{(1)}}   u_{k}^{n_{k}^{(0)}} \\
    &= \frac{1}{S_0} \prod_{k \geq 0} (v_k)^{n_k^{(1)}} u_{k}^{n_{k}^{(0)}} = \pi(T) \,,
\end{align*}
where in the end we use $u_0=n_0^{(0)}=1$. Unsurprisingly, a very similar telescoping product appears as in the calculation for depth-dependent parameters. This confirms that \eqref{Eqn: order dep GW probs} is the correct offspring distribution to match $\mathbb{P}_{GW}$ with $\pi$. 

Let $m_{ij}$ denote the mean number of offspring of type $j$ produced by a node of type $i$. Then
\begin{align*}
    m_{ij} = 
    \begin{cases}
        p_{k,(k)} + p_{k,2} & \text{ if } i=j=k \,,\\
        p_{k-1,(k)} + p_{k-1,2} & \text{ if } i=k-1, j=k \,,\\
        0 & \text{ if otherwise.}
    \end{cases}
    \quad=
    \begin{cases}
        v_k (1 + S_{k+1} u_{k+1}) & \text{ if } i=j=k \,,\\
        (u_k S_k)(1/S_{k-1} + v_{k-1}) & \text{ if } i=k-1, j=k \,,\\
        0 & \text{ if otherwise.}
    \end{cases}
\end{align*}
The earlier condition that $1 - v_k (1 + S_{k+1} u_{k+1}) > 0$ ensures the diagonals $m_{i,i}$ are all strictly less than $1$. This is natural as each node can produce at most one offspring of the same type so $m_{i,i}\leq 1$ with $m_{i,i}=1$ giving deterministic unbounded growth. 

Let $n_{k,d}$ denote the number of nodes of type $k$ at depth/generation $d$ and $n_d = (n_{0,d},n_{1,d},\dots)$ the vector of these values. Then $\mathbb{E}[n_{k,0}]=1$ for $k=0$ and equals $0$ otherwise. Using the tower property of expectations
\begin{align*}
    \mathbb{E}[n_{k,d+1}] &= \mathbb{E}[\mathbb{E}[n_{k,d+1}|n_{d}]] = \mathbb{E}[n_{k-1,d} m_{k-1,k} +n_{k,d} m_{k,k}] \\
    &= m_{k-1,k} \mathbb{E}[n_{k-1,d}] +m_{kk}\mathbb{E}[n_{k,d}] \,,
\end{align*}
for $k\geq1$ and 
\begin{align*}
    \mathbb{E}[n_{0,d+1}] &= m_{0,0}\mathbb{E}[n_{0,d}]
\end{align*}
Let $N_k = \sum_{d\geq0} n_{k,d}$ then for $k=0$
\begin{align*}
    \mathbb{E}[N_0] = \sum_{d\geq0} m_{,00}^d = \frac{1}{1 - m_{0,0}} \,,
\end{align*}
and for $k\geq 1$
\begin{align*}
    \mathbb{E}[N_k] 
    &= \sum_{d\geq0} \mathbb{E}[n_{k,d}] \\
    &= \sum_{d\geq0} \left( m_{k-1,k} \mathbb{E}[n_{k-1,d-1}] +m_{kk}\mathbb{E}[n_{k,d-1}] \right) \\
    &= m_{k-1,k} \sum_{d\geq0} \mathbb{E}[n_{k-1,d-1}] +m_{kk} \sum_{d\geq0} \mathbb{E}[n_{k,d-1}] \\
    &= m_{k-1,k} \mathbb{E}[N_{k-1}] +m_{k,k} \sum_{d\geq0} \mathbb{E}[N_{k}],
\end{align*}
rearranging gives 
\begin{align*}
    \mathbb{E}[N_k] = \frac{m_{k-1,k}}{1 - m_{k,k}} \mathbb{E}[N_{k-1}] = \left(\frac{1}{1 - m_{0,0}}\right)\left(\prod_{i=1}^k \frac{m_{i-1,i}}{1 - m_{i,i}} \right) \,.
\end{align*}

\newpage

\section{Additional datasets}

\subsection{Results for Dataset 2} \label{Section: dataset 2}

The basal dendrites of these cells form a typical shape reminiscent of the `deep tree' example in Figure \ref{fig:examples shapes} that is captured extremely well by the fitting for both $\mathbb{E}[n_d]$ and $\mathbb{E}[a_d]$. The rates show $b_d$ decreasing with $d$ and $r_d$ approximately 1.25 near $d=0$ then nearly constant in the interval $[1.15,1.2]$ for $d\geq 50$. 

\begin{figure}[ht!]
    \centering
    \begin{subfigure}{\linewidth}
        \centering
        \includegraphics[width=0.9\linewidth]{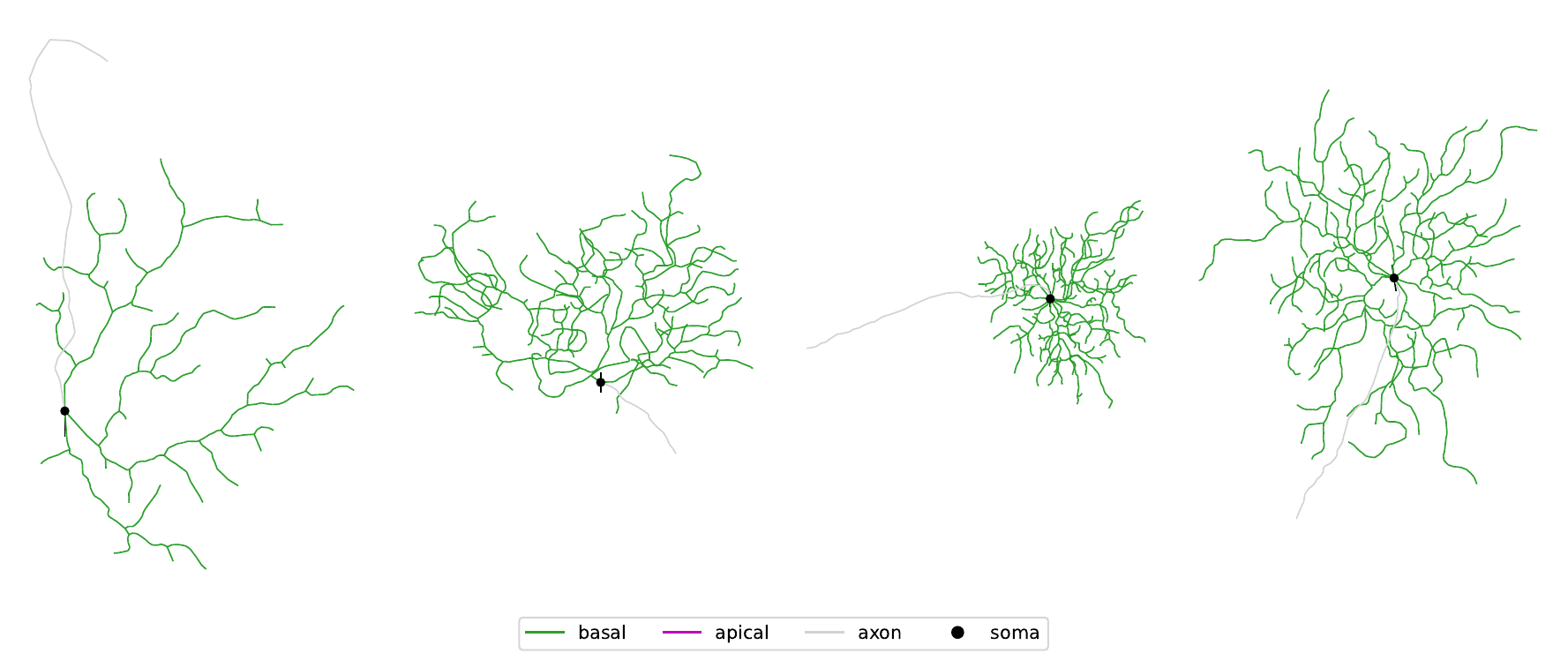}
        \caption{Example neurons from Dataset 2 \cite{kong2005diversity}. Basal dendrites are shown in green.}
    \end{subfigure}
    \begin{subfigure}{\linewidth}
        \centering
        \includegraphics[width=0.9\linewidth]{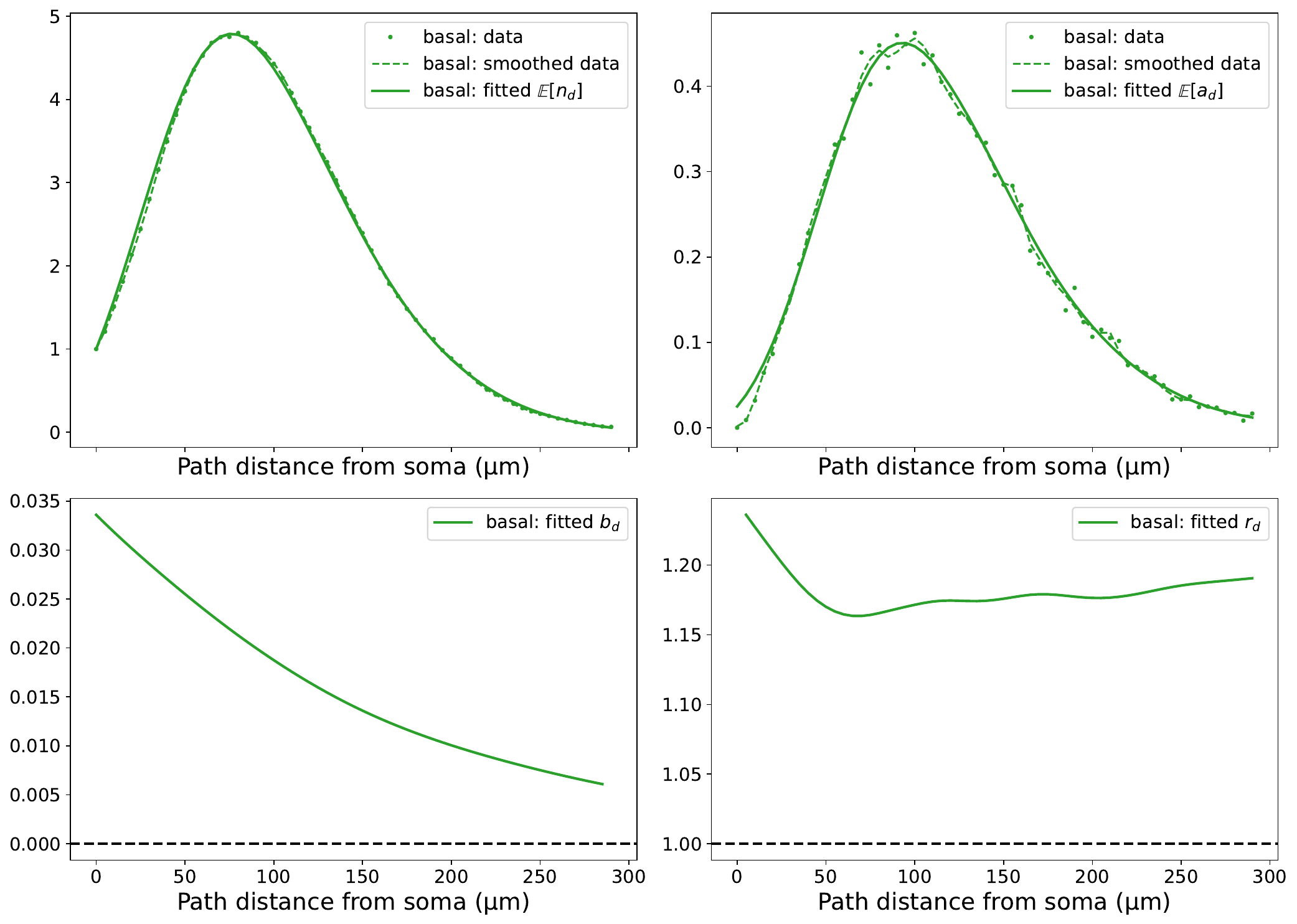}
        \caption{Results of data fitting with depth-dependent parameters. The top panels show $\mathbb{E}[n_d]$ and $\mathbb{E}[a_d]$ calculated from data (dots), smoothed data (dashed) and from the optimal parameters (solid). The bottom panels show the corresponding branching rates $b_d$ and retraction rates $r_d$.}
    \end{subfigure}
    \caption{Demonstration of parameter fitting for Dataset 2 \cite{kong2005diversity}.}
    \label{fig:masland}
\end{figure}

\begin{figure}[ht!]
    \centering
    \includegraphics[trim = {0 0 0 0.7cm}, clip, width=0.5\linewidth]{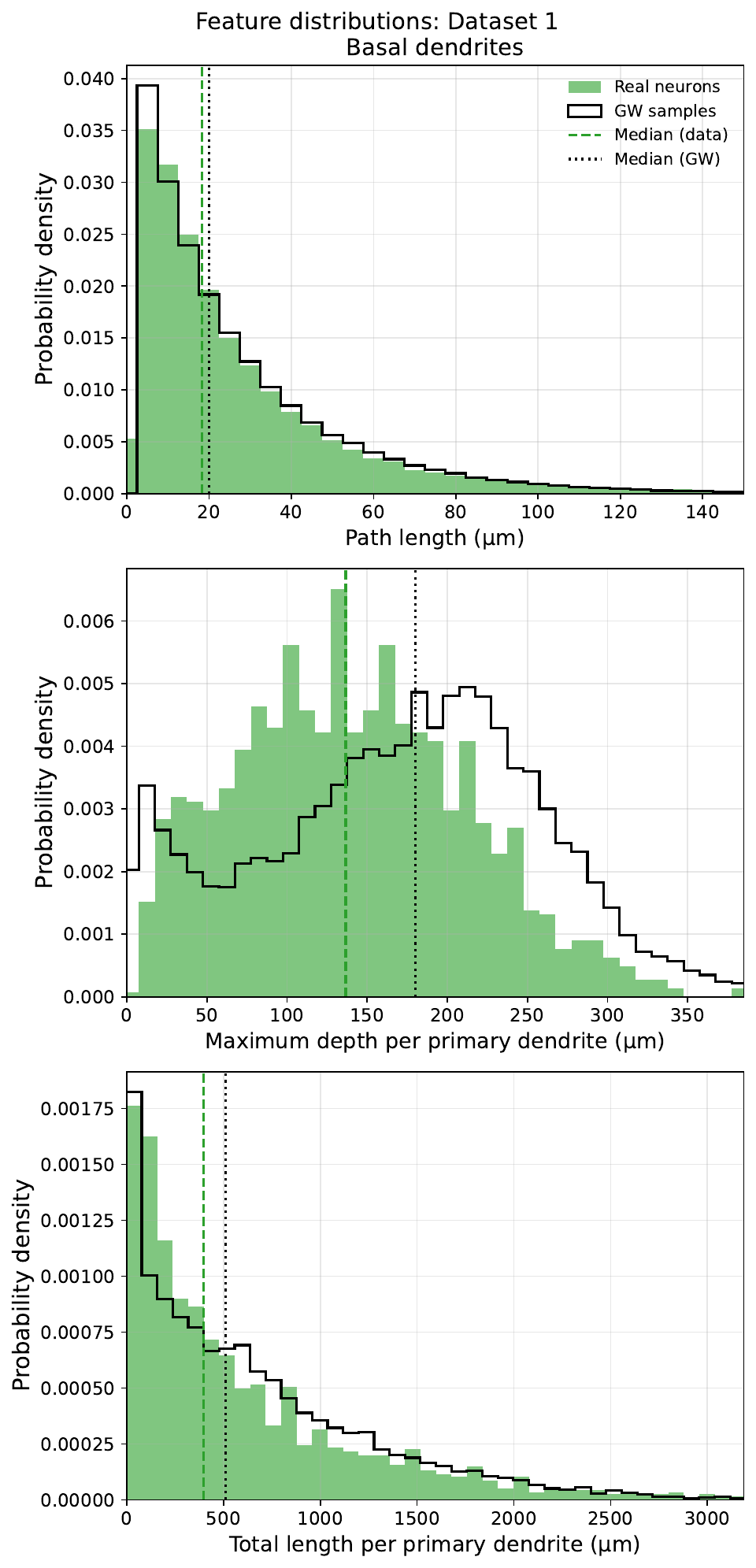}
    \caption{Distributions of features (path length, maximum depth, total arbour size) for Dataset 2 \cite{kong2005diversity}. Basal dendrites are shown with the solid green histogram showing results from real neurons and the black line showing results for simulated neurons (sampled from the GW process corresponding to the fitted rates shown in Figure \ref{fig:masland}).}
    \label{fig:dataset 2 features}
\end{figure}

\newpage
\subsection{Results for Dataset 3} \label{Section: dataset 3}

The third dataset is taken from \cite{krieger2007synaptic} and is smaller, consists of only 18 neurons. As with Dataset 2 these are mouse hippocampal pyramidal neurons, however these neurons have a highly distinctive `tuft' in their apical dendrites. This distinctive and consistent shape also means that the calculated node counts follow a clear pattern despite the small dataset. The shape of the basal dendrites is similar to that in other datasets, the branching rate $b_d$ decreases (following a similar pattern to Dataset 2) and the retraction rate begins below $1$ and increases to approximately $r=1.25$ (following a similar pattern to Dataset 1). Due to the tuft the apical dendrites follow a very different pattern, with two clear peaks in $\mathbb{E}[n_d]$ and $\mathbb{E}[a_d]$ at $d\approx 150$ and $d\approx 800$. Despite this the branching rate is relatively flat, with the complex shape created by the varying retraction rate. It is interesting to note that in the region $300 \lesssim d \lesssim 600$ in which neurons typically have only one branch $r_d\geq 1 = g_d$ so that any other branches that do appear are pruned. 

\begin{figure}[ht!]
    \centering
    \begin{subfigure}{\linewidth}
        \centering
        \includegraphics[width=0.9\linewidth]{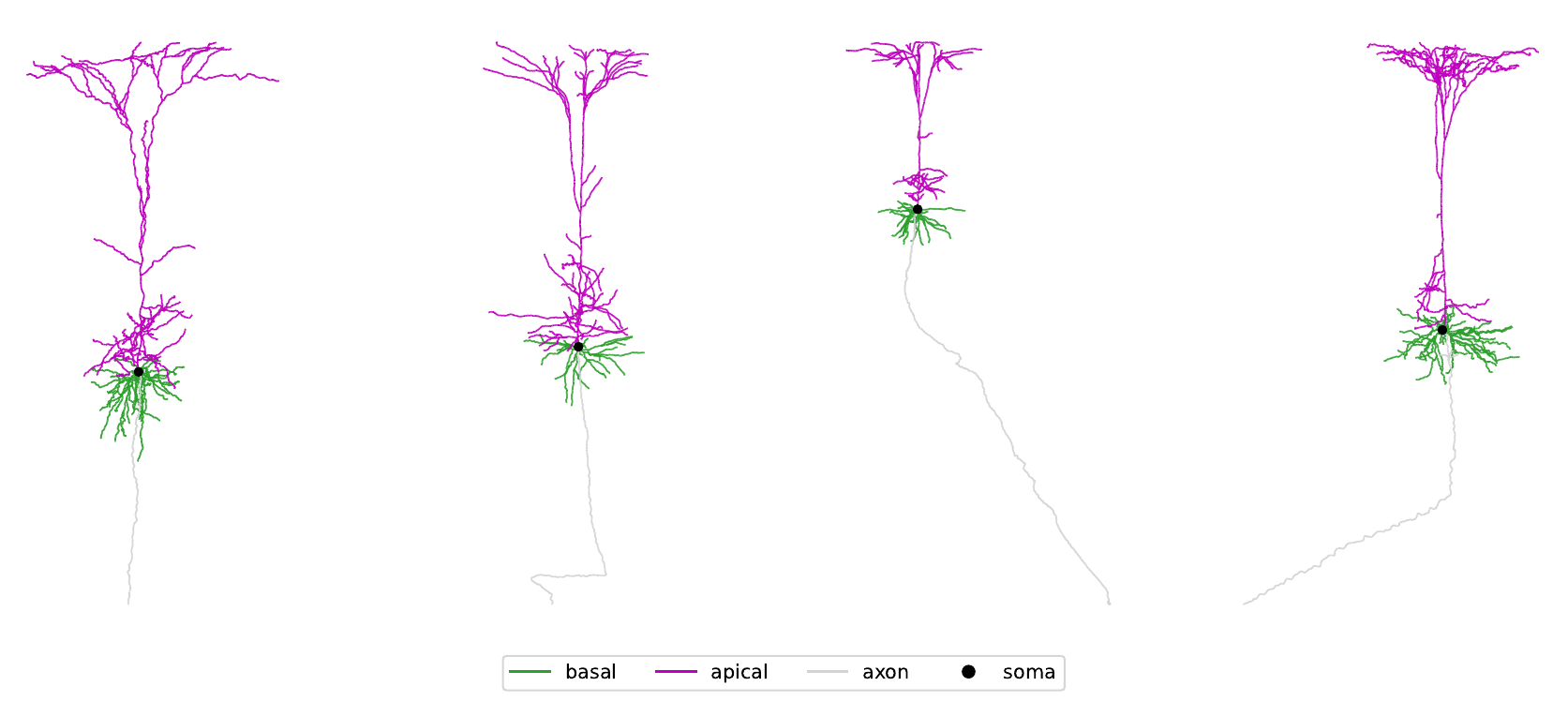}
        \caption{Example neurons from Dataset 3 \cite{krieger2007synaptic}. Basal dendrites are shown in green and apical dendrites in magenta.}
    \end{subfigure}
    \begin{subfigure}{\linewidth}
        \centering
        \includegraphics[width=0.9\linewidth]{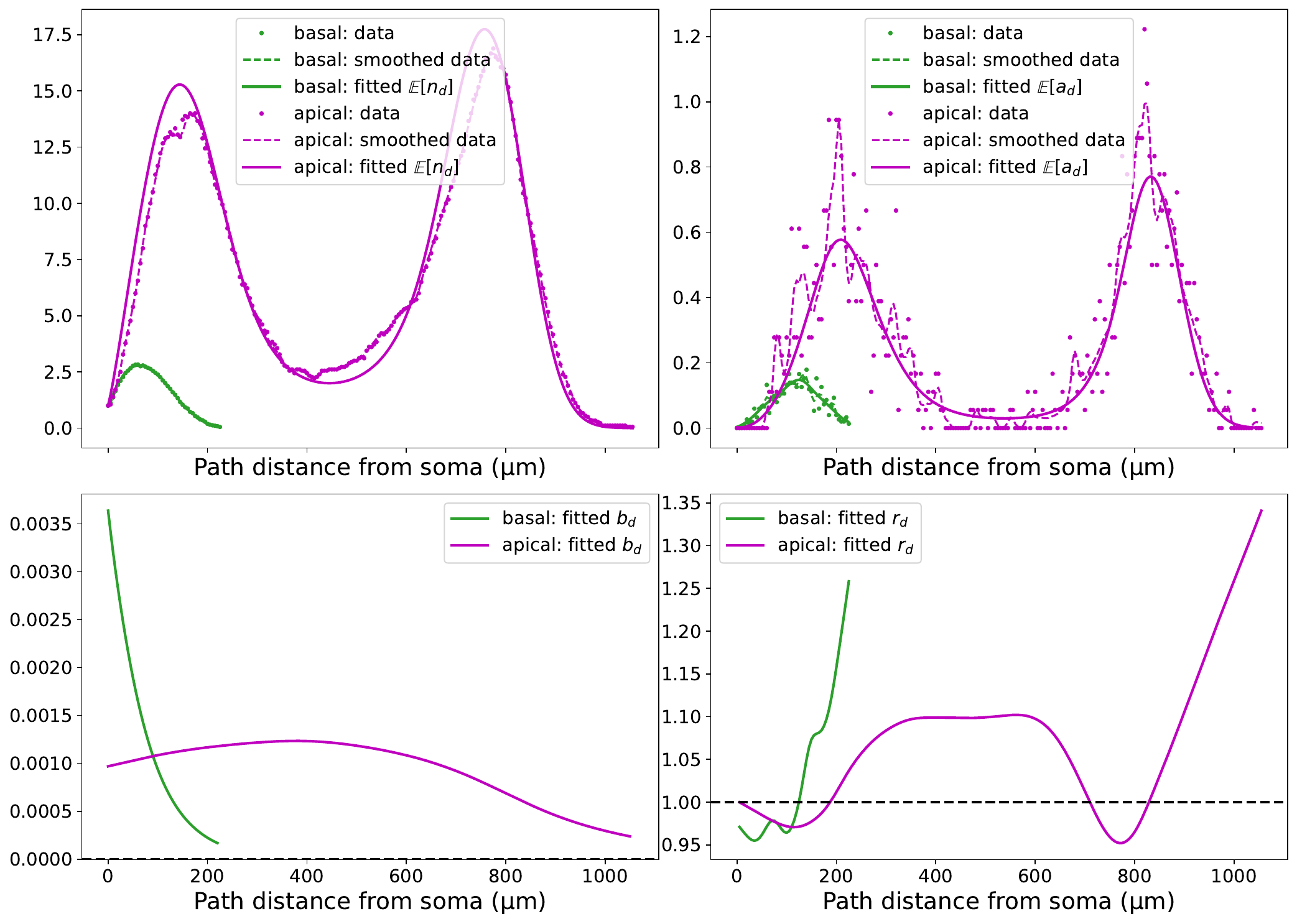}
        \caption{Results of data fitting with depth-dependent parameters. The top panels show $\mathbb{E}[n_d]$ and $\mathbb{E}[a_d]$ calculated from data (dots), smoothed data (dashed) and from the optimal parameters (solid). The bottom panels show the corresponding branching rates $b_d$ and retraction rates $r_d$.}
    \end{subfigure}
    \caption{Demonstration of parameter fitting for Dataset 3.}
    \label{fig:krieger}
\end{figure}

\begin{figure}[ht!]
    \centering
    \includegraphics[trim = {0 0 0 0.7cm}, clip, width=\linewidth]{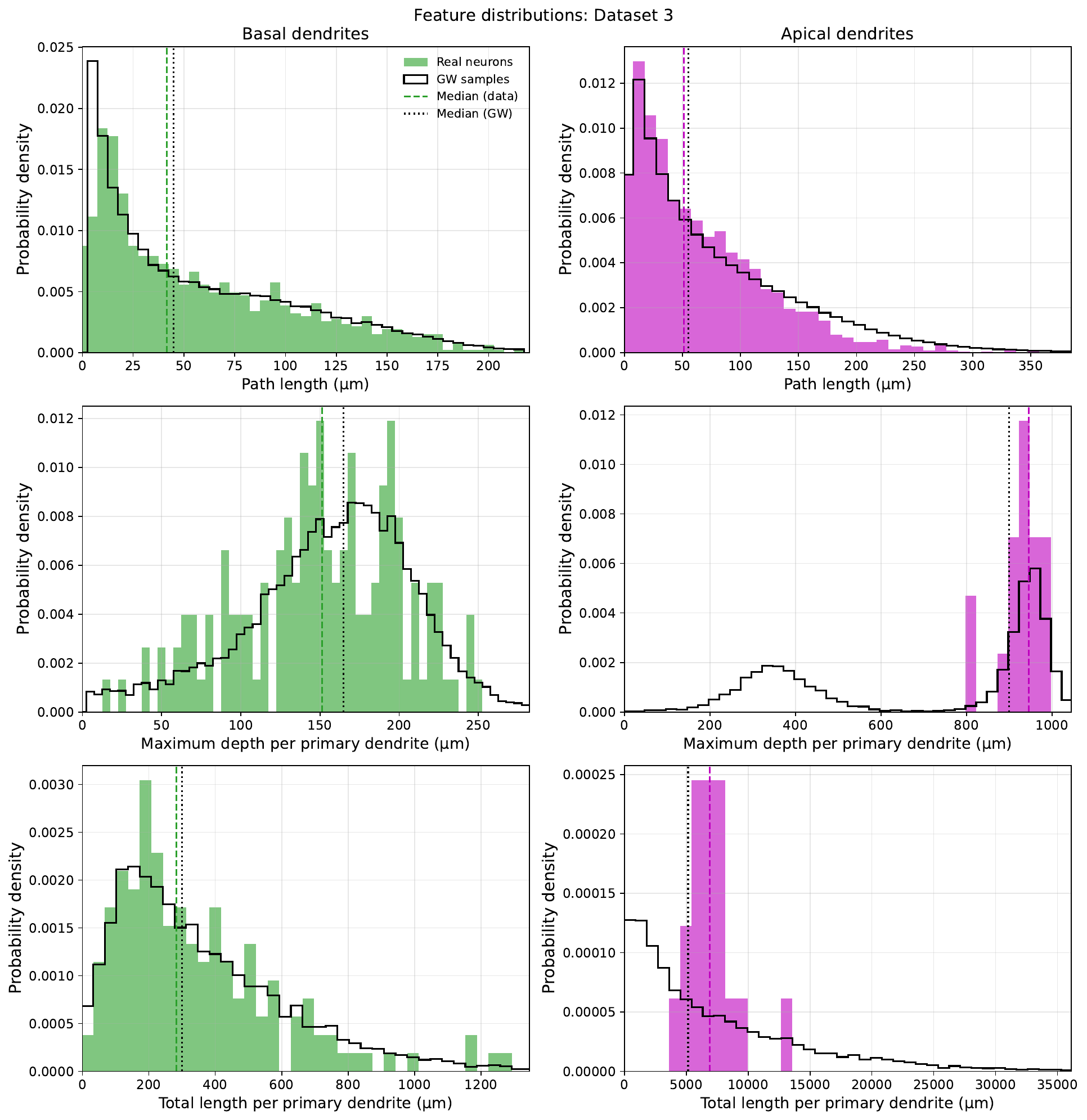}
    \caption{Distributions of features (path length, maximum depth, total arbour size) for Dataset 3 \cite{krieger2007synaptic}. Basal/apical dendrites are shown on the left/right with the solid green/magenta histogram showing results from real neurons and the black line showing results for simulated neurons (sampled from the GW process corresponding to the fitted rates shown in Figure \ref{fig:krieger}).}
    \label{fig:dataset 3 features}
\end{figure}

\newpage
\subsection{Reconstructing rates} \label{Appendix: reconstructing rates}

Demonstration that the optimisation method in Section \ref{Section: smooth fitting} can reconstruct known rates using the rate functions for the `short tree' shown in Figure \ref{fig:examples shapes}. A collection of 200 trees are sampled from the stationary distribution using the corresponding GW process. This is a similar size to Dataset 1 and Dataset 2. These are then treated as a dataset and analysed in exactly the same way as those in Section \ref{Section: datasets and results}. The recovered rates match well: the recovered $b_d$ is not exactly flat but remains within $0.05$ of the true rate while $r_d$ is estimated extremely well. 

\begin{figure}[ht!]
    \centering
    \includegraphics[width=\linewidth]{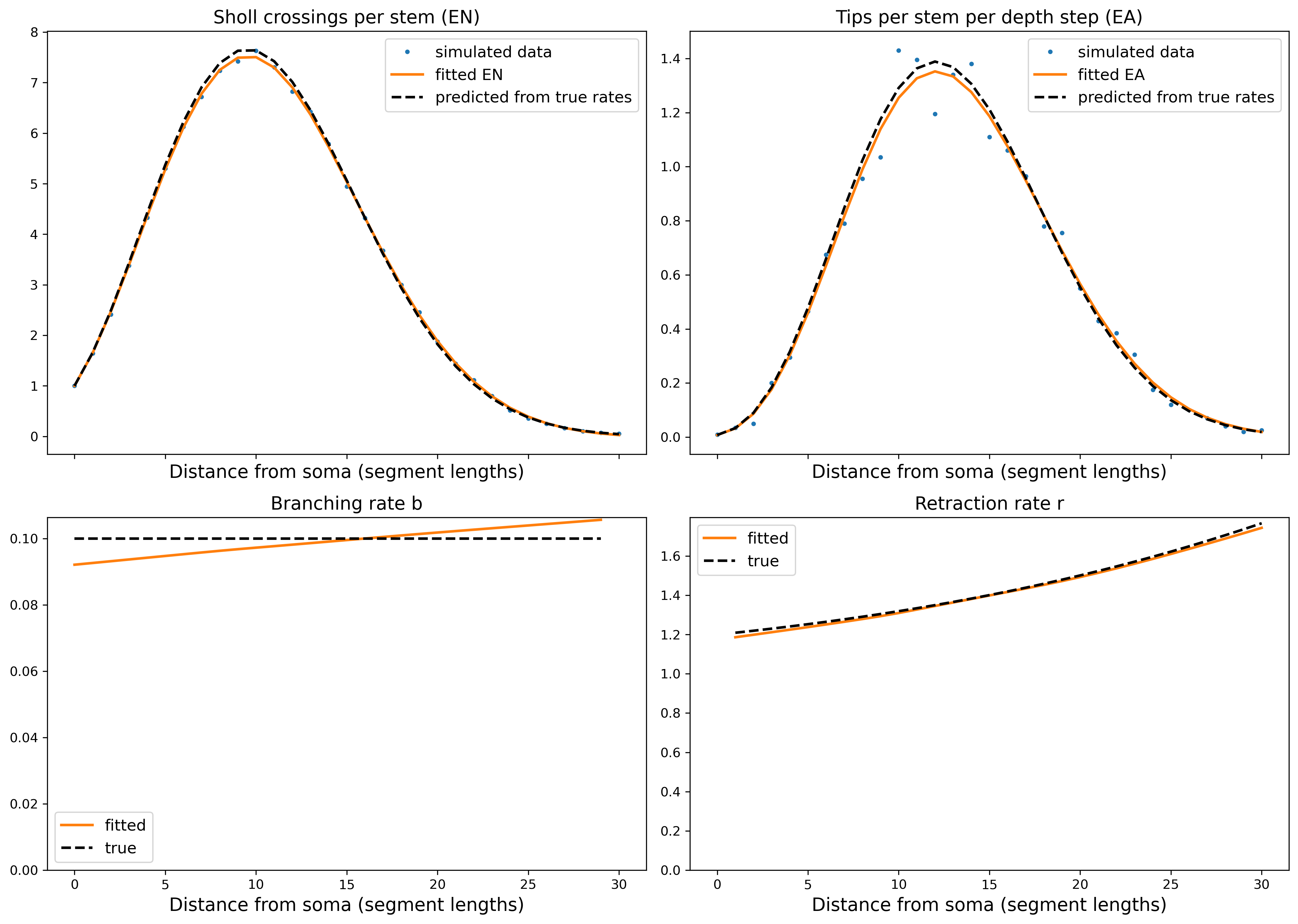}
    \caption{Demonstration that the optimisation method in Section \ref{Section: smooth fitting} can reconstruct known rates using the rate functions for the `short tree' shown in Figure \ref{fig:examples shapes}.}
    \label{fig:placeholder}
\end{figure}

\end{document}